\documentclass[10pt,a4paper]{amsart}
\usepackage{amsmath,amsfonts}
\usepackage{amssymb,enumitem,mathtools,bm}
\usepackage{fullpage}
\usepackage{url}
\usepackage{array,longtable,float}
\usepackage{hyperref}
\hypersetup{pdftitle={Equiangular lines in dimension 19 and the lattice of a Seidel matrix},pdfauthor={Gary Greaves, Huu An Phan, and Haoran Zhu}}

\newtheorem{thm}{Theorem}[section]
\newtheorem{lem}[thm]{Lemma}
\newtheorem{prop}[thm]{Proposition}
\newtheorem{cor}[thm]{Corollary}
\theoremstyle{definition}

\theoremstyle{remark}
\newtheorem{remark}[thm]{Remark}

\DeclareMathOperator{\Char}{Char}
\DeclareMathOperator{\Min}{Min}
\DeclareMathOperator{\Quo}{Quo}
\DeclareMathOperator{\Res}{Res}
\DeclareMathOperator{\Sim}{Sim}
\DeclareMathOperator{\Deck}{Deck}

\DeclareMathOperator{\tr}{tr}

\makeatletter
\newcommand*{\transpose}{%
  {\mathpalette\@transpose{}}%
}
\newcommand*{\@transpose}[2]{%
  \raisebox{\depth}{$\m@th#1\intercal$}%
}
\newcommand*{\lastrowrule}{\noalign{\nobreak}\multispan{\LT@cols}\unskip\leaders\hrule\@height\arrayrulewidth\hfill\cr\noalign{\nobreak}}
\makeatother

\begin{document}

\title[Equiangular lines in dimension 19]{Equiangular lines in dimension 19 and the \\ lattice of a Seidel matrix}

\date{}

\author{Gary Greaves}
\address{Division of Mathematical Sciences, Nanyang Technological University, 21 Nanyang Link, Singapore~637371}
\email{gary@ntu.edu.sg}
\thanks{The first author was supported in part by Singapore Ministry of Education Academic Research Fund grants RG14/24 (Tier 1) and MOE-T2EP20222-0005 (Tier 2).}

\author{Huu An Phan}
\address{Division of Mathematical Sciences, Nanyang Technological University, 21 Nanyang Link, Singapore~637371}
\email{huuan.phan@ntu.edu.sg}

\author{Haoran Zhu}
\address{Division of Mathematical Sciences, Nanyang Technological University, 21 Nanyang Link, Singapore~637371}
\email{zhuh0031@e.ntu.edu.sg}



\begin{abstract}
We prove that the maximum cardinality of an equiangular line system in $\mathbb R^{19}$ is $72$.
We introduce the notion of the lattice of a Seidel matrix, an even lattice whose signature and determinant depend on the characteristic polynomial of the matrix.
Our proof includes a novel application of a congruence of Martinet to this lattice.
\end{abstract}

\maketitle

\section{Introduction}

An \textbf{equiangular line system} consists of lines through the origin of Euclidean space, any two of which make the same angle.
This angle is called the \textbf{common angle} of the system.
For each $d$, we denote by $N(d)$ the maximum number of lines in an equiangular line system in $\mathbb R^d$.
Determining $N(d)$ is a classical problem in discrete geometry.
It dates back to a paper of Haantjes~\cite{haantjes48} from 1948, in which $N(3)$ and $N(4)$ were determined.
In 1966, van Lint and Seidel~\cite[Problem~1.1]{vanLintSeidel} asked for the value of $N(d)$ in general.
During the 1970s, Seidel et al.~\cite{lemmens73,Seidel74} studied equiangular lines through Seidel matrices and two-graphs.
By 1973, $N(d)$ was known for all $d\leqslant13$ and for $d=15,21,22,23$~\cite{lemmens73}.

In the last decade, there have been many developments in low dimensions, including improvements to the lower bound for $N(18)$~\cite{GSYdim1718,LinYu,Szo} and to the upper bounds for $N(d)$ where $d=14,16,17,18,19,20$~\cite{AzarijaMarc,Azarija95,GG18,GKMS16,GS24,GSY21,GSYdim1718,GreavesYatsyna19}.
There have also been various improvements to upper bounds for $N(d)$ in larger dimensions, including bounds from semidefinite programming~\cite{deLaatEtAl,GlazYu,KaoYu,KingTang,okudayu16,Yu17}.
We refer to Kao and Yu~\cite[Table~4]{KaoYu} for the known constructions and bounds.

Recently, the first author, Syatriadi, and Yatsyna~\cite{GSY21,GSYdim1718} determined $N(14)$, $N(16)$, and $N(17)$.
In~\cite{GS24}, the first author and Syatriadi showed that $N(18)\leqslant59$.

In dimension $19$, Asche found a system of $72$ equiangular lines~\cite[p.~124]{Taylor71}, which can be described using the Witt design~\cite[Example~5.19]{GKMS16}.
Lin and Yu~\cite[Example~2]{LinYu} proved that this system admits no further equiangular line in $\mathbb R^{19}$ (see also Yoshino~\cite[Theorem~1.1]{Yoshino}).
For the upper bound, $76$ equiangular lines in $\mathbb R^{19}$ would yield a strongly regular graph with parameters $(75,32,10,16)$, which does not exist by a result of Azarija and Marc~\cite{AzarijaMarc}.
Later, the first author, Syatriadi, and Yatsyna~\cite[Theorem~5.2]{GSY21} proved that $N(19)\leqslant74$.
However, despite a considerable amount of research since the 1970s, determining $N(19)$ had remained an open problem.
Our main result is the following.

\begin{thm}
\label{thm:main}
$N(19)=72$.
\end{thm}

Martinet~\cite[Section~3.2, Conjecture~3.1]{MartinetLines} exhibited a lattice whose minimal vectors lie on $72$ equiangular lines in dimension $19$ and conjectured that no such lattice gives more.
Our work verifies the dimension-$19$ case of Martinet's conjecture and part of a conjecture of Lin and Yu~\cite[Conjecture~3]{LinYu}.

While this paper was in preparation, Djaljapayan, Liao, and Yu posted a preprint that also establishes $N(19)=72$~\cite[Corollary~3.3]{DLY26}, together with $N(18)=57$~\cite{DLY26} and $N(20)=90$~\cite[Theorem~4.1]{DLY26}.
Their proof embeds a lattice in a positive definite even unimodular lattice of rank $24$ and uses root systems and Golay codes.
In contrast, the lattice that we use is built from the putative Seidel matrix itself and may be indefinite.
In forthcoming work~\cite{GPZ20}, the authors and their collaborators use odd unimodular lattices to show that $N(20)=90$.

We prove Theorem~\ref{thm:main} by studying Seidel matrices.
A \textbf{Seidel matrix} is a symmetric matrix with zero diagonal and all off-diagonal entries in $\{\pm1\}$.
Let $\{\mathbf v_1,\ldots,\mathbf v_n\}$ be a set of unit spanning vectors for a system of $n$ equiangular lines with common angle $\arccos(\alpha)$, where $0<\alpha<1$.
Then $\mathbf v_i^\transpose\mathbf v_j=\pm\alpha$ for all $i\ne j$.
Hence the Gram matrix for these vectors is $I+\alpha S$ for some Seidel matrix $S$; we say that $S$ corresponds to these lines.
For a square matrix $M$, we write $\Char_M(x)\coloneqq \det(xI-M)$ for its \textbf{characteristic polynomial}.

We follow the approach taken in~\cite{GS24,GSY21,GSYdim1718} for dimensions $14$, $16$, $17$, and $18$.
In view of Asche's construction, it suffices to show that $\mathbb R^{19}$ does not contain $73$ equiangular lines.
Let $S$ be a Seidel matrix corresponding to $73$ such lines.
We take advantage of modular constraints on the coefficients of the characteristic polynomial of $S$~\cite{GreavesYatsyna19} and of the fact that $S+5I$ is positive semidefinite of rank $19$ (see Lemma~\ref{lem:smallest-eigenvalue}).
Using these restrictions and the enumeration algorithm of the first author and Syatriadi~\cite{GS25}, we find $1704$ candidates for the characteristic polynomial of $S$.
We then rule out most of them using Euler graphs and refined versions of the methods of~\cite{GS24,GSY21,GSYdim1718}, namely angle vectors, interlacing, and the Jacobi identity for complementary subgraphs.
However, the difficulties in ruling out $73$ equiangular lines in $\mathbb R^{19}$ are twofold.
Firstly, the number of candidates is much larger than the $194$ for $49$ lines in dimension $17$~\cite{GSYdim1718} and the $44$ for $60$ lines in dimension $18$~\cite{GS24}.
Secondly, $70$ of the candidates pass all of the necessary conditions coming from these methods.

Interlacing and the Jacobi identity use only principal submatrices of $S$ and their cofactors.
The main tool we developed to overcome these difficulties was an even lattice constructed from the whole matrix $S$, which we call the lattice of $S$ and define in Section~\ref{sec:lattice-construction}.
Its determinant and signature depend on the characteristic polynomial of $S$.
We bound its determinant using Hermite's constant and then apply a congruence of Martinet~\cite[Corollary~6.2]{Martinet} for the signature of an even lattice of determinant $\pm2$.
Lattices have also been used to prove the nonexistence of certain tight spherical designs (see~\cite[Section~3.2 and Lemmas~3.8 and~3.9]{BMV05} and~\cite[Lemma~4.5 and Theorem~4.6]{NV13}).


Enumerating the candidates took less than $20$ minutes on a modern PC using Magma~V2.28-6~\cite{Magma}.
An independent implementation in SageMath~10.7~\cite{SageMath} produced the same list of candidates in all $363$ families (see Section~\ref{sec:enumerating-candidates}).
The Magma implementation of all the computations in this paper is available in~\cite{GPZ19code}.
Tables of polynomials and certificates referenced in the main text are given in the appendix.

The outline of the paper is as follows.
In Section~\ref{sec:cand_char_poly}, we show that the smallest eigenvalue of the putative Seidel matrix is $-5$ and enumerate the $1704$ candidates.
We then use Euler graphs to rule out two of them.
In Section~\ref{sec:interlacing}, we use certificates of infeasibility and refine the bounds of~\cite{GS24,GSYdim1718} that come from angle vectors.
We then restrict the interlacing configurations of the remaining candidates using simple eigenvalues and the fact that the entries of an interlacing configuration are integers.
Section~\ref{sec:interlacing} rules out a further $1571$ candidates.
In Section~\ref{sec:jacobi}, we apply the Jacobi identity for complementary subgraphs to restrict the off-diagonal cofactors of $xI-S$, as in~\cite{GS24}.
This rules out a further $61$ candidates.
Finally, in Section~\ref{sec:lattice}, we introduce the lattice of a Seidel matrix.
Its determinant and signature rule out $61$ of the last $70$ candidates.
For the other nine, we also use the angle vectors of $S$ and, in some cases, interlacing and the equations for the rows of the cofactor matrix from Section~\ref{sec:jacobi}.
This completes the proof of Theorem~\ref{thm:main}.

\section{Candidate characteristic polynomials}
\label{sec:cand_char_poly}

In this section, we find the smallest eigenvalue of a putative Seidel matrix corresponding to $73$ equiangular lines in $\mathbb R^{19}$ and enumerate the $1704$ candidates for its characteristic polynomial.
In Section~\ref{sec:euler}, we use Euler graphs to rule out two of these candidates.

\subsection{Enumerating candidates}\label{sec:enumerating-candidates}

Throughout, $I$, $J$, and $\mathbf 1$ denote the identity matrix, the all-ones matrix, and the all-ones column vector, respectively; their orders will be clear from the context.

Let $S$ be a Seidel matrix corresponding to $73$ equiangular lines in $\mathbb R^{19}$ with common angle $\arccos(\alpha)$.
Note that the smallest eigenvalue of $S$ is $-1/\alpha$ with multiplicity at least $73-19=54$.
By~\cite[Theorem~3.4]{lemmens73} together with~\cite[Lemma~6.1]{vanLintSeidel} and~\cite[Theorem~4.5]{lemmens73}, we must have $1/\alpha=5$.
Since $N(18)\leqslant59$~\cite{GS24}, the lines span $\mathbb R^{19}$, and hence $-5$ has multiplicity precisely $54$.
We record this result as a lemma.

\begin{lem}\label{lem:smallest-eigenvalue}
Let $S$ be a Seidel matrix corresponding to $73$ equiangular lines in $\mathbb R^{19}$.
Then the smallest eigenvalue of $S$ is $-5$ with multiplicity $54$ and
\begin{equation}\label{eq:minus-five}
 \Char_S(x)=(x+5)^{54}\phi(x),
\end{equation}
where $\phi$ is a monic integer polynomial of degree $19$ whose zeros are all greater than $-5$.
\end{lem}

The coefficients of the characteristic polynomial of a Seidel matrix satisfy certain modular constraints~\cite{GreavesYatsyna19}.
Following~\cite[Definition~2.6]{GSY21}, we say that a monic integer polynomial of degree $n$ is \textbf{type $2$} if its coefficient of $x^{n-j}$ is divisible by $2^j$ for all $j\geqslant1$ and \textbf{weakly type $2$} if this coefficient is divisible by $2^{j-1}$ for all $j\geqslant1$.
Equivalently, a monic integer polynomial $q(x)$ is weakly type $2$ if and only if $q(2x)/2^{\deg q-1}$ has integer coefficients~\cite[Section~2.2]{GSY21}.

The \textbf{underlying graph} of a Seidel matrix $S$ is the graph whose adjacency matrix is $(J-I-S)/2$.
Two Seidel matrices are \textbf{switching equivalent} if one can be obtained from the other by conjugation with a diagonal $\{\pm1\}$-matrix.
It is clear that switching equivalent matrices have the same spectrum.
The \textbf{switching class} of $S$ is the set of the underlying graphs of all Seidel matrices that are switching equivalent to $S$.
An \textbf{Euler graph} is a graph all of whose vertices have even degree.
Seidel~\cite{Seidel74} showed that the switching class of a Seidel matrix of odd order contains precisely one Euler graph (see also~\cite[Theorem~2.4]{GreavesYatsyna19}).

Let $S$ be a Seidel matrix corresponding to $73$ equiangular lines in $\mathbb R^{19}$.
In view of Lemma~\ref{lem:smallest-eigenvalue}, the next step is to find feasible polynomials for $\phi(x)=\sum_{j=0}^{19}b_jx^{19-j}$, where $\Char_S(x)=(x+5)^{54}\phi(x)$.
Obviously $b_0=1$, and using $\tr S=0$ and $\tr S^2=73\cdot72$ together with Newton's identities, we find that $b_1=-270$ and $b_2=34497$.
By~\cite[Lemmas~2.7 and~2.8]{GSY21}, the polynomial $\phi(x+15)$ is weakly type $2$, that is, the polynomial $h(t)\coloneqq 2^{-18}\phi(2t+15)$ has integer coefficients.
The polynomial $h$ has degree $19$ and top three coefficients $2$, $15$, and $36$, and it is \textbf{totally-real}, that is, all of its zeros are real.
Hence the squares of the zeros of $h$ sum to $(15/2)^2-2\cdot18=81/4$.
In particular, each zero of $h$ has absolute value at most $9/2$.

By~\cite{Seidel74}, we may assume that the underlying graph of $S$ is an Euler graph.
Then $S=J-I-2A$, where $A$ is the adjacency matrix of an Euler graph, and clearly $\Char_S(x-1)=\Char_{J-2A}(x)$.

Thus, we need to find all totally-real, integer polynomials $h$ of degree $19$ with top three coefficients $2$, $15$, and $36$ such that the polynomial
\[
 p(x)\coloneqq (x+5)^{54}2^{18}h\bigl((x-15)/2\bigr)
\]
has the following properties:
\begin{enumerate}[label=(\roman*)]
\item for all even $j$ with $4\leqslant j\leqslant72$, the coefficient of $x^{73-j}$ in $p(x-1)$ is divisible by $2^j$;
\item for all odd $j$ with $5\leqslant j\leqslant73$, the coefficient of $x^{73-j}$ in $p(x-1)$ satisfies the congruence of~\cite[Lemma~3.5, equation~(5)]{GS25}.
\end{enumerate}
We call such a polynomial $p$ a \textbf{candidate characteristic polynomial} and call $h$ its \textbf{auxiliary polynomial}.
Note that there are only finitely many such polynomials $h$, since their zeros are real and the squares of their zeros sum to $81/4$.

Both conditions follow from~\cite[Lemmas~3.8 and~3.12]{GreavesYatsyna19}.
Condition~(ii) uses the fact that $A$ is the adjacency matrix of an Euler graph and comes from the congruence of Harary and Schwenk~\cite[Corollary~5a]{HararySchwenk} for closed walks (see also~\cite[Theorem~2.5]{GreavesPhan} and~\cite[Lemma~2.7]{GreavesYatsyna19}).

Condition~(i) can be expressed directly in terms of $h$.
Indeed, the coefficient of $t^{73-j}$ in $2^{-72}p(2t-1)=(t+2)^{54}h(t-8)$ is $2^{1-j}$ times the coefficient of $x^{73-j}$ in $p(x-1)$.
In particular, $p(x-1)$ is weakly type $2$.
The divisibility in~(i) also holds for $j=0$ and $j=2$, since the leading coefficient of $2^{-72}p(2t-1)$ is $2$ and the coefficient of $x^{71}$ in $p(x-1)$ is zero.
It follows that condition~(i) holds if and only if every odd power of $t$ has an even coefficient in $(t+2)^{54}h(t-8)$.
Since $(t+2)^{54}h(t-8)\equiv t^{54}h(t)\pmod2$, this is the case if and only if the reduction of $h$ modulo $2$ is a square in $\mathbb F_2[t]$.
In the remainder of the paper, we will often use $h$ instead of $p$.

To find all candidate characteristic polynomials, we employ Algorithm~6 (\texttt{FeasiblePartial}) of~\cite[Section~3.2]{GS25}, which is based on an algorithm developed by McKee and Smyth (see~\cite[Section~3.2]{McKeeSmyth04}, \cite[Section~2.3]{GSY21}, or~\cite[Section~2.1]{GS24}).

Let $p$ be a candidate characteristic polynomial.
We write
\[
 h(t)=(t+1)^a t^b(t^2+t-1)^c g(t),
\]
where $a$, $b$, and $c$ are nonnegative integers and $g$ is an integer polynomial coprime to $t(t+1)(t^2+t-1)$.
Let $k=\deg g=19-a-b-2c$.
We call $(a,b,c)$ the \textbf{multiplicity triple} of $p$.
Note that $k\geqslant1$.
Indeed, if $k=0$ then $g=2$ and every coefficient of $h$ is even, which is impossible since the coefficient of $t^{18}$ is $15$.
The next lemma gives necessary conditions on the multiplicity triple of a candidate characteristic polynomial.

\begin{lem}\label{lem:triple-bounds}
Let $p$ be a candidate characteristic polynomial with multiplicity triple $(a,b,c)$.
Let $\theta_1,\ldots,\theta_k$ be the zeros of $g$ (with multiplicity) and let $z_i=\theta_i(\theta_i+1)$ for $1\leqslant i\leqslant k$.
Then
\begin{enumerate}[label=(\roman*)]
\item $(a+c-15/2)^2\leqslant k(81/4-a-3c)$, with equality when $k=1$;
\item $z_i\geqslant-1/4$ for all $i$, and $\sum_{i=1}^kz_i=(51-8c)/4$;
\item $\prod_{i=1}^k|z_i|\geqslant1/4$ and $\prod_{i=1}^k|z_i-1|\geqslant1/4$.
\end{enumerate}
\end{lem}

\begin{proof}
From the top three coefficients of $h$, we obtain
\[
 \sum_{i=1}^k\theta_i=a+c-15/2,\qquad \sum_{i=1}^k\theta_i^2=81/4-a-3c.
\]
By the Cauchy-Schwarz inequality, we have $\bigl(\sum_{i=1}^k\theta_i\bigr)^2\leqslant k\sum_{i=1}^k\theta_i^2$, with equality when $k=1$, which yields~(i).
Part~(ii) follows since $\sum_{i=1}^kz_i=\sum_{i=1}^k\theta_i^2+\sum_{i=1}^k\theta_i$ and $\theta(\theta+1)\geqslant-1/4$ for all real numbers $\theta$.

Observe that $4\prod_{i=1}^kz_i=g(0)g(-1)$ and that $4\prod_{i=1}^k(z_i-1)$ is the resultant of $t^2+t-1$ and $g$.
The zeros of $t+1$, $t$, and $t^2+t-1$ are precisely the real numbers $\theta$ with $\theta(\theta+1)\in\{0,1\}$.
Since $g$ is coprime to $t(t+1)(t^2+t-1)$, no $z_i$ is equal to $0$ or $1$.
Therefore both of these numbers are nonzero integers, which yields~(iii).
\end{proof}

Using Lemma~\ref{lem:triple-bounds}, we find that there are $363$ possible multiplicity triples, each with $k\leqslant11$ (see Remark~\ref{rem:enumeration}).
Hence the candidates are partitioned into $363$ families, one for each of these triples.
For each family, we employ Algorithm~6 to enumerate the remaining coefficients of $g$, and we check the conditions on each coefficient of $p(x-1)$ once it is determined.
We refer to~\cite{GS25} for details.

\begin{remark}\label{rem:enumeration}
When applying Algorithm~6 of~\cite{GS25}, we take $(n,q(x),\delta)=(73,(x+5)^{54},73)$.
With $\delta=73$, the conditions are imposed on all coefficients of $p(x-1)$, including its constant term.
To apply parts~(ii) and~(iii) of Lemma~\ref{lem:triple-bounds}, we divide the $z_i$ into three groups according to whether they lie in $[-1/4,0)$, $(0,1)$, or $(1,\infty)$.
We fix the number of $z_i$ in each group and an interval $[j/16,(j+1)/16]$ containing the mean of the $z_i$ in $(0,1)$, where $j\in\{0,\ldots,15\}$.
Then part~(ii) gives bounds for the mean of the $z_i$ in $(1,\infty)$, and, using the inequality of arithmetic and geometric means within each group, we obtain upper bounds for both products in~(iii).
We rule out a multiplicity triple if, for every such choice, either~(ii) cannot hold or one of these upper bounds is less than $1/4$.
We find that $539$ multiplicity triples satisfy~(i), and $363$ of them are not ruled out in this way.
\end{remark}

Write $g(t)=\sum_{j=0}^kd_jt^{k-j}$.
Equating the top three coefficients of $h$, we obtain $d_0=2$ and $d_1=15-2(a+c)$, and, if $k\geqslant2$, also $d_2=(a+c-7)^2+2c-13$.

Therefore a candidate characteristic polynomial $p$ is determined by its multiplicity triple $(a,b,c)$ together with the coefficients $d_3,\ldots,d_k$.
We call $[a,b,c\mid d_3,\ldots,d_k]$ the \textbf{coefficient label} of $p$.
If $k\leqslant2$ then the triple $(a,b,c)$ determines all coefficients of $g$.
In this case, we write the coefficient label as $[a,b,c\mid\varnothing]$.
Of the $363$ triples, $173$ give rise to at least one candidate.
For $k=1,\ldots,9$, the numbers of such triples are $4$, $20$, $36$, $32$, $28$, $24$, $16$, $8$, and $5$, and the numbers of candidates are $4$, $20$, $115$, $276$, $519$, $396$, $321$, $30$, and $23$, respectively.

We number the candidates $p_0,\ldots,p_{1703}$ so that their coefficient labels are in increasing lexicographical order.
The same order is used in~\cite{GPZ19code}.

For example, $p_0$ has coefficient label $[0,6,6\mid\varnothing]$.
The coefficient labels of $p_{73}$ and $p_{74}$ are $[0,16,0\mid27]$ and $[0,16,0\mid28]$, respectively.
The candidate $p_{60}$ has coefficient label $[0,14,0\mid20,-32,-32]$.
Its auxiliary polynomial is
\[
 h(t)=t^{14}(2t^5+15t^4+36t^3+20t^2-32t-32).
\]

We list the result of our computations in the following theorem.

\begin{thm}
\label{thm:candpols}
Let $S$ be a Seidel matrix corresponding to $73$ equiangular lines in $\mathbb R^{19}$.
Then
\begin{enumerate}[label=(\roman*)]
\item $\Char_S(x)\in\{(x+5)^{54}(x-9)^{2}(x-12)(x-15)^{16},(x+5)^{54}(x-8)(x-11)^{2}(x-15)^{16}\}$,
\item $\Char_S(x)$ is one of the $347$ polynomials listed in Table~\ref{tab:ind1}, one of the $647$ polynomials listed in Table~\ref{tab:eigenspace-exclusions}, one of the $558$ polynomials listed in Table~\ref{tab:ind2}, or one of the $19$ polynomials listed in Table~\ref{tab:ind3},
\item $\Char_S(x)$ is one of the $61$ polynomials listed in Table~\ref{tab:ind4},
\item $\Char_S(x)$ is one of the $61$ polynomials listed in Table~\ref{tab:lattice-moved},
\item or $\Char_S(x)$ is one of the following $9$ polynomials:
\begin{align*}
 p_{59}(x)&=(x+5)^{54}(x-9)(x-11)^{2}(x-12)(x-15)^{14}(x-17),\\
 p_{60}(x)&=(x+5)^{54}(x-11)^{2}(x-15)^{14}(x^3-38x^2+465x-1832),\\
 p_{112}(x)&=(x+5)^{54}(x-11)^{2}(x-13)(x-15)^{14}(x^2-25x+140),\\
 p_{304}(x)&=(x+5)^{54}(x-13)^{2}(x-15)^{12}(x^2-26x+161)(x^3-38x^2+465x-1844),\\
 p_{307}(x)&=(x+5)^{54}(x-9)(x-11)^{2}(x-13)^{2}(x-15)^{12}(x-16)(x-17),\\
 p_{313}(x)&=(x+5)^{54}(x-12)(x-13)^{2}(x-15)^{12}(x^2-26x+157)^{2},\\
 p_{340}(x)&=(x+5)^{54}(x-11)^{2}(x-13)^{2}(x-15)^{13}(x^2-27x+164),\\
 p_{414}(x)&=(x+5)^{54}(x-13)^{3}(x-15)^{10}(x^2-26x+161)^{2}(x^2-29x+200),\\
 p_{1299}(x)&=(x+5)^{54}(x-13)^{6}(x-15)^{8}(x-17)(x^4-55x^3+1111x^2-9757x+31452).
\end{align*}
\end{enumerate}
\end{thm}

In the statement of Theorem~\ref{thm:candpols}, we have put the $1704$ candidates into five groups.
The grouping is based on the techniques we use to rule them out.
We rule out the candidates in parts~(i), (ii), and~(iii) in Section~\ref{sec:euler}, Section~\ref{sec:interlacing}, and Section~\ref{sec:jacobi}, respectively, and those in parts~(iv) and~(v) in Section~\ref{sec:lattice}.
The Magma file~\cite{GPZ19code} contains code that enumerates the candidates in each of the $363$ families and verifies that each of the $1704$ polynomials obtained is a candidate characteristic polynomial.

\subsection{Euler graphs}
\label{sec:euler}

The candidates $p_{73}(x)=(x+5)^{54}(x-9)^{2}(x-12)(x-15)^{16}$ and $p_{74}(x)=(x+5)^{54}(x-8)(x-11)^{2}(x-15)^{16}$ in part~(i) of Theorem~\ref{thm:candpols} both have $15$ as a zero of multiplicity $16$.
In a spectral sense, they are close to the characteristic polynomial $(x+5)^{57}(x-15)^{19}$ of a putative Seidel matrix corresponding to $76$ equiangular lines in $\mathbb R^{19}$.
Indeed, it is straightforward to show that if there exists a Seidel matrix $S$ with characteristic polynomial $(x+5)^{57}(x-15)^{19}$, then a principal submatrix of $S$ obtained by deleting three rows and columns would have characteristic polynomial equal to either $p_{73}$ or $p_{74}$.
In this subsection, we use the nonexistence of $76$ equiangular lines in $\mathbb R^{19}$ to prove the following lemma.

\begin{lem}\label{lem:euler15}
Let $S$ be a Seidel matrix corresponding to $73$ equiangular lines in $\mathbb R^{19}$.
Then the largest eigenvalue of $S$ is greater than $15$.
\end{lem}

Since $15$ is the largest zero of both $p_{73}$ and $p_{74}$, Lemma~\ref{lem:euler15} rules them out.

First we need a structural result for positive semidefinite integer matrices with constant diagonal $3$.
For a positive integer $m$ and integer matrices $M_1$ and $M_2$ of the same size, we write $M_1\equiv_mM_2$ if, for all $i$ and $j$, the $(i,j)$-entry of $M_1$ is congruent to the $(i,j)$-entry of $M_2$ modulo $m$.

\begin{lem}\label{lem:psd-pm1}
Let $M$ be a positive semidefinite integer matrix of order $n$ with constant diagonal $3$ such that $M\equiv_43J$.
Then $M=WW^\transpose$ for some $n\times3$ $\{\pm1\}$-matrix $W$.
\end{lem}

\begin{proof}
Since $M$ is positive semidefinite with constant diagonal $3$, each off-diagonal entry of $M$ has absolute value at most $3$.
Hence each entry of $M$ is in $\{-1,3\}$.
Now we claim that the relation where $i\sim j$ when $M_{ij}=3$ is an equivalence relation.
Indeed, by~\cite[Lemma~4.1]{GG18}, if $i\sim j$ then the $i$th and $j$th rows of $M$ are equal.
Let $\Omega$ be the partition of $\{1,\ldots,n\}$ whose parts are the equivalence classes of this relation.
Choosing one element from each part of $\Omega$, we obtain a principal submatrix $4I-J$ of $M$ of order $|\Omega|$, which has eigenvalue $4-|\Omega|$.
Since every principal submatrix of $M$ is positive semidefinite, we have $|\Omega|\leqslant4$.
Now choose distinct vectors from $(1,1,1)$, $(1,-1,-1)$, $(-1,1,-1)$, and $(-1,-1,1)$, one for each part of $\Omega$, and let $W$ be the $n\times3$ matrix whose $i$th row is the vector chosen for the part of $\Omega$ containing $i$.
Since any two of these four vectors have inner product $-1$, we have $M=WW^\transpose$.
\end{proof}

We will also need the following lemma.

\begin{lem}\label{lem:integral-B}
Let $S$ be a Seidel matrix of odd order $n$ and let $W$ be an $n\times3$ $\{\pm1\}$-matrix of rank $3$.
Suppose that $SW=WB$ for some $3\times3$ matrix $B$.
Then $B$ is an integer matrix.
\end{lem}

\begin{proof}
Since $W$ has rank $3$, it has an invertible $3\times3$ submatrix $W_0$.
Let $(SW)_0$ be the submatrix of $SW$ formed by the same rows as $W_0$, so that $B=W_0^{-1}(SW)_0$.
The determinant of a $\{\pm1\}$-matrix of order $3$ is divisible by $4$ and, by Hadamard's inequality, has absolute value at most $3^{3/2}<8$.
Hence $\det W_0=\pm4$.
Furthermore, all $2\times2$ minors of $W_0$ are even, and each entry of $SW$ is a sum of $n-1$ terms $\pm1$, which is even since $n$ is odd.
Therefore $B=\pm\tfrac14\operatorname{adj}(W_0)(SW)_0$ is an integer matrix, where $\operatorname{adj}(W_0)$ denotes the adjugate matrix of $W_0$.
\end{proof}

Following~\cite[Section~2]{GG18}, for a Seidel matrix $S$ of order $73$, we define the matrix
\[
 M_S(15,-5)\coloneqq-(S-15I)(S+5I).
\]
Note that, if the eigenvalues of $S$ lie in the interval $[-5,15]$, then $M_S(15,-5)$ is positive semidefinite.
Since the diagonal entries of $S^2$ and $S$ are all $72$ and $0$, respectively, the diagonal entries of $M_S(15,-5)$ are each equal to $75-72=3$.
Furthermore, if the underlying graph of $S$ is an Euler graph then, by~\cite[Lemma~8.1]{GSYdim1718}, we have $(S-15I)(S+5I)\equiv_4(73-2-15+5)J=61J$, and hence $M_S(15,-5)\equiv_43J$.
Now we employ Lemmas~\ref{lem:psd-pm1} and~\ref{lem:integral-B} to show that, in this case, $S$ can be extended to a Seidel matrix of order $76$ with characteristic polynomial $(x+5)^{57}(x-15)^{19}$.

\begin{lem}\label{lem:euler-extension}
Let $S$ be a Seidel matrix of order $73$ whose underlying graph is an Euler graph.
Suppose that the smallest eigenvalue of $S$ is $-5$ with multiplicity $54$ and the largest eigenvalue of $S$ is at most $15$.
Then there exist a $73\times3$ $\{\pm1\}$-matrix $W$ and a Seidel matrix $S_0$ of order $3$ such that the Seidel matrix
\[
 X\coloneqq\begin{pmatrix}S&W\\ W^\transpose&S_0\end{pmatrix}
\]
has characteristic polynomial $(x+5)^{57}(x-15)^{19}$.
\end{lem}

\begin{proof}
Since the eigenvalues of $S$ lie in $[-5,15]$ and the underlying graph of $S$ is an Euler graph, the matrix $M_S(15,-5)$ is positive semidefinite with constant diagonal $3$ and $M_S(15,-5)\equiv_43J$.
By Lemma~\ref{lem:psd-pm1}, we have $M_S(15,-5)=WW^\transpose$ for some $73\times3$ $\{\pm1\}$-matrix $W$.

Let $\lambda_1,\ldots,\lambda_{19}$ be the $19$ other eigenvalues of $S$, which satisfy the inequalities $-5<\lambda_1\leqslant\cdots\leqslant\lambda_{19}\leqslant15$.
Since $\tr S=0$ and $\tr S^2=73\cdot72$, we have
\begin{align*}
 \sum_{i=1}^{19}\lambda_i&=54\cdot5=270,\\
 \sum_{i=1}^{19}\lambda_i^2&=73\cdot72-54\cdot5^2=3906.
\end{align*}
Hence $\sum_{i=1}^{19}(15-\lambda_i)=15$ and $\sum_{i=1}^{19}(15-\lambda_i)^2=81$.
By the Cauchy-Schwarz inequality, since $15^2>2\cdot81$, at least three of the numbers $15-\lambda_i$ are nonzero.
On the other hand, the eigenvalues of $M_S(15,-5)$ are $0$, with multiplicity $54$, and $(15-\lambda_i)(\lambda_i+5)$ for $1\leqslant i\leqslant19$.
Hence the number of nonzero $15-\lambda_i$ is the rank of $M_S(15,-5)$, which is equal to the rank of $W$ and hence at most $3$.
Therefore $\lambda_1,\lambda_2,\lambda_3<15$, $\lambda_4=\cdots=\lambda_{19}=15$, and $W$ has rank $3$.

The matrix $M_S(15,-5)$ is a polynomial in $S$, and so $SWW^\transpose=WW^\transpose S$.
Since $W$ has rank $3$, the matrix $W^\transpose W$ is invertible.
Multiplying both sides of $SWW^\transpose=WW^\transpose S$ from the right by $W(W^\transpose W)^{-1}$ yields $SW=WB$, where $B\coloneqq W^\transpose SW(W^\transpose W)^{-1}$.
Moreover, $WBW^\transpose=SWW^\transpose$ is symmetric, and hence so is $B$.
By Lemma~\ref{lem:integral-B}, the matrix $B$ is an integer matrix.

Next we determine $B$.
From $SW=WB$, we obtain $WW^\transpose W=M_S(15,-5)W=W(15I-B)(B+5I)$.
Hence $W^\transpose W=(15I-B)(B+5I)=100I-(B-5I)^2$, since $W^\transpose W$ is invertible.
The diagonal entries of $W^\transpose W$ are each equal to $73$ and $B$ is symmetric, so the sum of the squares of the entries in each row of the integer matrix $B-5I$ is equal to $100-73=27$.
In particular, each diagonal entry of $B-5I$ has absolute value at most $5$.
The columns of $W$ span the column space of $M_S(15,-5)$, which is the sum of the eigenspaces of $S$ for its three eigenvalues in $(-5,15)$.
It follows from $SW=WB$ that these three eigenvalues are the eigenvalues of $B$.
They sum to $54\cdot5-16\cdot15=30$, since $\tr S=0$, and hence $\tr(B-5I)=15$.
Therefore each diagonal entry of $B-5I$ is equal to $5$, and each off-diagonal entry of $B-5I$ is equal to $\pm1$.

Thus we can write $B=10I-S_0$, where $S_0$ is a Seidel matrix of order $3$.
Then $SW=WB$ becomes $SW+WS_0=10W$.
Furthermore, $W^\transpose W=(15I-S_0)(S_0+5I)$ since $15I-S_0=B+5I$ and $S_0+5I=15I-B$.
Using these identities and $WW^\transpose=-(S-15I)(S+5I)$, it is straightforward to check that $X^2=10X+75I$.
Hence the eigenvalues of $X$ lie in $\{-5,15\}$, and since $X$ has order $76$ and trace $0$, their multiplicities are $57$ and $19$, respectively.
\end{proof}

Finally, we can complete the proof of Lemma~\ref{lem:euler15}.
Let $S$ be a Seidel matrix corresponding to $73$ equiangular lines in $\mathbb R^{19}$.
By Lemma~\ref{lem:smallest-eigenvalue}, the smallest eigenvalue of $S$ is $-5$ with multiplicity $54$.
For the sake of contradiction, suppose that the largest eigenvalue of $S$ is at most $15$.
Since switching equivalent matrices have the same spectrum, we may assume that the underlying graph of $S$ is the unique Euler graph contained in the switching class of $S$.
Then Lemma~\ref{lem:euler-extension} gives a Seidel matrix of order $76$ with characteristic polynomial $(x+5)^{57}(x-15)^{19}$.
Since its smallest eigenvalue $-5$ has multiplicity $76-19=57$, we can construct a system of $76$ equiangular lines in $\mathbb R^{19}$ with common angle $\arccos(1/5)$ (see~\cite{vanLintSeidel}).
This contradicts the bound $N(19)\leqslant74$ of~\cite[Theorem~5.2]{GSY21} and completes the proof of Lemma~\ref{lem:euler15}.

To complete the proof of Theorem~\ref{thm:main}, it remains to rule out the other $1702$ candidates in Theorem~\ref{thm:candpols}.

\section{Interlacing characteristic polynomials}
\label{sec:interlacing}

In this section, we rule out the $1571$ candidates in Tables~\ref{tab:ind1}, \ref{tab:eigenspace-exclusions}, \ref{tab:ind2}, and~\ref{tab:ind3}.
Our main approach, just as in~\cite{GSY21,GSYdim1718,GS24}, is to consider the principal submatrices of a putative Seidel matrix and their characteristic polynomials.
In Section~\ref{sec:configurations}, we recall interlacing characteristic polynomials and interlacing configurations.
In Sections~\ref{sec:infeasibility}--\ref{sec:retained}, we gradually introduce more tools that allow us to rule out these candidates.

\subsection{Interlacing configurations}
\label{sec:configurations}

Let $M$ be a real symmetric matrix of order $n$.
For a subset $\mathcal U$ of $\{1,\ldots,n\}$, we denote by $M[\mathcal U]$ the principal submatrix of $M$ whose rows and columns are indexed by $\mathcal U$.
We use $\overline{\mathcal U}$ to denote the set complement of $\mathcal U$ in $\{1,\ldots,n\}$.
If $\mathcal U=\{i\}$ then we merely write $M[\bar i]$ for $M[\overline{\mathcal U}]$, which is the principal submatrix of $M$ obtained by deleting its $i$th row and column.
Cauchy's interlacing theorem, below, provides bounds for the eigenvalues of principal submatrices of $M$.

\begin{thm}[\cite{Cau:Interlace,Fisk:Interlace05,Hwang:Interlace04}]\label{thm:cauchy}
Let $M$ be a real symmetric matrix of order $n$ having eigenvalues $\lambda_1\leqslant\cdots\leqslant\lambda_n$ and suppose $M[\bar i]$, for some $i\in\{1,\ldots,n\}$, has eigenvalues $\mu_1\leqslant\cdots\leqslant\mu_{n-1}$.
Then
\[
 \lambda_1\leqslant\mu_1\leqslant\lambda_2\leqslant\cdots\leqslant\lambda_{n-1}\leqslant\mu_{n-1}\leqslant\lambda_n .
\]
\end{thm}

Given $n\in\mathbb N$ and polynomials $p(x)=\prod_{i=1}^{n}(x-\lambda_i)$ and $q(x)=\prod_{i=1}^{n-1}(x-\mu_i)$ such that $\lambda_1\leqslant\cdots\leqslant\lambda_n$ and $\mu_1\leqslant\cdots\leqslant\mu_{n-1}$, we say that $q$ \textbf{interlaces} $p$ if $\lambda_1\leqslant\mu_1\leqslant\lambda_2\leqslant\cdots\leqslant\mu_{n-1}\leqslant\lambda_n$.
Let $p'(x)$ denote the derivative of a polynomial $p(x)$.
The next result is a condition on the sum of the characteristic polynomials of principal submatrices of a matrix.

\begin{thm}[{\cite[p.~116]{thompson1968principal}}]\label{thm:thompson}
Let $M$ be a real symmetric matrix of order $n$.
Then
\begin{equation}\label{eq:principal-derivative}
 \sum_{i=1}^n\Char_{M[\bar i]}(x)=\Char_M'(x).
\end{equation}
\end{thm}

We write $\Lambda_p$ for the set of distinct zeros of a totally-real polynomial $p(x)$ and define the polynomials $\Min_p(x)\coloneqq\prod_{\lambda\in\Lambda_p}(x-\lambda)$, $\Quo_p(x)\coloneqq p(x)/\Min_p(x)$, and $\Res_p(x)\coloneqq p'(x)/\Quo_p(x)$.
Note that $\Quo_p(x)$ divides $p'(x)$, and so $\Res_p(x)$ is a polynomial.

Let $p$ be a candidate characteristic polynomial, let $e$ be the degree of $\Min_p(x)$, and suppose $S$ is a Seidel matrix such that $\Char_S(x)=p(x)$.
Let $i\in\{1,\ldots,73\}$.
By Theorem~\ref{thm:cauchy}, the polynomial $\Char_{S[\bar i]}(x)$ interlaces $p(x)$.
Hence we can write $\Char_{S[\bar i]}(x)=\Quo_p(x)f(x)$, where $f(x)$ is a monic integer polynomial of degree $e-1$ that interlaces $\Min_p(x)$ (see~\cite[Section~4]{GSYdim1718} or~\cite[Proposition~4.2]{GS25}).
We want to find an exhaustive list of all possibilities for the polynomial $\Char_{S[\bar i]}(x)$.

Since $S[\bar i]$ is a Seidel matrix of order $72$, we have $\tr S[\bar i]=0$ and $\tr S[\bar i]^2=72\cdot71$.
Hence the top three coefficients of $\Char_{S[\bar i]}(x)$ are $1$, $0$, and $-\binom{72}{2}$.
By~\cite[Lemma~2.7]{GSY21}, the polynomial $\Char_{S[\bar i]}(x-1) = \Quo_p(x-1)f(x-1)$ is type~$2$ since $72$ is even.
By~\cite[Lemma~2.8]{GSY21}, the polynomial $f(x-1)$ is also type~$2$.
Thus, we need to find all totally-real, integer polynomials $f(x)$ of degree $e-1$ with the following properties:
\begin{enumerate}[label=(\roman*)]
\item the top three coefficients of $\Quo_p(x)f(x)$ are $1$, $0$, and $-\binom{72}{2}$,
\item $f(x)$ interlaces $\Min_p(x)$,
\item $f(x-1)$ is type~$2$.
\end{enumerate}
Each polynomial $\Quo_p(x)f(x)$, where $f(x)$ has properties~(i)--(iii), is called an \textbf{interlacing characteristic polynomial} for $p(x)$.
Denote by $\Deck(p)$ the set of all interlacing characteristic polynomials for $p(x)$, which is finite by~\cite[Proposition~2.8]{GS25}.
The next lemma follows from Theorem~\ref{thm:thompson}, since $\Char_{S[\bar i]}(x)\in\Deck(p)$ for all $i\in\{1,\ldots,73\}$.

\begin{lem}[{cf.~\cite[Lemma~2.6]{GS24}}]\label{lem:deck}
Let $p$ be a candidate characteristic polynomial and suppose $p(x)$ is the characteristic polynomial of a Seidel matrix $S$.
For each $\mathfrak f(x)\in\Deck(p)$, let $n_{\mathfrak f}$ be the cardinality of the set $\{i\in\{1,\ldots,73\}:\Char_{S[\bar i]}(x)=\mathfrak f(x)\}$.
Then
\begin{equation}\label{eq:sumofsubpoly}
 \sum_{\mathfrak f\in\Deck(p)}n_{\mathfrak f}\,\mathfrak f(x)=p'(x).
\end{equation}
\end{lem}

A vector $\mathbf n$ of nonnegative integers indexed by $\Deck(p)$ is called an \textbf{interlacing configuration} for $p(x)$ if its entries $n_{\mathfrak f}$ satisfy~\eqref{eq:sumofsubpoly}.
By Lemma~\ref{lem:deck}, the vector whose $\mathfrak f(x)$-entry is $n_{\mathfrak f}$ for each $\mathfrak f(x)\in\Deck(p)$ is an interlacing configuration for $p(x)$, which we call the interlacing configuration of $S$.
Thus, to show that no Seidel matrix $S$ exists having $\Char_S(x)=p(x)$, it suffices to show that $p(x)$ does not have an interlacing configuration.
Dividing both sides of~\eqref{eq:sumofsubpoly} by $\Quo_p(x)$, we see that each interlacing configuration for $p(x)$ satisfies
\begin{equation}\label{eq:reduced-multiplicities}
 \sum_{\mathfrak f\in\Deck(p)}n_{\mathfrak f}f(x)=\Res_p(x).
\end{equation}

If $p$ is a candidate characteristic polynomial, we define $\mathsf p(t)\coloneqq2^{-73}p(2t+15)$.
For each $\mathfrak f(x)\in\Deck(p)$, denote by $f(x)$, the polynomial $\mathfrak f(x)/\Quo_p(x)$ and define $\mathsf f(t)\coloneqq2^{1-e}f(2t+15)$, where $e=\deg\Min_p$.
Similar to the enumeration in Section~\ref{sec:enumerating-candidates}, we enumerate all possible $f(x)$ indirectly by enumerating all possible $\mathsf f(t)$.
Since $f(x-1)$ is type~$2$ and $2t+15=2(t+8)-1$, the polynomial $\mathsf f(t)$ has integer coefficients (see~\cite[Section~2.2]{GSY21}).
Observe that
\begin{equation}\label{eq:shifted-common-factor}
 \Min_{\mathsf p}(t)=2^{-e}\Min_p(2t+15)\quad\text{and}\quad\Quo_{\mathsf p}(t)=2^{e-73}\Quo_p(2t+15).
\end{equation}
Hence $\mathsf f(t)$ interlaces $\Min_{\mathsf p}(t)$, since $f(x)$ interlaces $\Min_p(x)$.
Let $m_1,\ldots,m_e$ be rational numbers such that $\Min_{\mathsf p}(t)=t^e+m_1t^{e-1}+\cdots+m_e$.
Using~\cite[Lemma~4.3]{GS25}, we obtain
\begin{equation}\label{eq:leading-deletion}
 \mathsf f(t)=t^{e-1}+\Bigl(m_1-\frac{15}{2}\Bigr)t^{e-2}+\Bigl(m_2-\frac{15m_1}{2}+\frac{297}{4}\Bigr)t^{e-3}+\cdots.
\end{equation}

To construct $\Deck(p)$, we find all monic integer polynomials of degree $e-1$ that interlace $\Min_{\mathsf p}(t)$ and satisfy~\eqref{eq:leading-deletion}.
To do this, we employ Algorithm~7 (\texttt{InterlacingEven}) of~\cite{GS25}, with the polynomial $f(x-1)$ there replaced by $\mathsf f(t)$.
Let $\tau_1<\cdots<\tau_e$ be the zeros of $\Min_{\mathsf p}(t)$.
Each monic polynomial $q(t)$ of degree $e-1$ can be written as
\[
 q(t)=\sum_{j=1}^{e}\frac{q(\tau_j)}{\Min_{\mathsf p}'(\tau_j)}\cdot\frac{\Min_{\mathsf p}(t)}{t-\tau_j},
\]
where the coefficients $q(\tau_j)/\Min_{\mathsf p}'(\tau_j)$ sum to $1$.
The polynomial $q(t)$ interlaces $\Min_{\mathsf p}(t)$ if and only if these coefficients are nonnegative (see~\cite[Lemma~1.20 and Remark~1.21]{Fisk06}; cf.~\cite[Theorem~4.4]{GS25}), that is,
\begin{equation}\label{eq:interlacing-signs}
 q(\tau_j)/\Min_{\mathsf p}'(\tau_j)\geqslant0\quad\text{for all }j\in\{1,\ldots,e\}.
\end{equation}
The top three coefficients of $\mathsf f(t)$ are given by~\eqref{eq:leading-deletion}, and its other coefficients are integers.
Hence we can apply linear programming using~\eqref{eq:interlacing-signs} to recursively determine bounds for the remaining coefficients of $\mathsf f(t)$ (see~\cite[Section~4]{GS25} and Remark~\ref{rem:coefficient-bounds}).
Substituting $t$ with $(x-15)/2$ in each polynomial found and multiplying by $2^{e-1}\Quo_p(x)$, we obtain $\Deck(p)$.

\begin{remark}\label{rem:coefficient-bounds}
In our computations, we also use the following bounds, which we evaluate in exact arithmetic.
Let $3\leqslant s<e-1$ and let $\Theta$ be an $s$-subset of $\{\tau_1,\ldots,\tau_e\}$.
For each $j\in\{1,\ldots,e\}$, the coefficient of $z^s$ in the power series $z^{e-1}\bigl(\Min_{\mathsf p}(1/z)/(1/z-\tau_j)\bigr)/\prod_{\tau\notin\Theta}(1-\tau z)$ is equal to $\prod_{\tau\in\Theta}(\tau_j-\tau)$.
Let $q(t)$ be a monic polynomial of degree $e-1$ that interlaces $\Min_{\mathsf p}(t)$.
By~\eqref{eq:interlacing-signs}, the coefficient of $z^s$ in $z^{e-1}q(1/z)/\prod_{\tau\notin\Theta}(1-\tau z)$ is nonnegative when $\Theta=\{\tau_1,\ldots,\tau_s\}$ and nonpositive when $\Theta=\{\tau_1,\ldots,\tau_{s-1},\tau_e\}$.
Once the coefficients of $t^{e-1},\ldots,t^{e-s}$ in $q(t)$ are fixed, this gives a lower and an upper bound for the coefficient of $t^{e-1-s}$.
For the constant coefficient, we check~\eqref{eq:interlacing-signs} directly.
\end{remark}

Next, we substitute $x$ with $2t+15$ in~\eqref{eq:reduced-multiplicities} and multiply both sides by $2^{1-e}$.
Since $\mathsf p'(t)=2^{-72}p'(2t+15)$, we have $\Res_{\mathsf p}(t)=2^{1-e}\Res_p(2t+15)$ by~\eqref{eq:shifted-common-factor}.
Hence
\begin{equation}\label{eq:shifted-derivative}
 \sum_{\mathfrak f\in\Deck(p)}n_{\mathfrak f}\mathsf f(t)=\Res_{\mathsf p}(t)\quad\text{and}\quad\sum_{\mathfrak f\in\Deck(p)}n_{\mathfrak f}=73.
\end{equation}
Comparing the leading coefficients in the first equation, we obtain the second, since each $\mathsf f(t)$ is monic and $\Res_{\mathsf p}(t)$ has leading coefficient $73$.

Note that $\mathsf p(t)$ is not an integer polynomial, since its coefficient of $t^{72}$ is $73\cdot15/2=1095/2$.
We will require the following lemma in Sections~\ref{sec:eigenspaces} and~\ref{sec:compat}.

\begin{lem}\label{lem:shifted-integral}
Let $p$ be a candidate characteristic polynomial.
Then $\Quo_{\mathsf p}(t)$ is a monic integer polynomial and $\Res_{\mathsf p}(t)$ is an integer polynomial.
\end{lem}

\begin{proof}
Since the top two coefficients of $h$ are $2$ and $15$, the content of $h$, that is, the greatest common divisor of its coefficients, is $1$.
Since the content is multiplicative, the polynomial $2\mathsf p(t)=(t+10)^{54}h(t)$ also has content equal to $1$, and its leading coefficient is $2$.
Hence each irreducible factor of $2\mathsf p(t)$ in $\mathbb Z[t]$ with positive leading coefficient that occurs at least twice is monic.
Since $\Quo_{\mathsf p}(t)=\gcd(\mathsf p(t),\mathsf p'(t))$ is the product of these factors, each with its multiplicity reduced by one, it is a monic integer polynomial.
By Section~\ref{sec:enumerating-candidates}, the reduction of $h$ modulo $2$ is a square in $\mathbb F_2[t]$.
Hence so is the reduction of $2\mathsf p(t)$, whose derivative is therefore zero.
That is, $2\mathsf p'(t)$ has even coefficients, which means that $\mathsf p'(t)$ is an integer polynomial.
Since $\Quo_{\mathsf p}(t)$ is monic, it follows that $\Res_{\mathsf p}(t)=\mathsf p'(t)/\Quo_{\mathsf p}(t)$ is also an integer polynomial.
\end{proof}

\subsection{Certificates of infeasibility}
\label{sec:infeasibility}

First, we rule out the $347$ candidates in Table~\ref{tab:ind1} using certificates of infeasibility, which we define below.
Let $p$ be a candidate characteristic polynomial.
For a polynomial $q(t)$, we write $\operatorname{coeff}_j(q)$ for the coefficient of $t^j$ in $q(t)$.
Following~\cite{GS24}, the \textbf{coefficient vector} of a polynomial $q(t)$ of degree at most $e-1$ is defined to be the (row) vector $\operatorname{Coeff}(q)\coloneqq(\operatorname{coeff}_{e-1}(q),\ldots,\operatorname{coeff}_0(q))$.
We write $\Deck(p)=\{\mathfrak f_0(x),\mathfrak f_1(x),\ldots\}$ and merely write $n_a$ and $\mathsf f_a(t)$ for $n_{\mathfrak f}$ and $\mathsf f(t)$ with $\mathfrak f=\mathfrak f_a$.
We number the polynomials in $\Deck(p)$ so that $\operatorname{Coeff}(\mathsf f_0),\operatorname{Coeff}(\mathsf f_1),\ldots$ are in increasing lexicographical order.
We call $a$ the \textbf{deck index} of $\mathfrak f_a(x)$.
The \textbf{support} of an interlacing configuration $\mathbf n$ is the set of all $\mathfrak f(x)\in\Deck(p)$ whose $\mathfrak f(x)$-entry is positive.
The next corollary is a version of~\cite[Corollary~2.8]{GS24} in the variable $t$ (see also~\cite[Section~4.2]{GSY21} and~\cite[Section~5]{GSYdim1718}).

\begin{cor}\label{cor:infeasibility}
Let $p$ be a candidate characteristic polynomial and let $\mathfrak D$ be a subset of $\Deck(p)$.
Suppose there exists a vector $\mathbf c\in\mathbb R^e$ such that
\[
 \operatorname{Coeff}(\mathsf f)\,\mathbf c\geqslant0\quad\text{for all }\mathfrak f\in\mathfrak D\quad\text{and}\quad\operatorname{Coeff}(\Res_{\mathsf p})\,\mathbf c<0.
\]
Then $p(x)$ does not have an interlacing configuration whose support is contained in $\mathfrak D$.
In particular, if $\mathfrak D=\Deck(p)$ then $p(x)$ is not the characteristic polynomial of any Seidel matrix.
\end{cor}

\begin{proof}
By~\eqref{eq:shifted-derivative} and Farkas' Lemma (see~\cite[Theorem~4.1]{GSY21}), the polynomial $p(x)$ does not have an interlacing configuration whose support is contained in $\mathfrak D$.
The last statement follows from Lemma~\ref{lem:deck}.
\end{proof}

We call the vector $\mathbf c$ from Corollary~\ref{cor:infeasibility} a \textbf{certificate of infeasibility} for $\mathfrak D$, or for $p(x)$ if $\mathfrak D=\Deck(p)$.
Conversely, suppose that~\eqref{eq:shifted-derivative} has no solution in nonnegative real numbers $n_{\mathfrak f}$ with $n_{\mathfrak f}=0$ for all $\mathfrak f\notin\mathfrak D$.
Then, by Farkas' Lemma, there exists a certificate of infeasibility for $\mathfrak D$.
Note that one can find certificates of infeasibility using linear programming techniques.
In this paper, certificates of infeasibility are written as tuples.

Observe that $p'(x)/73$ has the same top three coefficients as each $\mathfrak f(x)\in\Deck(p)$.
Dividing by $\Quo_p(x)$ and substituting $x$ with $2t+15$, we see that the top three coefficients of $\Res_{\mathsf p}(t)$ are $73$ times those of $\mathsf f(t)$.
By~\eqref{eq:leading-deletion}, these coefficients of $\mathsf f(t)$ do not depend on $\mathfrak f$.
Hence, after changing the first entry of a certificate of infeasibility, we may assume that its second and third entries are equal to $0$.
Furthermore, since $\mathsf f(t)$ and $\Res_{\mathsf p}(t)$ have integer coefficients, we may assume that its entries are integers.
Each certificate of infeasibility in this paper is written in this form.

For example, consider $p(x)=p_{1697}(x)=(x+5)^{54}(x-12)(x-13)^{12}(x-17)^6$, for which $\Min_{\mathsf p}(t)=(t+10)(t+3/2)(t+1)(t-1)$.
Using~\eqref{eq:leading-deletion} and~\eqref{eq:interlacing-signs}, we find that $\Deck(p)=\{\mathfrak f_0,\mathfrak f_1\}$, where $\mathsf f_0(t)=t^3+4t^2+2t-2$ and $\mathsf f_1(t)=t^3+4t^2+2t-1$.
The polynomial $\Res_{\mathsf p}(t)$ has leading coefficient $73$ and constant coefficient $-181$.
Let $\mathbf c=(2,0,0,1)$.
Then $\operatorname{Coeff}(\mathsf f_0)\,\mathbf c=0$, $\operatorname{Coeff}(\mathsf f_1)\,\mathbf c=1$, and $\operatorname{Coeff}(\Res_{\mathsf p})\,\mathbf c=146-181<0$.
Hence $\mathbf c$ is a certificate of infeasibility for $p_{1697}$.
In the variable $x$, the corresponding certificate is $(3391,225,15,1)/8$, and so it is more convenient to work in the variable $t$.

Now we can rule out the $347$ candidates in Table~\ref{tab:ind1}.

\begin{lem}\label{lem:firstTable}
There does not exist a Seidel matrix $S$ whose characteristic polynomial is equal to any of the polynomials in Table~\ref{tab:ind1}.
\end{lem}

\begin{proof}
Each polynomial in Table~\ref{tab:ind1} is listed together with a certificate of infeasibility.
\end{proof}

\subsection{Angle vectors}\label{sec:eigenspaces}

Next, we rule out the $647$ candidates in Table~\ref{tab:eigenspace-exclusions} using angle vectors (see~\cite[Section~4]{GSYdim1718}).
Our argument is similar to the proofs of~\cite[Lemmas~6.3--6.5]{GSYdim1718} and~\cite[Lemmas~2.11 and~2.12]{GS24}.
These proofs use~\cite[Lemma~6.2]{GSYdim1718} together with the trace of the square of a principal submatrix (see also the proof of~\cite[Theorem~5.6]{GKMS16}).
We also use the relative bound~\cite[Lemma~6.1]{vanLintSeidel}.

Let $M$ be a real symmetric matrix of order $n$.
We write $\Lambda(M)$ for the set of distinct eigenvalues of $M$ and define the polynomial $\Min_M(x)\coloneqq\prod_{\lambda\in\Lambda(M)}(x-\lambda)$, which is the minimal polynomial of $M$.
Define $\Quo_M(x)\coloneqq\Char_M(x)/\Min_M(x)$.
For each $\lambda\in\Lambda(M)$, denote by $\mathcal E(\lambda)$ the eigenspace of $\lambda$ and let $\{\mathbf e_1,\ldots,\mathbf e_n\}$ be the standard basis of $\mathbb R^n$.
Denote by $P_\lambda$ the orthogonal projection of $\mathbb R^n$ onto $\mathcal E(\lambda)$.
We write $\mathbf v(i)$ for the $i$th entry of a vector $\mathbf v$.
Denote by $\bm\alpha_\lambda$ the \textbf{angle vector} for $\lambda\in\Lambda(M)$, that is, $\bm\alpha_\lambda(i)\coloneqq\|P_\lambda\mathbf e_i\|$ for each $i\in\{1,\ldots,n\}$.
Note that $\bm\alpha_\lambda(i)=0$ if and only if $\mathbf e_i$ is orthogonal to $\mathcal E(\lambda)$.
By~\cite[Proposition~4.2.1]{CRS}, we have $\sum_{i=1}^n\bm\alpha_\lambda^2(i)=\dim\mathcal E(\lambda)$.

Note that, by Theorem~\ref{thm:cauchy}, we can write $\Char_{M[\bar i]}(x)=\Quo_M(x)f(x)$, where $f(x)$ is a monic polynomial that interlaces $\Min_M(x)$.
In the next result, we recall an expression for the entries of an angle vector.

\begin{lem}[{See~\cite[(4.2.8)]{CRS} or~\cite[Proposition~4.2 and Lemma~4.4]{GSYdim1718}}]\label{lem:angles}
Let $M$ be a real symmetric matrix of order $n$, let $i\in\{1,\ldots,n\}$, and write $\Char_{M[\bar i]}(x)=\Quo_M(x)f(x)$.
Then
\begin{equation}\label{eq:angles}
 \frac{\Char_{M[\bar i]}(x)}{\Char_M(x)}=\sum_{\lambda\in\Lambda(M)}\frac{\bm\alpha_\lambda^2(i)}{x-\lambda}
 \quad\text{and}\quad
 \bm\alpha_\lambda^2(i)=\frac{f(\lambda)}{\Min_M'(\lambda)}\quad\text{for each }\lambda\in\Lambda(M).
\end{equation}
\end{lem}

Combining~\cite[Lemmas~4.5 and~6.1]{GSYdim1718}, we have the following lemma (see also~\cite[Lemma~6.2]{GSYdim1718}).

\begin{lem}\label{lem:extracting}
Let $M$ be a real symmetric matrix of order $n$ with eigenvalue $\lambda$ of multiplicity $\nu$.
Let $\mathcal U$ be a subset of $\{1,\ldots,n\}$ such that $\bm\alpha_\lambda(i)=0$ for all $i\notin\mathcal U$.
Then $M[\mathcal U]$ has eigenvalue $\lambda$ of multiplicity at least $\nu$.
\end{lem}

In the next lemma, we combine Lemma~\ref{lem:extracting} with the relative bound~\cite[Lemma~6.1]{vanLintSeidel}.

\begin{lem}\label{lem:eigenspace-support}
Let $S$ be a Seidel matrix corresponding to $n$ equiangular lines in $\mathbb R^d$ with common angle $\arccos(\alpha)$.
Let $\lambda>-1/\alpha$ be an eigenvalue of $S$ of multiplicity $\nu$.
Suppose there exists a $D$-subset $\mathcal U$ of $\{1,\ldots,n\}$ such that $\bm\alpha_\lambda(i)=0$ for all $i\notin\mathcal U$.
Then
\begin{enumerate}[label=(\roman*)]
\item $D\geqslant\nu$ and $\lambda^2\leqslant(D-\nu)(D-1)/\nu$;
\item if $(d-\nu)\alpha^2<1$ then $D\geqslant n-(1-\alpha^2)(d-\nu)/\bigl(1-(d-\nu)\alpha^2\bigr)$.
\end{enumerate}
\end{lem}

\begin{proof}
By Lemma~\ref{lem:extracting}, the principal submatrix $S[\mathcal U]$ has eigenvalue $\lambda$ of multiplicity at least $\nu$.
In particular, $D\geqslant\nu$.
Since $S[\mathcal U]$ is a Seidel matrix of order $D$, we have $\tr S[\mathcal U]=0$ and $\tr S[\mathcal U]^2=D(D-1)$.
Hence the remaining $D-\nu$ eigenvalues of $S[\mathcal U]$ (with multiplicity) have sum $-\nu\lambda$, and their squares have sum $D(D-1)-\nu\lambda^2$.
By the Cauchy-Schwarz inequality, we have $(\nu\lambda)^2\leqslant(D-\nu)\bigl(D(D-1)-\nu\lambda^2\bigr)$, which yields~(i).

For~(ii), let $\{\mathbf v_1,\ldots,\mathbf v_n\}$ be a set of unit spanning vectors for the lines such that $\mathbf v_i^\transpose\mathbf v_j=\alpha S_{ij}$ for all $i\ne j$.
Let $V$ be the $d\times n$ matrix whose $i$th column is $\mathbf v_i$.
Then the Gram matrix $V^\transpose V$ is equal to $I+\alpha S$.
For each $\mathbf x\in\mathcal E(\lambda)$, we have $V^\transpose V\mathbf x=(1+\alpha\lambda)\mathbf x$, where $1+\alpha\lambda>0$.
Hence $\dim V\mathcal E(\lambda)=\nu$.
Let $i\notin\mathcal U$.
Since $\mathbf e_i$ is orthogonal to $\mathcal E(\lambda)$, we have $\mathbf v_i^\transpose V\mathbf x=(1+\alpha\lambda)\mathbf x(i)=0$ for all $\mathbf x\in\mathcal E(\lambda)$.
That is, $\mathbf v_i$ is orthogonal to $V\mathcal E(\lambda)$.
Hence the $n-D$ lines spanned by the vectors $\mathbf v_i$ with $i\notin\mathcal U$ lie in a subspace of $\mathbb R^d$ of dimension $d-\nu$.
Since $(d-\nu)\alpha^2<1$, the relative bound~\cite[Lemma~6.1]{vanLintSeidel} gives $n-D\leqslant(1-\alpha^2)(d-\nu)/\bigl(1-(d-\nu)\alpha^2\bigr)$, which yields~(ii).
\end{proof}

Now we apply Lemma~\ref{lem:eigenspace-support} to our candidates.
Let $p$ be a candidate characteristic polynomial and suppose that $p(x)$ is the characteristic polynomial of a Seidel matrix $S$.
For $i\in\{1,\ldots,73\}$, let $\mathfrak f(x)=\Char_{S[\bar i]}(x)$, which lies in $\Deck(p)$.
Let $\lambda\in\Lambda_p$ and let $\tau=(\lambda-15)/2$.
Since $\Min_S(x)=\Min_p(x)$ and, by~\eqref{eq:shifted-common-factor}, $\Min_{\mathsf p}'(\tau)=2^{1-e}\Min_p'(\lambda)$, the second identity in~\eqref{eq:angles} with $M=S$ becomes
\begin{equation}\label{eq:shifted-angles}
 \bm\alpha_\lambda^2(i)=\frac{\mathsf f(\tau)}{\Min_{\mathsf p}'(\tau)}.
\end{equation}

\begin{cor}\label{cor:eigenspace-support}
Let $p$ be a candidate characteristic polynomial and suppose that $p(x)$ is the characteristic polynomial of a Seidel matrix $S$.
Let $\tau$ be an integer zero of $h$ of multiplicity $\nu$, and set $\lambda=2\tau+15$ and $D=\min\{73,\nu|\Min_{\mathsf p}'(\tau)|\}$.
Then $D\geqslant\nu$, $\lambda^2\leqslant(D-\nu)(D-1)/\nu$, and $D\geqslant73-24(19-\nu)/(\nu+6)$.
\end{cor}

\begin{proof}
Each zero of $h$ has absolute value at most $9/2$ (see Section~\ref{sec:enumerating-candidates}).
Hence the smallest eigenvalue of $S$ is $-5$ with multiplicity $54$, and $\lambda$ is an eigenvalue of $S$ of multiplicity $\nu$.
It follows that $S$ corresponds to $73$ equiangular lines in $\mathbb R^{19}$ with common angle $\arccos(1/5)$ (see~\cite{vanLintSeidel}).
Let $i\in\{1,\ldots,73\}$ and let $\mathfrak f(x)=\Char_{S[\bar i]}(x)$.
By~\eqref{eq:shifted-angles}, we have $\mathsf f(\tau)=\Min_{\mathsf p}'(\tau)\bm\alpha_\lambda^2(i)$.
Since $\mathfrak f(x)\in\Deck(p)$, the polynomial $\mathsf f(t)$ has integer coefficients, and so $\mathsf f(\tau)$ is an integer.
Hence each nonzero $\bm\alpha_\lambda^2(i)$ is at least $1/|\Min_{\mathsf p}'(\tau)|$.
Since $\sum_{i=1}^{73}\bm\alpha_\lambda^2(i)=\nu$, the angle vector $\bm\alpha_\lambda$ has at most $\nu|\Min_{\mathsf p}'(\tau)|$ nonzero entries.
Since $\tau$ is a zero of $\mathsf p(t)$ of multiplicity $\nu$, the product rule gives $\Res_{\mathsf p}(\tau)=\nu\Min_{\mathsf p}'(\tau)$, which is an integer by Lemma~\ref{lem:shifted-integral}.
Hence $D$ is an integer and there exists a $D$-subset $\mathcal U$ of $\{1,\ldots,73\}$ such that $\bm\alpha_\lambda(i)=0$ for all $i\notin\mathcal U$.
Since $(19-\nu)/25<1$, the corollary follows from Lemma~\ref{lem:eigenspace-support} with $(n,d,\alpha)=(73,19,1/5)$.
\end{proof}

For example, consider $p(x)=p_{36}(x)=(x+5)^{54}(x-15)^{12}(x-17)(x^2-24x+139)^2(x^2-25x+152)$, for which $\Min_{\mathsf p}(t)=(t+10)t(t-1)(t^2+3t+1)(t^2+5t/2+1/2)$.
Let $\tau=0$, so that $\lambda=15$ and $\nu=12$.
Then $|\Min_{\mathsf p}'(0)|=5$, and so $D=60$.
Since $60<191/3=73-24\cdot7/18$, Corollary~\ref{cor:eigenspace-support} shows that $p_{36}$ is not the characteristic polynomial of any Seidel matrix.
Now we can rule out the $647$ candidates in Table~\ref{tab:eigenspace-exclusions}.

\begin{lem}\label{lem:eigenspace-exclusions}
There does not exist a Seidel matrix $S$ whose characteristic polynomial is equal to any of the polynomials in Table~\ref{tab:eigenspace-exclusions}.
\end{lem}

\begin{proof}
For each polynomial $p$ in Table~\ref{tab:eigenspace-exclusions}, the auxiliary polynomial $h$ of $p$ has an integer zero $\tau$ for which one of the inequalities in Corollary~\ref{cor:eigenspace-support} does not hold.
\end{proof}

\subsection{Simple eigenvalues}
\label{sec:compat}

In this subsection, we use the simple eigenvalues of a Seidel matrix to restrict the support of its interlacing configuration (cf.~\cite[Section~4]{GSYdim1718} and~\cite[Section~2.5]{GS24}).
Let $p$ be a candidate characteristic polynomial.
For the rest of this subsection, we suppose that $p(x)$ is the characteristic polynomial of a Seidel matrix $S$.
For each deck index $a$, let $\mathcal I_a\coloneqq\{i\in\{1,\ldots,73\}:\Char_{S[\bar i]}(x)=\mathfrak f_a(x)\}$.
Then $n_a=|\mathcal I_a|$ for the interlacing configuration of $S$.

Similar to~\cite[Section~2.5]{GS24}, we define $\Sim_{\mathsf p}(t)$ to be the monic polynomial whose zeros are the simple zeros of $\mathsf p(t)$, each with multiplicity one.
Since each zero of $h$ has absolute value at most $9/2$ (see Section~\ref{sec:enumerating-candidates}), the simple zeros of $\mathsf p(t)$ are precisely the simple zeros of $h$.
Hence the irreducible factors of $\Sim_{\mathsf p}(t)$ in $\mathbb Q[t]$ are precisely the irreducible factors of $h$ of multiplicity one.
Since the leading coefficient of $h$ is $2$, each irreducible factor of $h$ in $\mathbb Z[t]$ has leading coefficient $\pm1$ or $\pm2$, and so $\Sim_{\mathsf p}(t)$ has coefficients in $\mathbb Z[1/2]$.

Let $T=(S-15I)/2$, so that $\Char_T(t)=\mathsf p(t)$ and $\Min_T(t)=\Min_{\mathsf p}(t)$.
By the Spectral Decomposition Theorem (see~\cite[Theorem~4.1]{GSYdim1718}), we have
\[
 (tI-T)^{-1}=2\sum_{\lambda\in\Lambda_p}\frac{P_\lambda}{2t+15-\lambda}.
\]
Define the matrix $C(t)\coloneqq 2\Min_{\mathsf p}(t)(tI-T)^{-1}$, whose entries are polynomials.

\begin{lem}[{cf.~\cite[Lemma~4.7]{GSYdim1718}}]\label{lem:cofactor-conditions}
The entries of $C(t)$ are integer polynomials.
Furthermore, let $a$ and $b$ be deck indices, and let $i\in\mathcal I_a$ and $j\in\mathcal I_b$ be distinct.
Then
\begin{enumerate}[label=(\roman*)]
\item $C_{ii}(t)=2\mathsf f_a(t)$, and $C_{ij}(t)$ has degree $e-2$ and leading coefficient $S_{ij}$;
\item for each zero $\tau$ of $\Min_{\mathsf p}(t)$, we have
\begin{equation}\label{eq:cofactor-bound}
 C_{ij}(\tau)^2\leqslant 4\mathsf f_a(\tau)\mathsf f_b(\tau);
\end{equation}
\item we have
\begin{equation}\label{eq:cofactor-congruence}
 C_{ij}(t)^2\equiv4\mathsf f_a(t)\mathsf f_b(t)\pmod{\Sim_{\mathsf p}(t)}.
\end{equation}
\end{enumerate}
\end{lem}

\begin{proof}
Since $\Char_T(t)=\Quo_{\mathsf p}(t)\Min_{\mathsf p}(t)$, we have $\Quo_{\mathsf p}(t)C(t)=2\operatorname{adj}(tI-T)=2^{-71}\operatorname{adj}((2t+15)I-S)$.
Each entry of $(2t+15)I-S$ is congruent to $1$ modulo $2$.
Hence, just as for a $\{\pm1\}$-matrix of order $72$ (see~\cite{GreavesPhan}), each submatrix of $(2t+15)I-S$ of order $72$ has determinant divisible by $2^{71}$.
Indeed, after we subtract its first row from each of its other rows, the entries of these $71$ rows are divisible by $2$.
Thus $\Quo_{\mathsf p}(t)C(t)$ has integer coefficients and, since $\Quo_{\mathsf p}(t)$ is a monic integer polynomial by Lemma~\ref{lem:shifted-integral}, so does each entry of $C(t)$.

For $i\in\mathcal I_a$, we have $\Char_{T[\bar i]}(t)=2^{-72}\mathfrak f_a(2t+15)=\Quo_{\mathsf p}(t)\mathsf f_a(t)$ by~\eqref{eq:shifted-common-factor}.
Since this is the $(i,i)$-entry of $\operatorname{adj}(tI-T)$, we obtain $C_{ii}(t)=2\mathsf f_a(t)$.
By~\cite[Lemma~3.6]{GS24}, we have $C(t)=2t^{e-1}I+2(T+m_1I)t^{e-2}+\cdots$.
Hence, for $i\ne j$, the polynomial $C_{ij}(t)$ has degree $e-2$ and leading coefficient $2T_{ij}=S_{ij}$.
This proves~(i).

Let $\tau$ be a zero of $\Min_{\mathsf p}(t)$.
Then $C(\tau)=2\Min_{\mathsf p}'(\tau)P_{2\tau+15}$.
Since $P_{2\tau+15}$ is positive semidefinite, its principal minor on the rows and columns $i$ and $j$ is nonnegative, which yields~(ii).

By the Jacobi identity (see~\cite{decaen,Godsil92} and~\cite[Lemma~3.2]{GS24}) applied to $tI-T$ and $\{i,j\}$, we have
\[
 C_{ii}(t)C_{jj}(t)-C_{ij}(t)^2=\frac{4\Min_{\mathsf p}(t)^2\Char_{T[\overline{\{i,j\}}]}(t)}{\Char_T(t)}=\frac{4\Min_{\mathsf p}(t)\Char_{T[\overline{\{i,j\}}]}(t)}{\Quo_{\mathsf p}(t)}.
\]
By~(i), the left-hand side is equal to $4\mathsf f_a(t)\mathsf f_b(t)-C_{ij}(t)^2$.
At each zero of $\Sim_{\mathsf p}(t)$, the polynomial $\Min_{\mathsf p}(t)$ is zero and $\Quo_{\mathsf p}(t)$ is not.
Since $\Sim_{\mathsf p}(t)$ has no repeated zeros, (iii) follows.
\end{proof}

In Sections~\ref{sec:retained} and~\ref{sec:lattice}, we use repeatedly the following corollary of Lemma~\ref{lem:cofactor-conditions}.

\begin{cor}\label{cor:quadratic-character}
Let $\ell$ be an odd prime and let $\xi$ be an integer such that $\Sim_{\mathsf p}(\xi)\equiv0\pmod\ell$.
Then $\mathsf f_a(\xi)\mathsf f_b(\xi)$ is zero or a square modulo $\ell$ for all $\mathfrak f_a$ and $\mathfrak f_b$ in the support of the interlacing configuration of $S$.
\end{cor}

\begin{proof}
Let $\mathfrak f_a$ and $\mathfrak f_b$ be in the support.
If $a=b$ then we are done.
Otherwise, let $i\in\mathcal I_a$ and $j\in\mathcal I_b$.
Since $\Sim_{\mathsf p}(t)$ is monic with coefficients in $\mathbb Z[1/2]$, it follows from~\eqref{eq:cofactor-congruence} that $C_{ij}(t)^2-4\mathsf f_a(t)\mathsf f_b(t)$ is the product of $\Sim_{\mathsf p}(t)$ and a polynomial with coefficients in $\mathbb Z[1/2]$.
Since $\ell$ is odd and $\Sim_{\mathsf p}(\xi)\equiv0\pmod\ell$, we obtain $4\mathsf f_a(\xi)\mathsf f_b(\xi)\equiv C_{ij}(\xi)^2\pmod\ell$, which implies the corollary.
\end{proof}

If $\xi$ is a simple zero of $h$ modulo $\ell$, that is, $h(\xi)\equiv0\pmod\ell$ and $h'(\xi)\not\equiv0\pmod\ell$, then $\Sim_{\mathsf p}(\xi)\equiv0\pmod\ell$.
Indeed, otherwise $\xi$ would be a zero modulo $\ell$ of an irreducible factor of $h$ that occurs at least twice in $h$, which would imply $h'(\xi)\equiv0\pmod\ell$.

The next lemma puts restrictions on the angle vector of a simple integer eigenvalue of $S$.

\begin{lem}\label{lem:primitive}
Let $\lambda$ be an integer that is a simple eigenvalue of $S$.
\begin{enumerate}[label=(\roman*)]
\item If $\lambda$ is odd then, for some $i\in\{1,\ldots,73\}$, the denominator of $\bm\alpha_\lambda^2(i)$ in its simplest form is even.
\item If $\lambda$ is even then, for each $i$, the numerator and denominator of $\bm\alpha_\lambda^2(i)$ in its simplest form are odd and congruent modulo $8$.
\end{enumerate}
\end{lem}

\begin{proof}
Since $\lambda$ is an integer and a simple eigenvalue of $S$, there exists an eigenvector $\mathbf x$ for $\lambda$ with integer entries whose greatest common divisor is $1$.
Then $\bm\alpha_\lambda^2(i)=\mathbf x(i)^2/\|\mathbf x\|^2$ for each $i$ (see~\cite[Lemma~4.5]{GSYdim1718}).
Reducing the equation $S\mathbf x=\lambda\mathbf x$ modulo $2$ using $S\equiv_2J-I$ yields
\[
 (\mathbf 1^\transpose\mathbf x)\mathbf 1\equiv_2
 (\lambda+1)\mathbf x .
\]

First suppose that $\lambda$ is odd.
Then the sum of the entries of $\mathbf x$ is even, which implies that $\|\mathbf x\|^2$ is also even.
Since at least one entry of $\mathbf x$ is odd, the corresponding $\bm\alpha_\lambda^2(i)$ has even denominator in its simplest form.

Now suppose that $\lambda$ is even.
Then the entries of $\mathbf x$ all have the same parity and must therefore all be odd, since their greatest common divisor is $1$.
Each of their squares is congruent to $1$ modulo $8$, so $\mathbf x(i)^2\equiv\|\mathbf x\|^2\equiv1\pmod8$ for each $i$, since $73\equiv1\pmod8$.
Dividing both by their greatest common divisor, which is odd and hence invertible modulo $8$, yields~(ii).
\end{proof}

\subsection{Compatible subsets}\label{sec:retained}

In this subsection, we rule out the $558$ candidates in Table~\ref{tab:ind2} and the $19$ candidates in Table~\ref{tab:ind3}.
Let $p$ be a candidate characteristic polynomial.
Similar to~\cite[Section~5]{GSYdim1718}, we use Lemma~\ref{lem:primitive} and Corollary~\ref{cor:quadratic-character} to restrict the support of the interlacing configuration of a Seidel matrix with characteristic polynomial $p(x)$.
It then suffices to consider the system
\begin{equation}\label{eq:restricted-derivative}
 \sum_{\mathfrak f\in\mathfrak D}n_{\mathfrak f}\mathsf f(t)=\Res_{\mathsf p}(t),\qquad n_{\mathfrak f}\geqslant0,
\end{equation}
for certain subsets $\mathfrak D$ of $\Deck(p)$, which we now describe.

Following~\cite[Section~2.5]{GS24} (see also~\cite[Section~4]{GSYdim1718}), for $\mathfrak f(x)\in\Deck(p)$ and $\lambda\in\Lambda_p$, we define the \textbf{angle} of $\mathfrak f$ with respect to $\lambda$ by
\[
 \alpha_\lambda(\mathfrak f)\coloneqq\sqrt{\frac{f(\lambda)}{\Min_p'(\lambda)}}.
\]
Note that, since $f(x)$ interlaces $\Min_p(x)$, we always have $f(\lambda)/\Min_p'(\lambda)\geqslant0$.
By Lemma~\ref{lem:angles}, if $p(x)$ is the characteristic polynomial of a Seidel matrix $S$ and $\Char_{S[\bar i]}(x)=\mathfrak f(x)$, then $\alpha_\lambda(\mathfrak f)=\bm\alpha_\lambda(i)$.

In view of Lemma~\ref{lem:primitive} and Corollary~\ref{cor:quadratic-character}, we say that a subset $\mathfrak D$ of $\Deck(p)$ is a \textbf{compatible subset} for $p$ if it has the following properties:
\begin{enumerate}[label=(\alph*)]
\item for each even integer $\lambda$ that is a simple zero of $p(x)$ and each $\mathfrak f\in\mathfrak D$, the numerator and denominator of $\alpha_\lambda^2(\mathfrak f)$ in its simplest form are odd and congruent modulo~$8$;
\item for each odd prime $\ell\leqslant107$, each simple zero $0\leqslant \xi<\ell$ of $h$ modulo~$\ell$, and all $\mathfrak f_a,\mathfrak f_b\in\mathfrak D$, the number $\mathsf f_a(\xi)\mathsf f_b(\xi)$ is zero or a square modulo~$\ell$;
\item $\mathfrak D$ is not contained in any other subset of $\Deck(p)$ with properties~(a) and~(b);
\item for each odd integer $\lambda$ that is a simple zero of $p(x)$, the denominator of $\alpha_\lambda^2(\mathfrak f)$ in its simplest form is even for some $\mathfrak f\in\mathfrak D$;
\item $\Res_{\mathsf p}(t)$ is an integer linear combination of the polynomials $\mathsf f(t)$ with $\mathfrak f\in\mathfrak D$;
\item for each $j$, the coefficients of $t^j$ in the polynomials $73\mathsf f(t)-\Res_{\mathsf p}(t)$ with $\mathfrak f\in\mathfrak D$ are neither all positive nor all negative;
\item the system~\eqref{eq:restricted-derivative} has a solution in nonnegative rational numbers $n_{\mathfrak f}$.
\end{enumerate}

\begin{lem}\label{lem:retained}
Let $p$ be a candidate characteristic polynomial and suppose that $p(x)$ is the characteristic polynomial of a Seidel matrix $S$.
Then the support of the interlacing configuration of $S$ is contained in a compatible subset for $p$.
\end{lem}

\begin{proof}
By Lemma~\ref{lem:primitive}(ii) and Corollary~\ref{cor:quadratic-character}, the support of the interlacing configuration of $S$ has properties~(a) and~(b), since each simple zero of $h$ modulo $\ell$ is a zero of $\Sim_{\mathsf p}(t)$ modulo $\ell$.
Since $\Deck(p)$ is finite, the support is contained in a subset $\mathfrak D$ of $\Deck(p)$ with properties~(a), (b), and~(c).
By Lemma~\ref{lem:primitive}(i), the support has property~(d), and hence so does $\mathfrak D$.
Since the entries $n_{\mathfrak f}$ of the interlacing configuration of $S$ are integers and give a solution of~\eqref{eq:restricted-derivative}, the subset $\mathfrak D$ has properties~(e) and~(g).
Finally, the support is nonempty since $\sum_{\mathfrak f\in\Deck(p)}n_{\mathfrak f}=73$, and $\sum_{\mathfrak f\in\Deck(p)}n_{\mathfrak f}\bigl(73\mathsf f(t)-\Res_{\mathsf p}(t)\bigr)=0$ by~\eqref{eq:shifted-derivative}, where $n_{\mathfrak f}$ is positive if $\mathfrak f$ is in the support and zero otherwise.
Hence $\mathfrak D$ has property~(f).
\end{proof}

\begin{remark}\label{rem:retained}
To find the compatible subsets for $p$, we begin with the largest subset of $\Deck(p)$ with property~(a).
Then we take the pairs $(\ell,\xi)$ in property~(b) in increasing order.
For each pair, we replace each current subset by two subsets: the polynomials $\mathfrak f_a$ in it for which $\mathsf f_a(\xi)$ is zero or a square modulo~$\ell$, and those for which $\mathsf f_a(\xi)$ is zero or a nonsquare modulo~$\ell$.
After each step, we remove the empty subsets and each subset contained in another current subset.
If a subset does not have one of the properties~(d)--(f), then neither does any subset of it.
Hence, after each step, we also remove the current subsets without properties~(d)--(f).
We check~(e) using the column Hermite normal form, and~(g) by exact linear programming over~$\mathbb Q$.
Property~(f) follows from~(g), but it is far more efficient to check.
We have implemented this procedure in Magma~\cite{GPZ19code}.
\end{remark}

Property~(d) is needed for $p_{1649}$ in Table~\ref{tab:ind2}.
For $p=p_{1649}$, the subset $\{\mathfrak f_0,\mathfrak f_4,\mathfrak f_{20},\mathfrak f_{21}\}$ has properties~(a)--(c) and~(e)--(g).
However, the squares of the angles of these four polynomials with respect to the simple zero $21$ of $p_{1649}(x)$ are $0$, $1/117$, $4/117$, and $4/117$.
Since $21$ is odd and each of these numbers has odd denominator, this subset does not have property~(d).

Note that a subset $\mathfrak D$ does not have property~(g) if and only if there exists a certificate of infeasibility for $\mathfrak D$ (see Section~\ref{sec:infeasibility}), since the system~\eqref{eq:restricted-derivative} has rational coefficients.
For example, if $p=p_{853}$ then the only subset of $\Deck(p)$ with properties~(a)--(f) is $\{\mathfrak f_5,\mathfrak f_{99},\mathfrak f_{352}\}$.
The last three entries of $\operatorname{Coeff}(\mathsf f_5)$, $\operatorname{Coeff}(\mathsf f_{99})$, and $\operatorname{Coeff}(\mathsf f_{352})$ are $(-58,-52,-14)$, $(-46,-36,-8)$, and $(-28,-16,0)$, while those of $\operatorname{Coeff}(\Res_{\mathsf p})$ are $(-3976,-3400,-880)$.
Let $\mathbf c=(0,0,0,0,22,-45,76)$.
Then $\operatorname{Coeff}(\mathsf f_5)\,\mathbf c=\operatorname{Coeff}(\mathsf f_{99})\,\mathbf c=0$, $\operatorname{Coeff}(\mathsf f_{352})\,\mathbf c=104$, and $\operatorname{Coeff}(\Res_{\mathsf p})\,\mathbf c=-1352$.
Hence $\mathbf c$ is a certificate of infeasibility for this subset.
Now we can rule out the $558$ candidates in Table~\ref{tab:ind2}.

\begin{lem}\label{lem:compTable}
There does not exist a Seidel matrix $S$ whose characteristic polynomial is equal to any of the polynomials in Table~\ref{tab:ind2}.
\end{lem}

\begin{proof}
By Lemma~\ref{lem:retained}, it suffices to show that no polynomial $p$ in Table~\ref{tab:ind2} has a compatible subset.
For $390$ of these polynomials, no subset of $\Deck(p)$ has properties~(a)--(f).
For each of the other $168$ polynomials, each subset with properties~(a)--(f) is listed in Table~\ref{tab:compat-farkas} together with a certificate of infeasibility, and hence does not have property~(g).
\end{proof}

Three of the $19$ candidates in Table~\ref{tab:ind3} have a compatible subset.
For these, we also use the fact that the entries of an interlacing configuration are integers.
The next corollary is a version of Corollary~\ref{cor:infeasibility} that uses this fact.

\begin{cor}\label{cor:integer-gap}
Let $p$ be a candidate characteristic polynomial, let $\mathfrak D$ be a subset of $\Deck(p)$, and let $\beta_{\mathfrak f}$ be an integer for each $\mathfrak f\in\mathfrak D$.
Suppose there exist vectors $\mathbf c_+,\mathbf c_-\in\mathbb R^e$ such that
\[
 \operatorname{Coeff}(\mathsf f)\,\mathbf c_+\geqslant\beta_{\mathfrak f}\quad\text{and}\quad\operatorname{Coeff}(\mathsf f)\,\mathbf c_-\geqslant-\beta_{\mathfrak f}\quad\text{for all }\mathfrak f\in\mathfrak D,
\]
and the interval $[-\operatorname{Coeff}(\Res_{\mathsf p})\,\mathbf c_-,\operatorname{Coeff}(\Res_{\mathsf p})\,\mathbf c_+]$ contains no integer.
Then $p(x)$ does not have an interlacing configuration whose support is contained in $\mathfrak D$.
\end{cor}

\begin{proof}
Let $\mathbf n$ be an interlacing configuration for $p(x)$ whose support is contained in $\mathfrak D$.
Since the entries of $\mathbf n$ are nonnegative, \eqref{eq:shifted-derivative} gives
\[
 -\operatorname{Coeff}(\Res_{\mathsf p})\,\mathbf c_-\leqslant\sum_{\mathfrak f\in\mathfrak D}\beta_{\mathfrak f}n_{\mathfrak f}\leqslant\operatorname{Coeff}(\Res_{\mathsf p})\,\mathbf c_+ .
\]
This is a contradiction since the entries of $\mathbf n$ are integers.
\end{proof}

For each of the three compatible subsets $\mathfrak D$ in Lemma~\ref{lem:intTable}, the sum $\sum_{\mathfrak f\in\mathfrak D}\beta_{\mathfrak f}n_{\mathfrak f}$ is a sum or difference of two entries of $\mathbf n$, and we find the vectors $\mathbf c_-$ and $\mathbf c_+$ using linear programming.
For example, consider $p=p_{665}$ and its compatible subset $\mathfrak D$ in Table~\ref{tab:ind3}.
Here $\sum_{\mathfrak f\in\mathfrak D}\beta_{\mathfrak f}n_{\mathfrak f}=n_{174}-n_{253}$, and the vectors $\mathbf c_-$ and $\mathbf c_+$ listed for this subset give $\operatorname{Coeff}(\Res_{\mathsf p})\,\mathbf c_-=-61/3$ and $\operatorname{Coeff}(\Res_{\mathsf p})\,\mathbf c_+=125/6$.
The interval $[61/3,125/6]$ contains no integer.
Now we can rule out the $19$ candidates in Table~\ref{tab:ind3}.

\begin{lem}\label{lem:intTable}
There does not exist a Seidel matrix $S$ whose characteristic polynomial is equal to any of the polynomials in Table~\ref{tab:ind3}.
\end{lem}

\begin{proof}
For $13$ of these polynomials, no subset of $\Deck(p)$ has properties~(a)--(f).
Five of the other six polynomials have exactly one subset with properties~(a)--(f), and $p_{665}$ has two.
Four of these seven subsets are listed in Table~\ref{tab:ind3} together with a certificate of infeasibility, and hence do not have property~(g).
The other three, one for each of $p_{665}$, $p_{872}$, and $p_{1333}$, are compatible subsets.
For each of these subsets $\mathfrak D$, Table~\ref{tab:ind3} lists the sum $\sum_{\mathfrak f\in\mathfrak D}\beta_{\mathfrak f}n_{\mathfrak f}$ and vectors $\mathbf c_-$ and $\mathbf c_+$ that satisfy the hypotheses of Corollary~\ref{cor:integer-gap}, and the lemma then follows.
\end{proof}

It remains to rule out the candidates in parts~(iii)--(v) of Theorem~\ref{thm:candpols}, which we do in Sections~\ref{sec:jacobi} and~\ref{sec:lattice}.

\section{The Jacobi identity for complementary subgraphs}
\label{sec:jacobi}

In this section, we rule out the candidate characteristic polynomials from part~(iii) of Theorem~\ref{thm:candpols}.
That is, we prove the following proposition.

\begin{prop}\label{prop:jacobi}
There does not exist a Seidel matrix $S$ whose characteristic polynomial is equal to any of the $61$ polynomials in Table~\ref{tab:ind4}.
\end{prop}

In order to prove Proposition~\ref{prop:jacobi}, just as in~\cite[Section~3]{GS24}, we use the Jacobi identity for complementary subgraphs (see Lemma~\ref{lem:cofactor-conditions}(iii)).

Let $p$ be a candidate characteristic polynomial and suppose that there exists a Seidel matrix $S$ with characteristic polynomial $p(x)$.
For the rest of this section, $p$ and $S$ will remain fixed and will be repeatedly referred to without being specified again.
Recall that $T=(S-15I)/2$, $C(t)=2\Min_{\mathsf p}(t)(tI-T)^{-1}$, and $\mathcal I_a=\{i\in\{1,\ldots,73\}:\Char_{S[\bar i]}(x)=\mathfrak f_a(x)\}$ for each deck index $a$.

We use Lemma~\ref{lem:cofactor-conditions} to show that, for all $i\ne j$, the polynomial $S_{ij}C_{ij}(t)$ belongs to a finite set that depends only on the characteristic polynomials of $S[\bar i]$ and $S[\bar j]$ (see Section~\ref{sec:admissible-cofactors}).
Using these finite sets together with the expressions for $C(t)$ from Section~\ref{sec:C-expressions}, we derive a necessary condition on the support of the interlacing configuration of $S$ (see Lemma~\ref{lem:row-certificate}).

\subsection{Expressions for $C(t)$}\label{sec:C-expressions}

First we pursue expressions for $C(t)$ that we use in Sections~\ref{sec:admissible-cofactors} and~\ref{sec:row-certificates}.
The matrix $C(t)$ can be written~\cite[Lemma~3.6]{GS24} as
\begin{equation}\label{eq:C-expansion}
 C(t)=2t^{e-1}I+2(T+m_1I)t^{e-2}+2(T^2+m_1T+m_2I)t^{e-3}+\cdots.
\end{equation}
Since $T=(S-15I)/2$, we have $T_{ij}=S_{ij}/2$ and $(T^2)_{ij}=\bigl((S^2)_{ij}-30S_{ij}\bigr)/4$ for all $i\ne j$.
Using~\eqref{eq:C-expansion} together with $S_{ij}^2=1$, we deduce that the coefficient of $t^{e-3}$ in $S_{ij}C_{ij}(t)$ is equal to
\begin{equation}\label{eq:second-coefficient}
 m_1-15+S_{ij}(S^2)_{ij}/2 .
\end{equation}

Next we derive expressions for sums over the off-diagonal entries in a row of $C(t)$.

\begin{lem}\label{lem:row-equations}
Let $a$ be a deck index, let $i\in\mathcal I_a$, and write $\mathsf f_a(t)=t^{e-1}+u_1t^{e-2}+\cdots+u_{e-1}$.
Then
\begin{equation}\label{eq:scalar-cofactor-rows}
 \begin{aligned}
 \sum_{j\ne i}S_{ij}C_{ij}(t)&=2(2t+15)\mathsf f_a(t)-4\Min_{\mathsf p}(t),\\
 \sum_{j\ne i}C_{ij}(t)^2&=4\bigl(\Min_{\mathsf p}'(t)\mathsf f_a(t)-\Min_{\mathsf p}(t)\mathsf f_a'(t)-\mathsf f_a(t)^2\bigr),
 \end{aligned}
\end{equation}
and
\begin{equation}\label{eq:weighted-cofactor-rows}
 \begin{aligned}
 \sum_{j\ne i}\operatorname{coeff}_{e-3}(C_{ij})\,C_{ij}(t)
 &=4(t^2+m_1t+m_2-u_2)\mathsf f_a(t)-4(t+u_1)\Min_{\mathsf p}(t),\\
 \sum_{j\ne i}\operatorname{coeff}_{e-4}(C_{ij})\,C_{ij}(t)
 &=4(t^3+m_1t^2+m_2t+m_3-u_3)\mathsf f_a(t)-4(t^2+u_1t+u_2)\Min_{\mathsf p}(t).
 \end{aligned}
\end{equation}
\end{lem}

\begin{proof}
Observe that
\[
 (yI-T)^{-1}(tI-T)^{-1}=\frac{(tI-T)^{-1}-(yI-T)^{-1}}{y-t}.
\]
Multiplying both sides by $4\Min_{\mathsf p}(y)\Min_{\mathsf p}(t)$, we obtain
\[
 C(y)C(t)=\frac{2\Min_{\mathsf p}(y)C(t)-2\Min_{\mathsf p}(t)C(y)}{y-t}.
\]
Since $C(t)$ is symmetric and $C_{ii}(t)=2\mathsf f_a(t)$, by considering the $(i,i)$-entry, we find that
\begin{equation}\label{eq:row-identity}
 \begin{aligned}
 \sum_{j\ne i}C_{ij}(y)C_{ij}(t)+4\mathsf f_a(y)\mathsf f_a(t)
 &=\frac{4\Min_{\mathsf p}(y)\mathsf f_a(t)-4\Min_{\mathsf p}(t)\mathsf f_a(y)}{y-t}\\
 &=4\mathsf f_a(t)\,\frac{\Min_{\mathsf p}(y)-\Min_{\mathsf p}(t)}{y-t}
 -4\Min_{\mathsf p}(t)\,\frac{\mathsf f_a(y)-\mathsf f_a(t)}{y-t}.
 \end{aligned}
\end{equation}
Setting $y=t$, we obtain the second equation in~\eqref{eq:scalar-cofactor-rows}.

Using the proof of~\cite[Lemma~3.6]{GS24}, we can write
\begin{align*}
 \frac{\Min_{\mathsf p}(y)-\Min_{\mathsf p}(t)}{y-t}&=y^{e-1}+(t+m_1)y^{e-2}+(t^2+m_1t+m_2)y^{e-3}\\
 &\quad{}+(t^3+m_1t^2+m_2t+m_3)y^{e-4}+\cdots,\\
 \frac{\mathsf f_a(y)-\mathsf f_a(t)}{y-t}&=y^{e-2}+(t+u_1)y^{e-3}+(t^2+u_1t+u_2)y^{e-4}+\cdots.
\end{align*}
By Lemma~\ref{lem:cofactor-conditions}(i), for each $j\ne i$, the coefficient of $y^{e-2}$ in $C_{ij}(y)$ is equal to $S_{ij}$.
Hence, equating coefficients of $y^{e-2}$ in~\eqref{eq:row-identity} yields
\[
 \sum_{j\ne i}S_{ij}C_{ij}(t)+4u_1\mathsf f_a(t)=4(t+m_1)\mathsf f_a(t)-4\Min_{\mathsf p}(t).
\]
Since $u_1=m_1-15/2$ by~\eqref{eq:leading-deletion}, this gives the first equation in~\eqref{eq:scalar-cofactor-rows}.
Similarly, equating coefficients of $y^{e-3}$ and $y^{e-4}$ in~\eqref{eq:row-identity}, we obtain~\eqref{eq:weighted-cofactor-rows}.
\end{proof}

\subsection{Candidates for off-diagonal entries of $C(t)$}\label{sec:admissible-cofactors}

Let $a$ and $b$ be deck indices, and let $i\in\mathcal I_a$ and $j\in\mathcal I_b$ be distinct.
By Lemma~\ref{lem:cofactor-conditions}, the polynomial $S_{ij}C_{ij}(t)$ is a monic integer polynomial of degree $e-2$.
We want to find all candidates for the polynomial $S_{ij}C_{ij}(t)$.

Since $S_{ij}^2=1$, parts~(ii) and~(iii) of Lemma~\ref{lem:cofactor-conditions} still hold if we replace $C_{ij}$ by $S_{ij}C_{ij}$.
Furthermore, since $S$ is a Seidel matrix of order $73$, each off-diagonal entry of $S^2$ has absolute value at most $71$.
Hence, by~\eqref{eq:second-coefficient}, the coefficient of $t^{e-3}$ in $S_{ij}C_{ij}(t)$ differs from $m_1-15$ by at most $71/2$.
Thus, we need to find all monic integer polynomials $q(t)$ of degree $e-2$ with the following properties:
\begin{enumerate}[label=(\roman*)]
\item $q(t)^2\equiv4\mathsf f_a(t)\mathsf f_b(t)\pmod{\Sim_{\mathsf p}(t)}$,
\item $q(\tau)^2\leqslant4\mathsf f_a(\tau)\mathsf f_b(\tau)$ for each integer zero $\tau$ of $\mathsf p(t)$ of multiplicity at least two,
\item the coefficient of $t^{e-3}$ in $q(t)$ satisfies
\begin{equation}\label{eq:cofactor-leading-bound}
 \bigl|\operatorname{coeff}_{e-3}(q)-m_1+15\bigr|\leqslant 71/2.
\end{equation}
\end{enumerate}

Let $\mathcal K_{a,b}$ be the set of polynomials satisfying these properties.
Then $S_{ij}C_{ij}(t)\in\mathcal K_{a,b}$ for all distinct $i\in\mathcal I_a$ and $j\in\mathcal I_b$.
The next lemma gives a sufficient condition for $\mathcal K_{a,b}$ to be finite.

\begin{lem}\label{lem:K-finite}
Let $a$ and $b$ be deck indices.
Suppose that $\deg\Sim_{\mathsf p}\leqslant e-3$ and that $\mathsf p(t)$ has at least $e-3-\deg\Sim_{\mathsf p}$ integer zeros of multiplicity at least two.
Then $\mathcal K_{a,b}$ is a finite set.
\end{lem}

\begin{proof}
By our assumption, we can choose $e-3-\deg\Sim_{\mathsf p}$ integer zeros of $\mathsf p(t)$ of multiplicity at least two.
Together with the zeros of $\Sim_{\mathsf p}(t)$, which are the simple zeros of $\mathsf p(t)$, we obtain $e-3$ distinct zeros of $\mathsf p(t)$.
Since a polynomial of degree at most $e-4$ is determined by its values at $e-3$ distinct points, each monic polynomial of degree $e-2$ is determined by its coefficient of $t^{e-3}$ and its values at these zeros.
Now let $q(t)\in\mathcal K_{a,b}$.
By property~(i), for each zero $\tau$ of $\Sim_{\mathsf p}(t)$, we have $q(\tau)^2=4\mathsf f_a(\tau)\mathsf f_b(\tau)$, and so there are at most two possibilities for $q(\tau)$.
Furthermore, by properties~(ii) and~(iii), the values of $q(t)$ at the chosen zeros and the coefficient of $t^{e-3}$ in $q(t)$ are bounded integers.
Therefore, we conclude that $\mathcal K_{a,b}$ is a finite set.
\end{proof}

The hypotheses of Lemma~\ref{lem:K-finite} are satisfied by each polynomial in Table~\ref{tab:ind4} and by the polynomial $p_{1299}$, which we consider in Section~\ref{sec:lattice}.
For these polynomials, the sets $\mathcal K_{a,b}$ can be readily generated using a computer (see Appendix~\ref{app:tables}).

\subsection{Certificates of infeasibility and compatible subsets}\label{sec:row-certificates}

In this subsection, we rule out all but one of the compatible subsets for the polynomials in Table~\ref{tab:ind4}, using certificates of infeasibility with respect to $C(t)$, which we define below.

Let $a$ be a deck index and let $i\in\mathcal I_a$.
Since $|\mathcal I_a\backslash\{i\}|=n_a-1$ and $|\mathcal I_b\backslash\{i\}|=n_b$ for each deck index $b\ne a$, it follows from~\eqref{eq:shifted-derivative} that
\begin{equation}\label{eq:row-deck-counts}
 \sum_{\mathfrak f_b\in\Deck(p)}|\mathcal I_b\backslash\{i\}|\,\mathsf f_b(t)=\Res_{\mathsf p}(t)-\mathsf f_a(t).
\end{equation}

For a deck index $b$ and a polynomial $q(t)$ of degree $e-2$, denote by $\mathbf w_b(q)$ the (row) vector in $\mathbb R^{6e-6}$ formed by the coefficients of the polynomials $\mathsf f_b(t)$, $q(t)$, $q(t)^2$, $\operatorname{coeff}_{e-3}(q)\,q(t)$, and $\operatorname{coeff}_{e-4}(q)\,q(t)$, in this order, each listed from the highest degree to the constant term.
Since $S_{ij}^2=1$ for each $j\ne i$, the last three equations of Lemma~\ref{lem:row-equations} still hold if we replace $C_{ij}$ by $S_{ij}C_{ij}$.
Hence~\eqref{eq:row-deck-counts}, \eqref{eq:scalar-cofactor-rows}, and~\eqref{eq:weighted-cofactor-rows} can be written as a vector equation as
\begin{equation}\label{eq:row-vector}
 \sum_{\mathfrak f_b\in\Deck(p)}\,\sum_{j\in\mathcal I_b\backslash\{i\}}\mathbf w_b(S_{ij}C_{ij})=\mathbf r_a,
\end{equation}
where $\mathbf r_a$ is the vector formed in the same way by the coefficients of the right-hand sides of these five equations.

The vector equation~\eqref{eq:row-vector} can be viewed as a linear system in the numbers of $j\in\mathcal I_b\backslash\{i\}$ such that $S_{ij}C_{ij}(t)=q(t)$, where $b$ is a deck index and $q\in\mathcal K_{a,b}$.
The next lemma generalises Corollary~\ref{cor:infeasibility}.

\begin{lem}\label{lem:row-certificate}
Let $\mathfrak D$ be a subset of $\Deck(p)$.
Suppose there exist a vector $\mathbf c\in\mathbb R^e$ and a vector $\mathbf y_a\in\mathbb R^{6e-6}$ for each $\mathfrak f_a\in\mathfrak D$ such that
\begin{enumerate}[label=(\roman*)]
\item $\operatorname{Coeff}(\mathsf f_a)\,\mathbf c\geqslant\mathbf r_a\mathbf y_a$ for all $\mathfrak f_a\in\mathfrak D$,
\item $\operatorname{Coeff}(\Res_{\mathsf p})\,\mathbf c<0$,
\item $\mathbf w_b(q)\,\mathbf y_a+\mathbf w_a(q)\,\mathbf y_b\geqslant0$ for all $\mathfrak f_a,\mathfrak f_b\in\mathfrak D$ and all $q\in\mathcal K_{a,b}$.
\end{enumerate}
Then the support of the interlacing configuration of $S$ is not contained in $\mathfrak D$.
\end{lem}

\begin{proof}
Suppose for a contradiction that the support of the interlacing configuration of $S$ is contained in $\mathfrak D$.
Let $a$ and $b$ be deck indices, and let $i\in\mathcal I_a$ and $j\in\mathcal I_b$ be distinct.
Then $\mathfrak f_a$ and $\mathfrak f_b$ are in the support, and hence in $\mathfrak D$.
Since $S$ and $C(t)$ are symmetric, we have $S_{ij}C_{ij}(t)=S_{ji}C_{ji}(t)$, which belongs to $\mathcal K_{a,b}$ (see Section~\ref{sec:admissible-cofactors}).
Hence, by~(iii), the quantity
\[
 \mathbf w_b(S_{ij}C_{ij})\,\mathbf y_a+\mathbf w_a(S_{ji}C_{ji})\,\mathbf y_b
\]
is nonnegative.
Multiplying both sides of~\eqref{eq:row-vector} from the right by $\mathbf y_a$ and summing over all $i\in\mathcal I_a$ and all $\mathfrak f_a\in\mathfrak D$, we see that $\sum_{\mathfrak f_a\in\mathfrak D}n_a\,\mathbf r_a\mathbf y_a$ is equal to the sum of this quantity over the $2$-subsets $\{i,j\}$ of $\{1,\ldots,73\}$.
Therefore, using~\eqref{eq:shifted-derivative} and~(i), we have
\[
 \operatorname{Coeff}(\Res_{\mathsf p})\,\mathbf c=\sum_{\mathfrak f_a\in\mathfrak D}n_a\operatorname{Coeff}(\mathsf f_a)\,\mathbf c\geqslant\sum_{\mathfrak f_a\in\mathfrak D}n_a\,\mathbf r_a\mathbf y_a\geqslant0.
\]
This contradicts~(ii).
\end{proof}

We call the vector $\mathbf c$ together with the vectors $\mathbf y_a$ from Lemma~\ref{lem:row-certificate} a \textbf{certificate of infeasibility} for $\mathfrak D$ with respect to $C(t)$.
Corollary~\ref{cor:infeasibility} corresponds to the case of Lemma~\ref{lem:row-certificate} in which $\mathbf y_a=\mathbf 0$ for all $\mathfrak f_a\in\mathfrak D$.

For example, consider $p(x)=p_{1701}(x)=(x+5)^{54}(x-13)^{12}(x-15)^4(x-17)^2(x-20)$, for which $e=5$ and $\Min_{\mathsf p}(t)=(t+10)(t+1)t(t-1)(t-5/2)$.
The only compatible subset for $p_{1701}$ is $\{\mathfrak f_0,\mathfrak f_1,\mathfrak f_4,\mathfrak f_8\}$ (see Table~\ref{tab:ind4}), where
\begin{align*}
 \mathsf f_0(t)&=t^4-8t^2+3t+4, & \mathsf f_1(t)&=t^4-8t^2+4t+1,\\
 \mathsf f_4(t)&=t^4-8t^2+5t, & \mathsf f_8(t)&=t^4-8t^2+6t+1.
\end{align*}
Furthermore, we have $\Res_{\mathsf p}(t)=73t^4-584t^2+345t+100$.

Let $\mathbf c=(4,0,0,0,-4)$, let $\mathbf y_1=\mathbf y_4=\mathbf y_8=\mathbf 0$, and let
\[
 \mathbf y_0=(-38,0,0,0,0;\ 0,0,0,0;\ 0,-13,-4,-1,0,0,0;\ 0,0,0,0;\ 0,0,0,0),
\]
where the semicolons separate the entries that correspond to the five polynomials in the definition of $\mathbf w_b(q)$.
Then $\operatorname{Coeff}(\mathsf f_0)\,\mathbf c=-12$, $\operatorname{Coeff}(\mathsf f_1)\,\mathbf c=\operatorname{Coeff}(\mathsf f_8)\,\mathbf c=0$, $\operatorname{Coeff}(\mathsf f_4)\,\mathbf c=4$, and $\operatorname{Coeff}(\Res_{\mathsf p})\,\mathbf c=4\cdot73-4\cdot100=-108$.
By~\eqref{eq:row-deck-counts} and~\eqref{eq:scalar-cofactor-rows}, the entries of $\mathbf r_0$ corresponding to the nonzero entries of $\mathbf y_0$ are the leading coefficient of $\Res_{\mathsf p}(t)-\mathsf f_0(t)$, which is $72$, and the coefficients of $t^5$, $t^4$, and $t^3$ in $4\bigl(\Min_{\mathsf p}'(t)\mathsf f_0(t)-\Min_{\mathsf p}(t)\mathsf f_0'(t)-\mathsf f_0(t)^2\bigr)$, which are $-396$, $594$, and $48$.
Hence $\mathbf r_0\mathbf y_0=-38\cdot72+13\cdot396-4\cdot594-48=-12=\operatorname{Coeff}(\mathsf f_0)\,\mathbf c$, and so~(i) and~(ii) of Lemma~\ref{lem:row-certificate} hold.

For~(iii), since $\mathbf y_1=\mathbf y_4=\mathbf y_8=\mathbf 0$, it suffices to show that $\mathbf w_b(q)\,\mathbf y_0\geqslant0$, that is,
\[
 \operatorname{coeff}_3(q^2)+4\operatorname{coeff}_4(q^2)+13\operatorname{coeff}_5(q^2)\leqslant-38,
\]
for each $b\in\{0,1,4,8\}$ and $q\in\mathcal K_{0,b}=\mathcal K_{b,0}$.
We find that
\begin{align*}
 \mathcal K_{0,0}&=\{t^3-4t^2+5t-2,\ t^3-3t^2+2,\ t^3-2t^2-2t+3,\ t^3-t^2-7t+7\},\\
 \mathcal K_{0,1}&=\{t^3-4t^2+4t-1,\ t^3-3t^2+t+1,\ t^3-2t^2-3t+4\},\\
 \mathcal K_{0,4}&=\{t^3-4t^2+3t,\ t^3-3t^2+2t\},\\
 \mathcal K_{0,8}&=\{t^3-4t^2+2t+1,\ t^3-3t^2+3t-1,\ t^3-t^2-4t+4\},
\end{align*}
from which it is straightforward to verify this inequality.
Hence, by Lemma~\ref{lem:retained} and Lemma~\ref{lem:row-certificate}, the polynomial $p_{1701}$ is not the characteristic polynomial of any Seidel matrix.

Now we can rule out all but one of the compatible subsets for the polynomials in Table~\ref{tab:ind4}.

\begin{lem}\label{lem:cofactor-table}
Suppose that $p$ is one of the polynomials in Table~\ref{tab:ind4}.
Then the support of the interlacing configuration of $S$ is not contained in any of the compatible subsets for $p$ in Table~\ref{tab:cofactor-exclusion-certificates}.
\end{lem}

\begin{proof}
Each compatible subset in Table~\ref{tab:cofactor-exclusion-certificates} is listed together with a certificate of infeasibility with respect to $C(t)$, whose vectors $\mathbf y_a$ are given in Table~\ref{tab:cofactor-vectors}.
\end{proof}

It remains to rule out one last compatible subset for $p_{1602}$, which we do in the next lemma without the use of a computer.

\begin{lem}\label{lem:rank-two-cofactor}
Suppose that
\[
 p(x)=p_{1602}(x)=(x+5)^{54}(x-13)^8(x-15)^7(x-17)^2(x^2-27x+164).
\]
Then the support of the interlacing configuration of $S$ is not contained in $\{\mathfrak f_0,\mathfrak f_6,\mathfrak f_{27},\mathfrak f_{30},\mathfrak f_{78},\mathfrak f_{100}\}$.
\end{lem}

\begin{proof}
We have $\Min_{\mathsf p}(t)=(t+10)(t+1)t(t-1)\Sim_{\mathsf p}(t)$, where $\Sim_{\mathsf p}(t)=t^2+3t/2-4$.
Hence $\Min_{\mathsf p}'(0)=10\cdot1\cdot(-1)\cdot(-4)=40$ and, since $0$ is a zero of $\mathsf p(t)$ of multiplicity $7$, we also have $\Res_{\mathsf p}(0)=7\cdot40=280$.
The polynomials $\mathsf f_a(t)$ for $a\in\{0,6,27,30,78,100\}$ are
\begin{align*}
 \mathsf f_0(t)&=t^5+4t^4-2t^3-14t^2+4t+7, & \mathsf f_6(t)&=t^5+4t^4-2t^3-13t^2+5t+4,\\
 \mathsf f_{27}(t)&=t^5+4t^4-2t^3-12t^2+8t, & \mathsf f_{30}(t)&=t^5+4t^4-2t^3-11t^2+t+7,\\
 \mathsf f_{78}(t)&=t^5+4t^4-2t^3-9t^2+2t, & \mathsf f_{100}(t)&=t^5+4t^4-2t^3-8t^2+t+4.
\end{align*}
In particular, $\mathsf f_0(0)=\mathsf f_{30}(0)=7$, $\mathsf f_6(0)=\mathsf f_{100}(0)=4$, and $\mathsf f_{27}(0)=\mathsf f_{78}(0)=0$.

Suppose for a contradiction that the support of the interlacing configuration of $S$ is contained in $\{\mathfrak f_0,\mathfrak f_6,\mathfrak f_{27},\mathfrak f_{30},\mathfrak f_{78},\mathfrak f_{100}\}$.
Set $\eta=n_0+n_{30}$ and $\zeta=n_6+n_{100}$.
Then, by~\eqref{eq:shifted-derivative}, we have $7\eta+4\zeta=\Res_{\mathsf p}(0)=280$.
Now let $a$ be a deck index and let $i\in\mathcal I_a$.
Since $\Min_{\mathsf p}(0)=0$ and $\Min_{\mathsf p}'(0)=40$, setting $t=0$ in~\eqref{eq:scalar-cofactor-rows} yields
\[
 \sum_{j\ne i}S_{ij}C_{ij}(0)=30\mathsf f_a(0)\quad\text{and}\quad\sum_{j\ne i}C_{ij}(0)^2=4\mathsf f_a(0)\bigl(40-\mathsf f_a(0)\bigr).
\]
It follows that
\begin{equation}\label{eq:p1602-row}
 \sum_{j\ne i}C_{ij}(0)\bigl(C_{ij}(0)-8S_{ij}\bigr)=-4\mathsf f_a(0)\bigl(20+\mathsf f_a(0)\bigr).
\end{equation}

Next, for a deck index $b$ and $j\in\mathcal I_b$ with $j\ne i$, we establish a lower bound for $C_{ij}(0)\bigl(C_{ij}(0)-8S_{ij}\bigr)$ in terms of $\mathsf f_a(0)$ and $\mathsf f_b(0)$.
Since $\mathfrak f_a$ and $\mathfrak f_b$ are in the support, each of $\mathsf f_a(0)$ and $\mathsf f_b(0)$ is equal to $0$, $4$, or $7$.
By~\eqref{eq:cofactor-bound} with $\tau=0$, we have $C_{ij}(0)=0$ if $\mathsf f_a(0)$ or $\mathsf f_b(0)$ is zero.

First suppose that $\mathsf f_a(0)=\mathsf f_b(0)=7$.
By~\eqref{eq:cofactor-congruence}, the polynomial $C_{ij}(t)^2-4\mathsf f_a(t)\mathsf f_b(t)$ is divisible by $\Sim_{\mathsf p}(t)$.
Since the content is multiplicative and $2\Sim_{\mathsf p}(t)=2t^2+3t-8$ has content equal to $1$, each integer polynomial that is divisible by $\Sim_{\mathsf p}(t)$ is in $(2t^2+3t-8)\mathbb Z[t]$.
In particular, the constant term of such a polynomial is divisible by $8$.
Hence $C_{ij}(0)^2\equiv4\cdot49\equiv4\pmod8$, and so $C_{ij}(0)\equiv2\pmod4$.

Now suppose that $\mathsf f_a(0)=\mathsf f_b(0)=4$, that is, $a,b\in\{6,100\}$.
If $a=b$ then, by~\eqref{eq:cofactor-congruence}, the polynomial $\Sim_{\mathsf p}(t)$ divides $\bigl(C_{ij}(t)-2\mathsf f_a(t)\bigr)\bigl(C_{ij}(t)+2\mathsf f_a(t)\bigr)$.
Since $\Sim_{\mathsf p}(t)$ is irreducible, it must divide $C_{ij}(t)-2\mathsf f_a(t)$ or $C_{ij}(t)+2\mathsf f_a(t)$.
If $a\ne b$ then, since $\mathsf f_{100}(t)-9\mathsf f_6(t)=(2t^2+3t-8)(-4t^3-10t^2+7t+4)$, we have $4\mathsf f_a(t)\mathsf f_b(t)\equiv\bigl(6\mathsf f_6(t)\bigr)^2\pmod{\Sim_{\mathsf p}(t)}$, and similarly $\Sim_{\mathsf p}(t)$ divides $C_{ij}(t)-6\mathsf f_6(t)$ or $C_{ij}(t)+6\mathsf f_6(t)$.
In either case, since $2\mathsf f_a(0)=8$ and $6\mathsf f_6(0)=24$, we see that $C_{ij}(0)$ is divisible by $8$.

Since $S_{ij}=\pm1$, it follows that
\[
 C_{ij}(0)\bigl(C_{ij}(0)-8S_{ij}\bigr)=\bigl(C_{ij}(0)-4S_{ij}\bigr)^2-16\geqslant
 \begin{cases}
 -12 & \text{ if $\mathsf f_a(0)=\mathsf f_b(0)=7$}; \\
 -16 & \text{ if $\{\mathsf f_a(0),\mathsf f_b(0)\}=\{4,7\}$}; \\
 0 & \text{ otherwise}.
 \end{cases}
\]
By summing~\eqref{eq:p1602-row} over the $\eta$ indices $i\in\mathcal I_0\cup\mathcal I_{30}$ and using these bounds, we obtain
\[
 -4\cdot7\cdot27\,\eta\geqslant-12\eta(\eta-1)-16\eta\zeta.
\]
Since $16\zeta=1120-28\eta$, this inequality becomes $16\eta(22-\eta)\geqslant0$.
Hence $\eta\leqslant22$, and so $4\zeta=280-7\eta>0$.
Similarly, by summing~\eqref{eq:p1602-row} over the $\zeta$ indices $i\in\mathcal I_6\cup\mathcal I_{100}$, we obtain $-4\cdot4\cdot24\,\zeta\geqslant-16\eta\zeta$.
This is a contradiction since $\zeta>0$ and $16\eta\leqslant352<384=4\cdot4\cdot24$.
\end{proof}

Now suppose that $p$ is one of the polynomials in Table~\ref{tab:ind4}.
By Lemma~\ref{lem:cofactor-table} and Lemma~\ref{lem:rank-two-cofactor}, the support of the interlacing configuration of $S$ is not contained in any compatible subset for $p$.
This contradicts Lemma~\ref{lem:retained} and completes the proof of Proposition~\ref{prop:jacobi}.

It remains to rule out the candidate characteristic polynomials from parts~(iv) and~(v) of Theorem~\ref{thm:candpols}.

\section{The lattice of a Seidel matrix}\label{sec:lattice}

In this section, we rule out the remaining $70$ candidate characteristic polynomials from parts~(iv) and~(v) of Theorem~\ref{thm:candpols}.
That is, we prove the following proposition.

\begin{prop}\label{prop:lattice-final}
There does not exist a Seidel matrix $S$ whose characteristic polynomial is equal to any of the $61$ polynomials in Table~\ref{tab:lattice-moved} or to any of the nine polynomials in Theorem~\ref{thm:candpols}(v).
\end{prop}

In order to prove Proposition~\ref{prop:lattice-final}, we construct an even lattice from a Seidel matrix in Section~\ref{sec:lattice-construction}.
In Section~\ref{sec:lattice-remaining}, we use congruences for its determinant and signature to rule out $61$ of the candidates.
To rule out the other nine, we also use angle vectors (see Sections~\ref{sec:lattice-angles} and~\ref{sec:lattice-candidates}).

\subsection{Even lattices}\label{sec:signature}

First we recall some terminology for lattices (see~\cite[Sections~1--3]{Martinet} and~\cite[Chapter~2, Section~2]{ConwaySloane}).
Let $\langle\cdot,\cdot\rangle$ be a symmetric bilinear form on a finite-dimensional vector space over $\mathbb Q$.
A \textbf{lattice} in such a space is a finitely generated subgroup that spans the space, and its \textbf{rank} is the dimension of the space.
Note that each finitely generated subgroup of such a space is a lattice in the subspace that it spans.
A lattice $L$ is \textbf{even} if $\langle\mathbf x,\mathbf y\rangle$ is an integer and $\langle\mathbf x,\mathbf x\rangle$ is even for all $\mathbf x,\mathbf y\in L$.

For a real symmetric matrix $M$, we write $\sigma(M)$ for the signature of $M$, that is, the number of positive eigenvalues minus the number of negative eigenvalues of $M$ (with multiplicity).
The Gram matrix of a basis $\mathbf v_1,\ldots,\mathbf v_n$ of a lattice is $(\langle\mathbf v_i,\mathbf v_j\rangle)_{i,j}$.
We call a lattice $L$ \textbf{nondegenerate} if the Gram matrix of a basis of $L$ is nonsingular.
The \textbf{determinant} $\det L$ and the \textbf{signature} $\sigma(L)$ of a nondegenerate lattice $L$ are defined to be those of the Gram matrix of any basis of $L$.
Note that a symmetric integer matrix whose diagonal entries are all even is the Gram matrix of a basis of an even lattice.

We will require the following congruence for the signature of an even lattice of determinant $\pm2$.

\begin{thm}[{\cite[Corollary~6.2]{Martinet}; see also~\cite[Appendix~4]{MilnorHusemoller}}]\label{thm:martinet}
Let $L$ be an even lattice of determinant $\pm2$.
Then $\sigma(L)\equiv\pm1\pmod8$.
\end{thm}

We will also need the following result about symmetric integer matrices whose diagonal entries are all even.

\begin{lem}[{\cite[Lemma~3.6]{GreavesYatsyna19} and~\cite[Proposition~3.4 and Corollary~6.4]{Martinet}}]\label{lem:det-parity}
Let $M$ be a symmetric integer matrix whose diagonal entries are all even.
\begin{enumerate}[label=(\roman*)]
\item If $M$ has odd order then $\det M$ is even.
\item If $M$ has even order and $\det M$ is even then $4$ divides $\det M$.
\item If $|\det M|$ is odd and square-free then $\sigma(M)\equiv|\det M|-1\pmod4$.
\end{enumerate}
\end{lem}

Lastly, we will use Hermite's constant to bound the determinant of a positive definite lattice from below.
A lattice $L\ne\{\mathbf 0\}$ is \textbf{positive definite} if $\langle\mathbf x,\mathbf x\rangle>0$ for each nonzero $\mathbf x\in L$.
For a positive integer $n$, \textbf{Hermite's constant} $\gamma_n$ is the maximum of $\min\{\langle\mathbf x,\mathbf x\rangle:\mathbf x\in L\backslash\{\mathbf 0\}\}/(\det L)^{1/n}$ over all positive definite lattices $L$ of rank $n$ (see~\cite[Chapter~1, Section~1.5]{ConwaySloane}).
Hence, if $L$ is a positive definite lattice of rank $n$ such that $\langle\mathbf x,\mathbf x\rangle\geqslant2$ for each nonzero $\mathbf x\in L$, then
\begin{equation}\label{eq:hermite}
 \det L\geqslant2^n/\gamma_n^n.
\end{equation}
The values of $\gamma_n^n$ for $n\in\{1,\ldots,6\}$ are $1$, $4/3$, $2$, $4$, $8$, and $64/3$, respectively (see~\cite[Chapter~II, Section~7]{MilnorHusemoller}).

\subsection{The lattice of $S$}\label{sec:lattice-construction}

Let $S$ be a Seidel matrix of order $n$ with smallest eigenvalue $\lambda_0\in\mathbb Z$.
Let $\rho$ be an odd integer and let $\kappa$ be a positive integer such that $(\rho-\lambda_0)/(2\kappa^2)$ is an integer.
Let $D_n$ be the set of vectors $\mathbf x\in\mathbb Z^n$ such that $\mathbf 1^\transpose\mathbf x$ is even, and let
\[
 L_0\coloneqq D_n+\kappa^{-1}\bigl(D_n\cap\mathcal E(\lambda_0)\bigr).
\]

For $\mathbf x,\mathbf y\in\mathbb R^n$, define the symmetric bilinear form $\langle\mathbf x,\mathbf y\rangle\coloneqq\mathbf x^\transpose(\rho I-S)\mathbf y/2$.
Denote by $\pi$ the orthogonal projection of $\mathbb R^n$ onto the column space of $\rho I-S$.
For all $\mathbf x,\mathbf y\in\mathbb R^n$, we have $\langle\pi\mathbf x,\pi\mathbf y\rangle=\langle\mathbf x,\mathbf y\rangle$, since $\mathbf x-\pi\mathbf x$ and $\mathbf y-\pi\mathbf y$ are in the kernel of $\rho I-S$.
We call $L_S\coloneqq\pi(L_0)$, with the restriction of $\langle\cdot,\cdot\rangle$, the \textbf{lattice of $S$} with respect to $\rho$ and $\kappa$.

Let $A$ be the adjacency matrix of the underlying graph of $S$.
Since $S=J-I-2A$, we have
\begin{equation}\label{eq:form-adjacency}
 \langle\mathbf x,\mathbf y\rangle=\frac{\rho+1}{2}\,\mathbf x^\transpose\mathbf y+\mathbf x^\transpose A\mathbf y-\frac{(\mathbf 1^\transpose\mathbf x)(\mathbf 1^\transpose\mathbf y)}{2}
\end{equation}
for all $\mathbf x,\mathbf y\in\mathbb R^n$.
Each term on the right-hand side is an integer if $\mathbf x\in D_n$ and $\mathbf y\in\mathbb Z^n$, since $\rho$ is odd and $\mathbf 1^\transpose\mathbf x$ is even.

The column space of $\rho I-S$ has an orthonormal basis consisting of eigenvectors of $S$.
With respect to such a basis, the form $\langle\cdot,\cdot\rangle$ is diagonal with entries $(\rho-\lambda)/2$, one for each eigenvalue $\lambda\ne\rho$ of $S$ (with multiplicity).
Let $\nu$ be the dimension of the kernel of $\rho I-S$ and let $r$ be the number of eigenvalues (with multiplicity) of $S$ greater than $\rho$.

\begin{lem}\label{lem:lattice-even}
The lattice $L_S$ is a nondegenerate even lattice of rank $n-\nu$ and signature $n-\nu-2r$.
\end{lem}

\begin{proof}
The projection $\pi$ has rational entries, since the kernel of the integer matrix $\rho I-S$ is spanned by integer vectors.
The group $L_0$ is contained in $\kappa^{-1}\mathbb Z^n$ and contains $2\mathbb Z^n$.
Hence $L_S=\pi(L_0)$ is a finitely generated subgroup of $\mathbb Q^n$ that spans $\pi(\mathbb Q^n)$, which has dimension $n-\nu$.
Thus $L_S$ is a lattice of rank $n-\nu$.

Let $\mathbf x,\mathbf y\in D_n$.
Then $\langle\mathbf x,\mathbf y\rangle$ is an integer by~\eqref{eq:form-adjacency}.
Furthermore, if $\mathbf x=\mathbf y$ then each term on the right-hand side of~\eqref{eq:form-adjacency} is even, since $\mathbf x^\transpose\mathbf x\equiv\mathbf 1^\transpose\mathbf x\equiv0\pmod2$ and $A$ is symmetric with zero diagonal.

Now let $\mathbf z,\mathbf z'\in D_n\cap\mathcal E(\lambda_0)$.
Since $(\rho I-S)\mathbf z=(\rho-\lambda_0)\mathbf z$, we have
\[
 \langle\mathbf x,\mathbf z/\kappa\rangle=\kappa\,\frac{\rho-\lambda_0}{2\kappa^2}\,\mathbf x^\transpose\mathbf z
 \quad\text{and}\quad
 \langle\mathbf z/\kappa,\mathbf z'/\kappa\rangle=\frac{\rho-\lambda_0}{2\kappa^2}\,\mathbf z^\transpose\mathbf z'.
\]
By our assumption on $\rho$ and $\kappa$, both are integers, and the second is even if $\mathbf z=\mathbf z'$, since $\mathbf z\in D_n$.
It follows that $L_0$ is even, and so is $L_S$, since $\langle\pi\mathbf x,\pi\mathbf y\rangle=\langle\mathbf x,\mathbf y\rangle$ for all $\mathbf x,\mathbf y\in L_0$.

A basis of $L_S$ is also a basis of the column space of $\rho I-S$, since $L_S$ has rank $n-\nu$.
With respect to an orthonormal basis of this space consisting of eigenvectors of $S$, the diagonal entries $(\rho-\lambda)/2$ of the form are nonzero, and precisely $r$ of them are negative.
Therefore, by Sylvester's law of inertia, $L_S$ is nondegenerate and its signature is $(n-\nu-r)-r=n-\nu-2r$.
\end{proof}

Now let $S$ be a Seidel matrix corresponding to $73$ equiangular lines in $\mathbb R^{19}$.
By Lemma~\ref{lem:smallest-eigenvalue}, the smallest eigenvalue of $S$ is $-5$ with multiplicity $54$.
We take $\rho=13$ and $\kappa=3$, so that $(\rho-\lambda_0)/(2\kappa^2)=(13+5)/(2\cdot3^2)=1$.
Then $L_0=D_{73}+\tfrac13\bigl(D_{73}\cap\mathcal E(-5)\bigr)$ and $\langle\mathbf x,\mathbf y\rangle=\mathbf x^\transpose(13I-S)\mathbf y/2$.
Furthermore, $\nu$ is the multiplicity of $13$ as an eigenvalue of $S$, and $r$ is the number of eigenvalues (with multiplicity) of $S$ greater than $13$.

By Lemma~\ref{lem:lattice-even}, the lattice $L_S$ is a nondegenerate even lattice of rank $73-\nu$ and signature $73-\nu-2r$.
We let $G$ be the Gram matrix of a basis $\mathbf v_1,\ldots,\mathbf v_{73-\nu}$ of $L_S$, so that $\det L_S=\det G$.
Denote by $K$ the set of vectors $\mathbf x\in L_0$ such that $S\mathbf x=13\mathbf x$, together with the standard inner product.

Next we derive an expression for $|\det L_S|\det K$ in terms of the characteristic polynomial of $S$.

\begin{prop}\label{prop:lattice-determinants}
Let $S$ be a Seidel matrix corresponding to $73$ equiangular lines in $\mathbb R^{19}$, and write $\Char_S(x)=(x+5)^{54}2^{18}h\bigl((x-15)/2\bigr)$.
Then $K$ is a lattice of rank $\nu$ and
\[
 |\det L_S|\det K=\frac{2|h^{(\nu)}(-1)|}{\nu!},
\]
where we set $\det K=1$ if $\nu=0$.
Moreover, if $\nu\geqslant1$ then $K$ is positive definite and $\mathbf x^\transpose\mathbf x\geqslant2$ for each nonzero $\mathbf x\in K$.
\end{prop}

\begin{proof}
The eigenspace $\mathcal E(-5)$ is spanned by vectors in $D_{73}$, since $S$ is an integer matrix.
Hence $D_{73}\cap\mathcal E(-5)$ has rank $54$.
The map $\mathbf z\mapsto\mathbf z/3+D_{73}$ from $D_{73}\cap\mathcal E(-5)$ onto $L_0/D_{73}$ has kernel $3\bigl(D_{73}\cap\mathcal E(-5)\bigr)$, which implies that $D_{73}$ has index $3^{54}$ in $L_0$.
With respect to the standard inner product, the group $D_{73}$ has determinant $4$, since it has index $2$ in $\mathbb Z^{73}$, and hence $L_0$ has determinant $4/(3^{54})^2=4/3^{108}$.

Similarly, the kernel of $13I-S$ is spanned by vectors in $D_{73}$.
These vectors lie in $K$, which is therefore a lattice of rank $\nu$ that spans the kernel of $13I-S$.

Since $\pi$ maps $L_0$ onto $L_S$ with kernel $K$, a basis of $K$ together with a preimage in $L_0$ of each of the vectors $\mathbf v_1,\ldots,\mathbf v_{73-\nu}$ is a basis of $L_0$.
The difference between each of these preimages and its image lies in the kernel of $13I-S$, which is spanned by $K$.
Thus replacing each preimage by its image does not change the determinant of the Gram matrix of this basis with respect to the standard inner product.
Since the kernel of $13I-S$ is orthogonal to each $\mathbf v_j$, it follows that the Gram matrix of $\mathbf v_1,\ldots,\mathbf v_{73-\nu}$ with respect to the standard inner product has determinant $4/(3^{108}\det K)$.

Writing each $\mathbf v_j$ in terms of an orthonormal basis of the column space of $13I-S$ consisting of eigenvectors of $S$, we find that $\det G$ is equal to $4/(3^{108}\det K)$ times the product of the diagonal entries $(13-\lambda)/2$ of $\langle\cdot,\cdot\rangle$ with respect to this basis.
This product is $2^{\nu-73}$ times the value at $x=13$ of $\Char_S(x)/(x-13)^\nu$.
Substituting $x$ with $2t+15$, we see that this product is the value at $t=-1$ of $(t+10)^{54}h(t)/\bigl(2(t+1)^\nu\bigr)$, that is, $9^{54}h^{(\nu)}(-1)/(2\,\nu!)$.
Since $9^{54}=3^{108}$, we obtain $|\det L_S|\det K=|\det G|\det K=2|h^{(\nu)}(-1)|/\nu!$.

Finally, suppose that $\nu\geqslant1$.
Then $K$ is positive definite, since its form is the standard inner product.
Let $\mathbf x\in K$ be nonzero and write $\mathbf x=\mathbf y+\mathbf z/3$ with $\mathbf y\in D_{73}$ and $\mathbf z\in D_{73}\cap\mathcal E(-5)$.
Then $3\mathbf x=3\mathbf y+\mathbf z$ lies in $D_{73}$, and so $9\mathbf x^\transpose\mathbf x$ is an even integer.
Since $\mathbf x\in\mathcal E(13)$ is orthogonal to $\mathbf z\in\mathcal E(-5)$, we have $9\mathbf x^\transpose\mathbf x=3(3\mathbf x)^\transpose\mathbf y$, which is divisible by $3$.

Take $i$ such that $|\mathbf x(i)|$ is maximal.
By considering the $i$th entry of $S\mathbf x=13\mathbf x$, we find that $13|\mathbf x(i)|$ is at most the sum of the absolute values of the other entries of $\mathbf x$.
Each of these absolute values is at most $|\mathbf x(i)|$, which is nonzero, so at least $13$ of them are nonzero, and hence $\mathbf x$ has at least $14$ nonzero entries.
Since $3\mathbf x$ is an integer vector, it follows that $9\mathbf x^\transpose\mathbf x\geqslant14$.
Thus $9\mathbf x^\transpose\mathbf x$ is a multiple of $6$ that is at least $14$, which implies that $9\mathbf x^\transpose\mathbf x\geqslant18$, that is, $\mathbf x^\transpose\mathbf x\geqslant2$.
\end{proof}

\subsection{Determinants and signatures}\label{sec:lattice-remaining}

In this subsection, we rule out the $61$ candidates in Table~\ref{tab:lattice-moved} using the determinant and signature of $L_S$.

Let $p$ be a candidate characteristic polynomial.
For the rest of this section, we suppose that $p(x)$ is the characteristic polynomial of a Seidel matrix $S$.
Each zero of $h$ has absolute value at most $9/2$ (see Section~\ref{sec:enumerating-candidates}), so the smallest eigenvalue of $S$ is $-5$ with multiplicity $54$.
It follows that $S$ corresponds to $73$ equiangular lines in $\mathbb R^{19}$ (see~\cite{vanLintSeidel}).
Since $p(x)=(x+5)^{54}2^{18}h\bigl((x-15)/2\bigr)$, the multiplicity $\nu$ of $13$ as an eigenvalue of $S$ is equal to the multiplicity of $-1$ as a zero of $h$.
Similarly, $r$ is the number of zeros of $h$ greater than $-1$ (with multiplicity).
In particular, $\sigma(L_S)=73-\nu-2r$ is determined by $h$.

Next we construct a symmetric integer matrix whose diagonal entries are all even and whose determinant is $\pm\det L_S/2$.
Let $\mathbf u$ be the column vector with entries $\mathbf u(j)=\langle\mathbf v_j,\pi\mathbf e_1\rangle$, and consider the bordered matrix
\begin{equation}\label{eq:border-gram}
 H\coloneqq\begin{pmatrix}G&\mathbf u\\\mathbf u^\transpose&6\end{pmatrix}.
\end{equation}
If $\mathbf v_j=\pi\mathbf x$ with $\mathbf x\in L_0$, then $\mathbf u(j)=\langle\pi\mathbf x,\pi\mathbf e_1\rangle=\langle\mathbf x,\mathbf e_1\rangle$.
For $\mathbf x\in D_{73}$, the number $\langle\mathbf x,\mathbf e_1\rangle$ is an integer by~\eqref{eq:form-adjacency}.
For $\mathbf z\in D_{73}\cap\mathcal E(-5)$, we have $\langle\mathbf z/3,\mathbf e_1\rangle=3\mathbf z(1)$, since $(13I-S)\mathbf z=18\mathbf z$.
Hence $\mathbf u$ is an integer vector and, since $L_S$ is even, $H$ is a symmetric integer matrix whose diagonal entries are all even.

The vectors $\mathbf v_1,\ldots,\mathbf v_{73-\nu}$ also form a basis of the column space of $13I-S$, which contains $\pi\mathbf e_1$.
By the definitions of $G$ and $\mathbf u$, the vector $G^{-1}\mathbf u$ consists of the coefficients of $\pi\mathbf e_1$ with respect to this basis.
It follows that $\mathbf u^\transpose G^{-1}\mathbf u=\langle\pi\mathbf e_1,\pi\mathbf e_1\rangle=\langle\mathbf e_1,\mathbf e_1\rangle=13/2$, since $S_{11}=0$.
Thus the Schur complement $6-\mathbf u^\transpose G^{-1}\mathbf u$ of $G$ in $H$ is equal to $-1/2$.
Using properties of the Schur complement (see~\cite[(0.8.5.1)]{HornJohnson} and~\cite{Haynsworth}), we can write
\begin{equation}\label{eq:border-invariants}
 |\det H|=|\det L_S|/2\qquad\text{and}\qquad\sigma(H)=\sigma(L_S)-1.
\end{equation}

Applying Proposition~\ref{prop:lattice-determinants}, Lemma~\ref{lem:det-parity}, and Theorem~\ref{thm:martinet} together with~\eqref{eq:hermite}, we obtain the following corollary.

\begin{cor}\label{cor:lattice-congruences}
Let $S$ be a Seidel matrix corresponding to $73$ equiangular lines in $\mathbb R^{19}$, and write $\Char_S(x)=(x+5)^{54}2^{18}h\bigl((x-15)/2\bigr)$.
Then $|\det L_S|$ is a positive even integer with the following properties:
\begin{enumerate}[label=(\roman*)]
\item if $\nu=0$ then $|\det L_S|=2|h(-1)|$, and if $\nu\geqslant1$ then
\[
 |\det L_S|\leqslant\frac{\gamma_\nu^\nu}{2^\nu}\cdot\frac{2|h^{(\nu)}(-1)|}{\nu!};
\]
\item if $\nu$ is odd then $4$ divides $|\det L_S|$;
\item if $\nu$ is even and $4$ divides $|\det L_S|$ then $8$ divides $|\det L_S|$;
\item if $|\det L_S|/2$ is odd and square-free then $\sigma(L_S)\equiv|\det L_S|/2\pmod4$;
\item if $|\det L_S|=2$ then $\sigma(L_S)\equiv\pm1\pmod8$;
\item if $|\det L_S|=4$ then $\sigma(L_S)\equiv0$ or $2\pmod8$.
\end{enumerate}
\end{cor}

\begin{proof}
Since $L_S$ is a nondegenerate even lattice, $|\det L_S|$ is a positive integer.
By~\eqref{eq:border-invariants}, we have $|\det L_S|=2|\det H|$, which is even since $H$ is an integer matrix.

By Proposition~\ref{prop:lattice-determinants}, we have $|\det L_S|\det K=2|h^{(\nu)}(-1)|/\nu!$, where $\det K=1$ if $\nu=0$.
If $\nu\geqslant1$ then $K$ is a positive definite lattice of rank $\nu$ such that $\mathbf x^\transpose\mathbf x\geqslant2$ for each nonzero $\mathbf x\in K$, so $\det K\geqslant2^\nu/\gamma_\nu^\nu$ by~\eqref{eq:hermite}.
This yields~(i).

If $\nu$ is odd then $H$ has odd order, so $|\det L_S|/2=|\det H|$ is even by Lemma~\ref{lem:det-parity}(i).
If $\nu$ is even and $4$ divides $|\det L_S|$, then $H$ has even order and even determinant, and hence $4$ divides $|\det L_S|/2$ by Lemma~\ref{lem:det-parity}(ii).
This proves~(ii) and~(iii).

If $|\det L_S|/2$ is odd and square-free then $\sigma(H)\equiv|\det L_S|/2-1\pmod4$ by Lemma~\ref{lem:det-parity}(iii), and hence $\sigma(L_S)=\sigma(H)+1\equiv|\det L_S|/2\pmod4$, which proves~(iv).
If $|\det L_S|=2$ then $L_S$ is an even lattice of determinant $\pm2$, and~(v) follows from Theorem~\ref{thm:martinet}.
If $|\det L_S|=4$ then $H$ is the Gram matrix of a basis of an even lattice of determinant $\pm2$, and~(vi) follows from Theorem~\ref{thm:martinet}, since $\sigma(L_S)=\sigma(H)+1$.
\end{proof}

For example, consider $p(x)=p_{771}(x)=(x+5)^{54}(x-12)(x-13)^{4}(x-15)^{10}(x^2-28x+183)^{2}$ in Table~\ref{tab:lattice-moved}, for which $\nu=4$ and $r=12$, so that $\sigma(L_S)=73-4-24=45$.
Since $2|h^{(4)}(-1)|/4!=18$, Corollary~\ref{cor:lattice-congruences}(i) gives $|\det L_S|\leqslant18\gamma_4^4/2^4=9/2$, which implies that $|\det L_S|$ is $2$ or $4$.
However, $|\det L_S|\ne4$ by Corollary~\ref{cor:lattice-congruences}(iii).
Since $45\equiv5\pmod8$, we also have $|\det L_S|\ne2$ by Corollary~\ref{cor:lattice-congruences}(v).
Thus $p_{771}$ is not the characteristic polynomial of any Seidel matrix.
Now we can rule out the $61$ candidates in Table~\ref{tab:lattice-moved}.

\begin{lem}\label{lem:lattice-61}
There does not exist a Seidel matrix $S$ whose characteristic polynomial is equal to any of the $61$ polynomials in Table~\ref{tab:lattice-moved}.
\end{lem}

\begin{proof}
Each polynomial in Table~\ref{tab:lattice-moved} is listed together with the numbers $\nu$, $r$, $|\det L_S|\det K$, and $\sigma(L_S)$.
In each case, no positive even integer has properties~(i)--(vi) of Corollary~\ref{cor:lattice-congruences}.
\end{proof}

\subsection{Angle vectors and bordered matrices}\label{sec:lattice-angles}

Now we use the angle vectors of $S$ to restrict the determinant and signature of $L_S$ further.
Recall that $\mathcal I_a=\{i\in\{1,\ldots,73\}:\Char_{S[\bar i]}(x)=\mathfrak f_a(x)\}$ for each deck index $a$.

Let $a$ be a deck index such that $13\notin\Lambda_p$ or $\mathsf f_a(-1)=0$.
We define
\begin{equation}\label{eq:lattice-angle-evaluation}
 s_a\coloneqq\begin{cases}
 \dfrac{9\mathsf f_a(-1)}{2\Min_{\mathsf p}(-1)}, & \text{if }13\notin\Lambda_p;\\[8pt]
 \dfrac{9\mathsf f_a'(-1)}{2\Min_{\mathsf p}'(-1)}, & \text{if }13\in\Lambda_p\text{ and }\mathsf f_a(-1)=0.
 \end{cases}
\end{equation}

Let $i\in\mathcal I_a$.
Since $\Char_{S[\bar i]}(x)=\mathfrak f_a(x)$, we have $\Char_{S[\bar i]}(x)/\Char_S(x)=f(x)/\Min_p(x)$ with $\mathfrak f=\mathfrak f_a$.
Substituting $x$ with $2t+15$ in the first identity in~\eqref{eq:angles} with $M=S$ and using~\eqref{eq:shifted-common-factor}, we obtain
\[
 \mathsf f_a(t)=2\Min_{\mathsf p}(t)\sum_{\lambda\in\Lambda_p}\frac{\bm\alpha_\lambda^2(i)}{2t+15-\lambda}.
\]
If $13\in\Lambda_p$ then $\mathsf f_a(-1)=0$ by our assumption, so $\bm\alpha_{13}(i)=0$ by~\eqref{eq:shifted-angles}.
In this case, $-1$ is a zero of both $\mathsf f_a(t)$ and $\Min_{\mathsf p}(t)$, and we first divide both sides by $t+1$.
In both cases, setting $t=-1$ and comparing with~\eqref{eq:lattice-angle-evaluation}, we obtain
\begin{equation}\label{eq:angle-sum}
 9\sum_{\lambda\in\Lambda_p\backslash\{13\}}\frac{\bm\alpha_\lambda^2(i)}{13-\lambda}=s_a.
\end{equation}

We say that two rational numbers are congruent modulo $1$ if their difference is an integer.
Using~\eqref{eq:angle-sum} together with the matrix $H$ in~\eqref{eq:border-gram} and Theorem~\ref{thm:martinet}, we obtain the following lemma.

\begin{lem}\label{lem:coordinate-border}
Let $a$ be a deck index such that $\mathcal I_a$ is nonempty, and suppose that $13\notin\Lambda_p$ or $\mathsf f_a(-1)=0$.
Then
\begin{enumerate}[label=(\roman*)]
\item $|\det L_S|\,s_a$ and $(\det L_S)^2s_a/4$ are integers;
\item if $|\det L_S|=6$ and $s_a\equiv2/3\pmod1$, or if $|\det L_S|=8$ and $s_a\equiv3/4\pmod1$, then $\sigma(L_S)\equiv\pm1\pmod8$;
\item if $|\det L_S|=8$ and $s_a\equiv5/8\pmod1$ then $\sigma(L_S)\equiv0$ or $6\pmod8$.
\end{enumerate}
\end{lem}

\begin{proof}
Let $i\in\mathcal I_a$.
By our assumption on $a$ and~\eqref{eq:shifted-angles}, we have $\bm\alpha_{13}(i)=0$ if $13\in\Lambda_p$, so the vector $\mathbf e_i$ is orthogonal to the kernel of $13I-S$, that is, $\mathbf e_i=\sum_{\lambda\in\Lambda_p\backslash\{13\}}P_\lambda\mathbf e_i$.
Let
\[
 \mathbf y=6\sum_{\lambda\in\Lambda_p\backslash\{13\}}\frac{P_\lambda\mathbf e_i}{13-\lambda}.
\]
Then $(13I-S)\mathbf y=6\mathbf e_i$ and $\mathbf y$ lies in the column space of $13I-S$, so $\langle\pi\mathbf x,\mathbf y\rangle=\langle\pi\mathbf x,\pi\mathbf y\rangle=\langle\mathbf x,\mathbf y\rangle=3\mathbf x(i)$ for all $\mathbf x\in\mathbb R^{73}$.

Let $\mathbf z$ be the column vector with entries $\langle\mathbf v_1,\mathbf y\rangle,\ldots,\langle\mathbf v_{73-\nu},\mathbf y\rangle,\langle\pi\mathbf e_1,\mathbf y\rangle$.
If $\mathbf v_j=\pi\mathbf x$ with $\mathbf x\in L_0$, then $\langle\mathbf v_j,\mathbf y\rangle=3\mathbf x(i)$, which is an integer since $3L_0\subseteq\mathbb Z^{73}$.
Furthermore, $\langle\pi\mathbf e_1,\mathbf y\rangle=3\mathbf e_1(i)$, which is $0$ or $3$.
Therefore $\mathbf z$ is an integer vector.

Since the column space of $13I-S$ is spanned by $L_S$, the vector $\mathbf y$ is a linear combination of $\mathbf v_1,\ldots,\mathbf v_{73-\nu}$.
By the definitions of $G$, $\mathbf u$, and $H$, the vector $H^{-1}\mathbf z$ consists of the coefficients of this linear combination followed by $0$.
Hence, using $\mathbf e_i^\transpose P_\lambda\mathbf e_i=\bm\alpha_\lambda^2(i)$ together with~\eqref{eq:angle-sum}, we obtain
\[
 \mathbf z^\transpose H^{-1}\mathbf z=\langle\mathbf y,\mathbf y\rangle=3\mathbf y(i)=18\sum_{\lambda\in\Lambda_p\backslash\{13\}}\frac{\bm\alpha_\lambda^2(i)}{13-\lambda}=2s_a.
\]

The matrix $|\det H|\,H^{-1}=\pm\operatorname{adj}(H)$ has integer entries, and so does the vector $|\det H|\,H^{-1}\mathbf z$.
By~\eqref{eq:border-invariants}, it follows that $|\det L_S|\,s_a=\mathbf z^\transpose|\det H|\,H^{-1}\mathbf z$ is an integer.
Furthermore, we have
\[
 (\det L_S)^2s_a/2=\bigl(|\det H|\,H^{-1}\mathbf z\bigr)^\transpose H\bigl(|\det H|\,H^{-1}\mathbf z\bigr),
\]
which is even since $H$ is a symmetric integer matrix whose diagonal entries are all even.
This proves~(i).

Now suppose that $|\det L_S|=6$ and $s_a\equiv2/3\pmod1$, or that $|\det L_S|=8$ and $s_a\equiv3/4\pmod1$.
Then the Schur complement of $H$ in the bordered matrix
\[
 \begin{pmatrix}H&\mathbf z\\\mathbf z^\transpose&2\lceil s_a\rceil\end{pmatrix}
\]
is $2\lceil s_a\rceil-2s_a$, which is equal to $4/|\det L_S|$.
Using properties of the Schur complement and~\eqref{eq:border-invariants}, we see that this matrix has determinant $\pm2$ and signature $\sigma(H)+1=\sigma(L_S)$.
Since this matrix is a symmetric integer matrix whose diagonal entries are all even, it is the Gram matrix of a basis of an even lattice, and~(ii) follows from Theorem~\ref{thm:martinet}.

Finally, suppose that $|\det L_S|=8$ and $s_a\equiv5/8\pmod1$, so that $2\lceil s_a\rceil-2s_a=3/4$.
Then the Schur complement of $H$ in the bordered matrix
\[
 \begin{pmatrix}H&\mathbf z&\mathbf 0\\\mathbf z^\transpose&2\lceil s_a\rceil&1\\\mathbf 0^\transpose&1&2\end{pmatrix}
\]
is $\left(\begin{smallmatrix}3/4&1\\1&2\end{smallmatrix}\right)$, which is positive definite and has determinant $1/2$.
Hence the bordered matrix has determinant $\pm2$ and signature $\sigma(H)+2=\sigma(L_S)+1$, and~(iii) follows similarly.
\end{proof}

\subsection{The remaining nine candidates}\label{sec:lattice-candidates}

In this subsection, we rule out the nine candidates from part~(v) of Theorem~\ref{thm:candpols}.
First we rule out $p_{414}$ using the lattice $K$.

\begin{lem}\label{lem:p414}
There does not exist a Seidel matrix $S$ with characteristic polynomial
\[
 \Char_S(x)=p_{414}(x)=(x+5)^{54}(x-13)^{3}(x-15)^{10}(x^2-26x+161)^{2}(x^2-29x+200).
\]
\end{lem}

\begin{proof}
Suppose a Seidel matrix $S$ has characteristic polynomial $p=p_{414}$.
Then $\nu=3$, $r=13$, and $\sigma(L_S)=44$.
By Proposition~\ref{prop:lattice-determinants}, the lattice $K$ has rank $3$ and hence spans $\mathcal E(13)$.
Furthermore, $|\det L_S|\det K=2|h^{(3)}(-1)|/3!=32$.
By Corollary~\ref{cor:lattice-congruences}(i) and~(ii), we have $|\det L_S|\leqslant32\gamma_3^3/2^3=8$ and $4$ divides $|\det L_S|$.
Since $44\equiv4\pmod8$, Corollary~\ref{cor:lattice-congruences}(vi) gives $|\det L_S|\ne4$.
Therefore $|\det L_S|=8$ and $\det K=4$.

Let $i\in\{1,\ldots,73\}$ be such that $\bm\alpha_{13}(i)>0$, that is, $\mathbf e_i$ is not orthogonal to $\mathcal E(13)$.
We will show that $\bm\alpha_{13}^2(i)\geqslant1/12$.
Since $K\subseteq L_0$ and $3L_0\subseteq\mathbb Z^{73}$, the numbers $3\mathbf x(i)$ with $\mathbf x\in K$ form a subgroup of $\mathbb Z$, which is nonzero since $K$ spans $\mathcal E(13)$ and $\mathbf e_i$ is not orthogonal to $\mathcal E(13)$.
Hence we can choose $\mathbf y\in K$ with $\mathbf y(i)\ne0$ such that $\mathbf x(i)/\mathbf y(i)$ is an integer for each $\mathbf x\in K$.
Then, for each $\mathbf x\in K$, the vector $\mathbf x-(\mathbf x(i)/\mathbf y(i))\mathbf y$ lies in $K\cap\mathbf e_i^\perp$.
It follows that a basis of $K\cap\mathbf e_i^\perp$ together with $\mathbf y$ is a basis of $K$.
In particular, the lattice $K\cap\mathbf e_i^\perp$ is positive definite of rank $2$, and $\mathbf x^\transpose\mathbf x\geqslant2$ for each nonzero $\mathbf x$ in it by Proposition~\ref{prop:lattice-determinants}.
By~\eqref{eq:hermite} with $\gamma_2^2=4/3$, its determinant is at least $3$.

On the other hand, let $\mathbf z$ be the orthogonal projection of $\mathbf y$ onto the subspace spanned by $K\cap\mathbf e_i^\perp$.
Replacing $\mathbf y$ by $\mathbf y-\mathbf z$ does not change the determinant of the Gram matrix of this basis of $K$, and $\mathbf y-\mathbf z$ is orthogonal to $K\cap\mathbf e_i^\perp$.
Thus $\det K=\|\mathbf y-\mathbf z\|^2\det(K\cap\mathbf e_i^\perp)$.
Since $\mathbf y$ and $\mathbf z$ lie in $\mathcal E(13)$ and $\mathbf z(i)=0$, we have $(\mathbf y-\mathbf z)^\transpose P_{13}\mathbf e_i=\mathbf y(i)$.
By the Cauchy-Schwarz inequality, it follows that $\|\mathbf y-\mathbf z\|\geqslant|\mathbf y(i)|/\bm\alpha_{13}(i)$, which is at least $1/(3\bm\alpha_{13}(i))$ since $3\mathbf y(i)$ is a nonzero integer.
Therefore $3\leqslant\det(K\cap\mathbf e_i^\perp)\leqslant9\bm\alpha_{13}^2(i)\det K=36\bm\alpha_{13}^2(i)$, and hence $\bm\alpha_{13}^2(i)\geqslant1/12$, as required.

By~\eqref{eq:shifted-common-factor} and~\eqref{eq:shifted-angles}, we have $\Min_{\mathsf p}'(-1)=-36$ and $\bm\alpha_{13}^2(j)=-\mathsf f_a(-1)/36$ for each deck index $a$ and each $j\in\mathcal I_a$.
Hence $\mathsf f_a(-1)=0$ or $\mathsf f_a(-1)\leqslant-3$ for each deck index $a$ with $\mathcal I_a$ nonempty.
Out of the $160$ polynomials in $\Deck(p)$, only $91$ satisfy this condition.

Since $27$ is a zero modulo $37$ of the irreducible factor $2t^2+t-5$ of $h$, which has multiplicity one, we have $\Sim_{\mathsf p}(27)\equiv0\pmod{37}$.
By Corollary~\ref{cor:quadratic-character}, the support of the interlacing configuration of $S$ is contained in one of two sets: the $47$ of these $91$ polynomials $\mathfrak f_a$ for which $\mathsf f_a(27)$ is zero or a square modulo $37$, and the $45$ for which $\mathsf f_a(27)$ is zero or a nonsquare modulo $37$.
However, these two sets have certificates of infeasibility $(19,0,0,-8,5,-3,0)$ and $(10,0,0,-1,1,0,0)$, respectively, which contradicts Corollary~\ref{cor:infeasibility}.
\end{proof}

Now we employ Lemma~\ref{lem:coordinate-border} to rule out $p_{60}$ and $p_{59}$.
Since $13$ is not a zero of either polynomial, this lemma applies to each deck index $a$ with $\mathcal I_a$ nonempty.

\begin{lem}\label{lem:p60}
There does not exist a Seidel matrix $S$ with characteristic polynomial
\[
 \Char_S(x)=p_{60}(x)=(x+5)^{54}(x-11)^{2}(x-15)^{14}(x^3-38x^2+465x-1832).
\]
\end{lem}

\begin{proof}
Suppose a Seidel matrix $S$ has characteristic polynomial $p=p_{60}$.
Then $\nu=0$, $r=15$, and $\sigma(L_S)=43$.
By Corollary~\ref{cor:lattice-congruences}(i), we have $|\det L_S|=2|h(-1)|=6$.
By~\eqref{eq:shifted-common-factor} and~\eqref{eq:lattice-angle-evaluation}, we have $\Min_{\mathsf p}(-1)=27/2$ and $s_a=\mathsf f_a(-1)/3$ for each deck index $a$.

We claim that $\mathsf f_a(-1)\geqslant-1$ for each deck index $a$ with $\mathcal I_a$ nonempty.
Let $i\in\mathcal I_a$.
By the Spectral Decomposition Theorem, we have $\sum_{\lambda\in\Lambda_p}\lambda^j\bm\alpha_\lambda^2(i)=(S^j)_{ii}$ for $j\in\{0,1,2\}$.
The cubic factor of $p(x)$ is negative at $7$, $13$, and $15$ and positive at $9$, $11$, and $17$, so it has a zero in each of the intervals $(7,9)$, $(11,13)$, and $(15,17)$.
Since the other eigenvalues of $S$ are $-5$, $11$, and $15$, each eigenvalue $\lambda$ of $S$ is equal to $-5$, lies in the interval $(7,13)$, or is at least $15$.
In each case, we have
\[
 \frac{27}{13-\lambda}+\frac{\lambda^2-4\lambda-57}{8}=\frac{(\lambda+5)(\lambda-7)(\lambda-15)}{8(\lambda-13)}\geqslant0.
\]
Multiplying this inequality by $\bm\alpha_\lambda^2(i)$ and summing over $\lambda\in\Lambda_p$, we obtain $3s_a+\bigl((S^2)_{ii}-4S_{ii}-57\bigr)/8\geqslant0$ by~\eqref{eq:angle-sum}.
Since $s_a=\mathsf f_a(-1)/3$, $(S^2)_{ii}=72$, and $S_{ii}=0$, this gives $\mathsf f_a(-1)+(72-57)/8\geqslant0$.
The claim follows since $\mathsf f_a(-1)$ is an integer.

Evaluating the first equation of~\eqref{eq:shifted-derivative} at $t=-1$, we obtain $\sum_{\mathfrak f\in\Deck(p)}n_{\mathfrak f}\mathsf f(-1)=\Res_{\mathsf p}(-1)=-45$.
Since this sum is negative, it follows from the claim that $\mathsf f_a(-1)=-1$ for some deck index $a$ with $\mathcal I_a$ nonempty.
Then $s_a=-1/3\equiv2/3\pmod1$, and Lemma~\ref{lem:coordinate-border}(ii) gives $\sigma(L_S)\equiv\pm1\pmod8$.
This is a contradiction since $\sigma(L_S)=43\equiv3\pmod8$.
\end{proof}

To rule out $p_{59}$, we also use the notion of a warranted polynomial~\cite[Section~2.4]{GS24}.
We say that $\mathfrak f(x)\in\Deck(p)$ is \textbf{$p(x)$-warranted} if the $\mathfrak f(x)$-entry of every interlacing configuration for $p(x)$ is positive.
Let $a$ be a deck index.
By~\eqref{eq:shifted-derivative} and Farkas' Lemma (see~\cite[Theorem~4.1]{GSY21}), if there exists $\mathbf c\in\mathbb R^e$ such that $\operatorname{Coeff}(\mathsf f_a)\,\mathbf c<0$, $\operatorname{Coeff}(\mathsf f_b)\,\mathbf c\geqslant0$ for each deck index $b\ne a$, and $\operatorname{Coeff}(\Res_{\mathsf p})\,\mathbf c<0$, then $\mathfrak f_a$ is $p(x)$-warranted.
The vector $\mathbf c$ is called a \textbf{certificate of warranty} for $\mathfrak f_a$.

\begin{lem}\label{lem:p59}
There does not exist a Seidel matrix $S$ with characteristic polynomial
\[
 \Char_S(x)=p_{59}(x)=(x+5)^{54}(x-9)(x-11)^{2}(x-12)(x-15)^{14}(x-17).
\]
\end{lem}

\begin{proof}
Suppose a Seidel matrix $S$ has characteristic polynomial $p=p_{59}$.
Then $\nu=0$, $r=15$, and $\sigma(L_S)=43$.
By Corollary~\ref{cor:lattice-congruences}(i), we have $|\det L_S|=2|h(-1)|=8$.
By~\eqref{eq:shifted-common-factor} and~\eqref{eq:lattice-angle-evaluation}, we have $\Min_{\mathsf p}(-1)=18$ and $s_a=\mathsf f_a(-1)/4$ for each deck index $a$.
The polynomial $\mathfrak f_3$, for which $\mathsf f_3(t)=t^5+8t^4+20t^3+11t^2-18t-17$, is $p(x)$-warranted with certificate of warranty $(-150,0,0,10,-5,3)$, and $p(x)$ has $61$ interlacing characteristic polynomials.
Hence $\mathcal I_3$ is nonempty, and $s_3=\mathsf f_3(-1)/4=-1/4\equiv3/4\pmod1$.
Then Lemma~\ref{lem:coordinate-border}(ii) gives $\sigma(L_S)\equiv\pm1\pmod8$.
This is a contradiction since $\sigma(L_S)=43\equiv3\pmod8$.
\end{proof}

Each of the remaining six candidates has $13$ as a zero.
For these candidates, Lemma~\ref{lem:coordinate-border} applies only to deck indices $a$ with $\mathsf f_a(-1)=0$, that is, with $\bm\alpha_{13}(i)=0$ for all $i\in\mathcal I_a$.
The next lemma puts restrictions on $s_a$ modulo $1$ for four of these candidates.

\begin{lem}\label{lem:zero-angle-residues}
Suppose that $p$ is $p_{304}$, $p_{307}$, $p_{313}$, or $p_{340}$, and let $a$ be a deck index such that $\mathcal I_a$ is nonempty and $\mathsf f_a(-1)=0$.
\begin{enumerate}[label=(\roman*)]
\item If $p$ is $p_{313}$ or $p_{340}$ then $s_a\equiv0$ or $1/3\pmod1$.
\item If $p$ is $p_{304}$ or $p_{307}$ then $s_a\equiv0$, $1/4$, $1/3$, or $1/2\pmod1$.
\end{enumerate}
\end{lem}

\begin{proof}
For each of these four candidates, we have $\nu=2$, $r=14$, and $\sigma(L_S)=43$.
Since $\nu$ is even, $|\det L_S|\ne4$ by Corollary~\ref{cor:lattice-congruences}(iii), and since $43\equiv3\pmod8$, $|\det L_S|\ne2$ by Corollary~\ref{cor:lattice-congruences}(v).
By~\eqref{eq:shifted-common-factor}, the number $\Min_{\mathsf p}'(-1)$ is equal to $-54$ if $p$ is $p_{304}$ or $p_{307}$, to $27/2$ if $p=p_{313}$, and to $81/2$ if $p=p_{340}$.
Hence, by~\eqref{eq:lattice-angle-evaluation}, we have $s_a=-\mathsf f_a'(-1)/12$, $s_a=\mathsf f_a'(-1)/3$, and $s_a=\mathsf f_a'(-1)/9$, respectively.
By Lemma~\ref{lem:coordinate-border}(i), the numbers $|\det L_S|\,s_a$ and $(\det L_S)^2s_a/4$ are integers.

First suppose that $p$ is $p_{313}$ or $p_{340}$.
Then $|\det L_S|\det K=18$, and Corollary~\ref{cor:lattice-congruences}(i) gives $|\det L_S|\leqslant18\gamma_2^2/2^2=6$, which implies that $|\det L_S|=6$.
It follows that $6s_a$ and $9s_a$ are integers, and hence so is $3s_a=9s_a-6s_a$.
By Lemma~\ref{lem:coordinate-border}(ii), we also have $s_a\not\equiv2/3\pmod1$, since $\sigma(L_S)=43\equiv3\pmod8$.
Therefore $s_a\equiv0$ or $1/3\pmod1$, which proves~(i).

Now suppose that $p$ is $p_{304}$ or $p_{307}$.
Then $|\det L_S|\det K=24$, and Corollary~\ref{cor:lattice-congruences}(i) gives $|\det L_S|\leqslant24\gamma_2^2/2^2=8$, which implies that $|\det L_S|$ is $6$ or $8$.
If $|\det L_S|=6$ then, by the same argument as in the first case, we have $s_a\equiv0$ or $1/3\pmod1$.
If $|\det L_S|=8$ then $8s_a$ and $12s_a=-\mathsf f_a'(-1)$ are integers, and hence so is $4s_a=12s_a-8s_a$.
By Lemma~\ref{lem:coordinate-border}(ii), we also have $s_a\not\equiv3/4\pmod1$, so $s_a\equiv0$, $1/4$, or $1/2\pmod1$.
This proves~(ii).
\end{proof}

Now we can rule out these four candidates.

\begin{lem}\label{lem:four-lattice}
There does not exist a Seidel matrix $S$ whose characteristic polynomial is equal to $p_{304}$, $p_{307}$, $p_{313}$, or $p_{340}$.
\end{lem}

\begin{proof}
Suppose a Seidel matrix $S$ has characteristic polynomial $p$, where $p$ is $p_{304}$, $p_{307}$, $p_{313}$, or $p_{340}$.
Let $\mathfrak D$ be the set of polynomials $\mathfrak f_a\in\Deck(p)$ such that $\mathsf f_a(-1)\ne0$ or $s_a$ satisfies the congruence for $p$ in Lemma~\ref{lem:zero-angle-residues}(i) or~(ii).
By Lemma~\ref{lem:zero-angle-residues}, the support of the interlacing configuration of $S$ is contained in $\mathfrak D$.
If $p=p_{307}$ then $\mathfrak D$ consists of $254$ of the $303$ polynomials in $\Deck(p)$ and has certificate of infeasibility $(-9,0,0,2,-1,0,-1)$, which contradicts Corollary~\ref{cor:infeasibility}.
Similarly, if $p=p_{313}$ then $\mathfrak D$ consists of $19$ of the $24$ polynomials in $\Deck(p)$ and has certificate of infeasibility $(22,0,0,-2,1,0)$, which is again a contradiction.

Now suppose that $p=p_{340}$.
Then $\mathfrak D$ consists of $133$ of the $171$ polynomials in $\Deck(p)$.
Since $7$ is a zero modulo $37$ of the irreducible factor $2t^2+3t-8$ of $h$, which has multiplicity one, we have $\Sim_{\mathsf p}(7)\equiv0\pmod{37}$.
By Corollary~\ref{cor:quadratic-character}, the support is contained in one of two sets: the $71$ polynomials $\mathfrak f_a\in\mathfrak D$ for which $\mathsf f_a(7)$ is zero or a square modulo $37$, and the $67$ for which $\mathsf f_a(7)$ is zero or a nonsquare modulo $37$.
However, these two sets have certificates of infeasibility $(-38,0,0,13,-5,3)$ and $(2,0,0,0,-1,2)$, respectively, which contradicts Corollary~\ref{cor:infeasibility}.

The case $p=p_{304}$ follows similarly.
Here $\mathfrak D$ consists of $286$ of the $359$ polynomials in $\Deck(p)$, and we use the zero $445$ modulo $503$ of the irreducible factor $2t^3+7t^2-11$ of $h$, which has multiplicity one.
The two corresponding sets have $145$ and $141$ polynomials, with certificates of infeasibility $(-3606,0,0,134,-48,17,-5,0)$ and $(753,0,0,-28,12,-5,2,-1)$, respectively.
\end{proof}

Next we rule out $p_{112}$ using part~(iii) of Lemma~\ref{lem:coordinate-border}.

\begin{lem}\label{lem:p112}
There does not exist a Seidel matrix $S$ with characteristic polynomial
\[
 \Char_S(x)=p_{112}(x)=(x+5)^{54}(x-11)^{2}(x-13)(x-15)^{14}(x^2-25x+140).
\]
\end{lem}

\begin{proof}
Suppose a Seidel matrix $S$ has characteristic polynomial $p=p_{112}$.
Then $\nu=1$, $r=15$, $\sigma(L_S)=42$, and $|\det L_S|\det K=16$.
By Corollary~\ref{cor:lattice-congruences}(i) and~(ii), we have $|\det L_S|\leqslant16\gamma_1/2=8$ and $4$ divides $|\det L_S|$, and so $|\det L_S|$ is $4$ or $8$.
By~\eqref{eq:shifted-common-factor} and~\eqref{eq:lattice-angle-evaluation}, we have $\Min_{\mathsf p}'(-1)=36$ and $s_a=\mathsf f_a'(-1)/8$ for each deck index $a$ with $\mathsf f_a(-1)=0$.
Let $a$ be such a deck index with $\mathcal I_a$ nonempty, and suppose that $s_a\equiv5/8\pmod1$.
Then $4s_a$ is not an integer, so $|\det L_S|=8$ by Lemma~\ref{lem:coordinate-border}(i).
Now Lemma~\ref{lem:coordinate-border}(iii) gives $\sigma(L_S)\equiv0$ or $6\pmod8$, which is impossible since $\sigma(L_S)=42\equiv2\pmod8$.
It follows that the support of the interlacing configuration of $S$ is contained in the set $\mathfrak D$ of the polynomials $\mathfrak f_a\in\Deck(p)$ such that $\mathsf f_a(-1)\ne0$ or $\mathsf f_a'(-1)\not\equiv5\pmod8$, which consists of $87$ of the $90$ polynomials in $\Deck(p)$.

The coefficient of $t^2$ in $\Res_{\mathsf p}(t)$ is $945$.
Comparing the coefficients of $t^2$ in the first equation of~\eqref{eq:shifted-derivative} and using the second, we obtain
\[
 \sum_{\mathfrak f\in\Deck(p)}n_{\mathfrak f}\bigl(\operatorname{coeff}_2(\mathsf f)-13\bigr)=945-13\cdot73=-4.
\]
Hence $\operatorname{coeff}_2(\mathsf f_a)<13$ for some $\mathfrak f_a$ in the support.
We find that $\operatorname{coeff}_2(\mathsf f_a)\geqslant12$ for each deck index $a$, with equality only for the two polynomials $\mathfrak f_0$ and $\mathfrak f_1$, where
\[
 \mathsf f_0(t)=t^5+8t^4+20t^3+12t^2-12t-9\quad\text{and}\quad\mathsf f_1(t)=t^5+8t^4+20t^3+12t^2-12t-8.
\]
Thus the support contains $\mathfrak f_0$ or $\mathfrak f_1$.

The irreducible factor $2t^2+5t-5$ of $h$ has multiplicity one, its zeros modulo $37$ are $22$ and $31$, and $4$ is one of its zeros modulo $47$.
Thus $\Sim_{\mathsf p}(22)\equiv\Sim_{\mathsf p}(31)\equiv0\pmod{37}$ and $\Sim_{\mathsf p}(4)\equiv0\pmod{47}$.

First suppose that the support contains $\mathfrak f_0$.
The values of $\mathsf f_0(t)$ at $22$ and $31$ are congruent to $21$ and $25$ modulo $37$, which are squares, and its value at $4$ is congruent to $22$ modulo $47$, which is not a square.
By Corollary~\ref{cor:quadratic-character}, for each $\mathfrak f_a$ in the support, each of $\mathsf f_a(22)$ and $\mathsf f_a(31)$ is zero or a square modulo $37$, and $\mathsf f_a(4)$ is zero or a nonsquare modulo $47$.
Out of the $87$ polynomials in $\mathfrak D$, only nine have these properties.
The vector $\mathbf c=(1,0,0,1,1,1)$ satisfies $\operatorname{Coeff}(\mathsf f_a)\,\mathbf c\equiv0\pmod4$ for each of these nine polynomials $\mathfrak f_a$.
Since the entries of the interlacing configuration of $S$ are integers, \eqref{eq:shifted-derivative} gives $\operatorname{Coeff}(\Res_{\mathsf p})\,\mathbf c\equiv0\pmod4$.
This is a contradiction since $\operatorname{Coeff}(\Res_{\mathsf p})\,\mathbf c=-422\equiv2\pmod4$.

Now suppose that the support contains $\mathfrak f_1$.
The values of $\mathsf f_1(t)$ at $22$ and $31$ are congruent to $22$ and $26$ modulo $37$, of which only $26$ is a square, and its value at $4$ is congruent to $23$ modulo $47$, which is not a square.
By Corollary~\ref{cor:quadratic-character}, for each $\mathfrak f_a$ in the support, $\mathsf f_a(22)$ is zero or a nonsquare modulo $37$, $\mathsf f_a(31)$ is zero or a square modulo $37$, and $\mathsf f_a(4)$ is zero or a nonsquare modulo $47$.
Out of the $87$ polynomials in $\mathfrak D$, only $12$ have these properties.
However, the set of these $12$ polynomials has certificate of infeasibility $(9,0,0,0,0,1)$, which contradicts Corollary~\ref{cor:infeasibility}.
\end{proof}

Finally, to rule out $p_{1299}$, we also use certificates for single rows, which we define below.
Let $a$ be a deck index and let $\mathfrak D$ be a subset of $\Deck(p)$ that contains the support of the interlacing configuration of $S$.
By~\eqref{eq:row-vector}, if there exists $\mathbf y\in\mathbb R^{6e-6}$ such that $\mathbf r_a\mathbf y<0$ and $\mathbf w_b(q)\,\mathbf y\geqslant0$ for all $\mathfrak f_b\in\mathfrak D$ and $q\in\mathcal K_{a,b}$, then $\mathcal I_a$ is empty.
Indeed, suppose that $i\in\mathcal I_a$, and let $b$ be a deck index and $j\in\mathcal I_b\backslash\{i\}$.
Then $\mathfrak f_b$ is in the support, and hence in $\mathfrak D$.
Since $S_{ij}C_{ij}(t)\in\mathcal K_{a,b}$ (see Section~\ref{sec:admissible-cofactors}), we have $\mathbf w_b(S_{ij}C_{ij})\,\mathbf y\geqslant0$.
Therefore multiplying both sides of~\eqref{eq:row-vector} from the right by $\mathbf y$ yields $\mathbf r_a\mathbf y\geqslant0$, which is a contradiction.
The vector $\mathbf y$ is called a \textbf{certificate for a single row} with respect to $\mathfrak D$.

\begin{lem}\label{lem:p1299}
There does not exist a Seidel matrix $S$ with characteristic polynomial
\[
 \Char_S(x)=p_{1299}(x)=(x+5)^{54}(x-13)^{6}(x-15)^{8}(x-17)(x^4-55x^3+1111x^2-9757x+31452).
\]
\end{lem}

\begin{proof}
Suppose a Seidel matrix $S$ has characteristic polynomial $p=p_{1299}$.
Then $\nu=6$, $r=11$, $\sigma(L_S)=45$, and $|\det L_S|\det K=48$.
By Corollary~\ref{cor:lattice-congruences}(i), we have $|\det L_S|\leqslant48\gamma_6^6/2^6=16$, and then parts~(iii)--(v) give $|\det L_S|\in\{8,10,16\}$.
The only compatible subset for $p$ (see Remark~\ref{rem:retained}) consists of the polynomials $\mathfrak f_a$ with the following $30$ deck indices $a$:
\begin{align*}
 &0,5,13,27,34,39,45,49,83,112,195,202,203,214,337,\\
 &424,448,449,536,607,711,724,769,895,989,1046,1174,1287,1302,1322.
\end{align*}
By Lemma~\ref{lem:retained}, the support of the interlacing configuration of $S$ is contained in this subset.

For $a\in\{5,45,711,1046,1174,1287\}$, we have $\mathsf f_a(-1)=0$ and $\mathsf f_a'(-1)\equiv16\pmod{24}$.
By~\eqref{eq:shifted-common-factor} and~\eqref{eq:lattice-angle-evaluation}, we have $\Min_{\mathsf p}'(-1)=108$ and $s_a=\mathsf f_a'(-1)/24\equiv2/3\pmod1$.
If $\mathcal I_a$ is nonempty then, by Lemma~\ref{lem:coordinate-border}(i), the number $|\det L_S|\,s_a$ is an integer, which implies that $3$ divides $|\det L_S|$.
This is impossible since $|\det L_S|\in\{8,10,16\}$.
Thus $\mathcal I_a$ is empty for these six deck indices.

It follows that the support of the interlacing configuration of $S$ is contained in the set $\mathfrak D$ of the other $24$ polynomials in the compatible subset.
For the deck index $195$, there exists a certificate for a single row with respect to $\mathfrak D$, and hence $\mathcal I_{195}$ is empty.
We then apply the same procedure to the deck indices $424$, $449$, $337$, $202$, $536$, $39$, and $0$ in turn, each time with respect to the set obtained from $\mathfrak D$ by removing the polynomials $\mathfrak f_a$ for which we have already shown that $\mathcal I_a$ is empty.
These eight certificates are given in Table~\ref{tab:single-row-certificates} below.
As a result, we are left with a set of $16$ polynomials, which has certificate of infeasibility $(4,0,0,-1,0,-1,0,0)$.
This contradicts Corollary~\ref{cor:infeasibility}.
\end{proof}

\begin{table}[htbp]
\centering
\footnotesize
\begin{tabular}{@{}r|>{\raggedright\arraybackslash\hangindent=1em}p{\dimexpr\textwidth-6em\relax}@{}}
Deck index & Certificate for a single row \\ \hline
$195$ & $(0,\allowbreak 0,\allowbreak 0,\allowbreak 0,\allowbreak 0,\allowbreak 0,\allowbreak 0,\allowbreak 1;\allowbreak\ \mathbf 0;\allowbreak\ \mathbf 0;\allowbreak\ \mathbf 0;\allowbreak\ \mathbf 0)$ \\
$424$ & $(0,\allowbreak 0,\allowbreak 0,\allowbreak 0,\allowbreak 0,\allowbreak 0,\allowbreak -1,\allowbreak 0;\allowbreak\ \mathbf 0;\allowbreak\ \mathbf 0;\allowbreak\ \mathbf 0;\allowbreak\ \mathbf 0)$ \\
$449$ & $(0,\allowbreak 0,\allowbreak 0,\allowbreak 0,\allowbreak 0,\allowbreak 0,\allowbreak 0,\allowbreak 1;\allowbreak\ \mathbf 0;\allowbreak\ \mathbf 0;\allowbreak\ \mathbf 0;\allowbreak\ \mathbf 0)$ \\
$337$ & $(0,\allowbreak 0,\allowbreak 0,\allowbreak 0,\allowbreak 0,\allowbreak -1,\allowbreak -13,\allowbreak 0;\allowbreak\ 0,\allowbreak 0,\allowbreak 0,\allowbreak -2,\allowbreak -12,\allowbreak -14,\allowbreak 0;\allowbreak\ 0,\allowbreak 0,\allowbreak 0,\allowbreak 0,\allowbreak -6,\allowbreak 0,\allowbreak -4,\allowbreak -2,\allowbreak -2,\allowbreak -2,\allowbreak 0,\allowbreak 0,\allowbreak 6;\allowbreak\ \mathbf 0;\allowbreak\ \mathbf 0)$ \\
$202$ & $(224090,\allowbreak 392697,\allowbreak 345239,\allowbreak -9,\allowbreak -8,\allowbreak 46688,\allowbreak 87281,\allowbreak 162172;\allowbreak\ 233420,\allowbreak -461187,\allowbreak -99895,\allowbreak 336043,\allowbreak 176057,\allowbreak 244685,\allowbreak 222430;\allowbreak\ 224090,\allowbreak -537890,\allowbreak 73910,\allowbreak 3,\allowbreak -114579,\allowbreak -3,\allowbreak -47926,\allowbreak -8556,\allowbreak -12227,\allowbreak -8,\allowbreak 1978,\allowbreak -9,\allowbreak -10390;\allowbreak\ -7,\allowbreak -7,\allowbreak -7,\allowbreak -7,\allowbreak -7,\allowbreak -7,\allowbreak -7;\allowbreak\ -7,\allowbreak -7,\allowbreak -7,\allowbreak -7,\allowbreak -7,\allowbreak -7,\allowbreak -7)$ \\
$536$ & $(0,\allowbreak 0,\allowbreak 0,\allowbreak 17,\allowbreak 6,\allowbreak 5,\allowbreak 0,\allowbreak -2;\allowbreak\ 0,\allowbreak 0,\allowbreak 28,\allowbreak -49,\allowbreak 31,\allowbreak 0,\allowbreak 0;\allowbreak\ 0,\allowbreak 0,\allowbreak 0,\allowbreak 0,\allowbreak 3,\allowbreak 0,\allowbreak 0,\allowbreak 0,\allowbreak -2,\allowbreak 0,\allowbreak 4,\allowbreak 0,\allowbreak 0;\allowbreak\ \mathbf 0;\allowbreak\ \mathbf 0)$ \\
$39$ & $(0,\allowbreak 0,\allowbreak 0,\allowbreak 47,\allowbreak -104,\allowbreak 65,\allowbreak 28,\allowbreak 165;\allowbreak\ 0,\allowbreak 0,\allowbreak 502,\allowbreak -263,\allowbreak 0,\allowbreak 0,\allowbreak 139;\allowbreak\ 0,\allowbreak 0,\allowbreak 0,\allowbreak 15,\allowbreak 55,\allowbreak 0,\allowbreak 0,\allowbreak -13,\allowbreak -14,\allowbreak -12,\allowbreak -5,\allowbreak 0,\allowbreak 0;\allowbreak\ \mathbf 0;\allowbreak\ \mathbf 0)$ \\
$0$ & $(-3,\allowbreak 0,\allowbreak -3,\allowbreak -1,\allowbreak -2,\allowbreak -1,\allowbreak 1,\allowbreak 3;\allowbreak\ -2,\allowbreak -2,\allowbreak -3,\allowbreak 1,\allowbreak 2,\allowbreak 3,\allowbreak 3;\allowbreak\ -3,\allowbreak -2,\allowbreak 0,\allowbreak -3,\allowbreak 0,\allowbreak -1,\allowbreak 1,\allowbreak 1,\allowbreak 2,\allowbreak 2,\allowbreak 2,\allowbreak 1,\allowbreak -1;\allowbreak\ \mathbf 0;\allowbreak\ \mathbf 0)$ \\
\hline
\end{tabular}
\caption{Certificates for single rows used in the proof of Lemma~\ref{lem:p1299}, in the order in which they are applied. The semicolons separate the entries that correspond to the five polynomials in the definition of $\mathbf w_b(q)$, and a tuple whose entries are all zero is written as $\mathbf 0$.}
\label{tab:single-row-certificates}
\end{table}

Using Lemma~\ref{lem:lattice-61} together with Lemmas~\ref{lem:p414}, \ref{lem:p60}, \ref{lem:p59}, \ref{lem:four-lattice}, \ref{lem:p112}, and~\ref{lem:p1299}, we obtain Proposition~\ref{prop:lattice-final}.
Hence none of the $1704$ candidates in Theorem~\ref{thm:candpols} is the characteristic polynomial of a Seidel matrix, and $\mathbb R^{19}$ does not contain $73$ equiangular lines.
Thus the proof of Theorem~\ref{thm:main} is complete.

\section*{Acknowledgements}

The idea of applying Martinet's signature congruence (Theorem~\ref{thm:martinet}) to rule out $p_{27}$, which at that stage was the only remaining candidate, was suggested by ChatGPT 6.0.
We subsequently extended the lattice argument to other candidates.

\hypersetup{pdfborder={0 0 0}}

\hypersetup{pdfborder={0 0 1}}

\appendix
\raggedbottom
\setlength{\LTpre}{8pt}\setlength{\LTpost}{8pt}
\section{Tables}\label{app:tables}
\renewcommand*{\theHtable}{app.\arabic{table}}

In this appendix, we provide the tables of polynomials and certificates referenced in Theorem~\ref{thm:candpols}, Lemma~\ref{lem:firstTable}, Lemma~\ref{lem:eigenspace-exclusions}, Lemma~\ref{lem:compTable}, Lemma~\ref{lem:intTable}, Proposition~\ref{prop:jacobi}, and Lemma~\ref{lem:lattice-61}.
In the tables, each candidate $p_i$ is listed with its index $i$ (see Section~\ref{sec:enumerating-candidates}), and each subset of $\Deck(p)$ is given by the deck indices of its elements (see Section~\ref{sec:infeasibility}).

In Table~\ref{tab:ind1}, we list the $347$ candidates of Lemma~\ref{lem:firstTable} by their coefficient labels, each together with a certificate of infeasibility.
For example, the first row of Table~\ref{tab:ind1} contains the coefficient label $[0,6,6\mid\varnothing]$ of $p_0$ and the tuple $\mathbf c=(3,0,0,-3,2)$.
For $p=p_0$, we have $k=1$.
Hence the top three coefficients of $h$ determine $g$, which is $2t+3$.
It follows that the auxiliary polynomial of $p_0$ is
\[
 h(t)=t^6(t^2+t-1)^6(2t+3).
\]
By~\eqref{eq:shifted-common-factor}, the monic polynomial whose zeros are the distinct zeros of $\mathsf p(t)=(t+10)^{54}h(t)/2$ is $\Min_{\mathsf p}(t)=(t+10)t(t^2+t-1)(t+3/2)$.
By~\eqref{eq:leading-deletion}, for each $\mathfrak f\in\Deck(p)$, the polynomial $\mathsf f$ has the form $\mathsf f(t)=t^4+5t^3+6t^2+ut+v$ with $u,v\in\mathbb Z$.
Let $\tau_-<\tau_+$ be the zeros of $t^2+t-1$.
Evaluating~\eqref{eq:interlacing-signs} at these zeros, we obtain $\mathsf f(\tau_-)\leqslant0\leqslant\mathsf f(\tau_+)$.
Since $\mathsf f(\tau)=(u+1)\tau+v+3$ for each zero $\tau$ of $t^2+t-1$, these inequalities imply that $(u+1)(\tau_+-\tau_-)\geqslant0$.
Hence $u\geqslant-1$.
At the zeros $0$ and $-3/2$ of $\Min_{\mathsf p}(t)$, the inequalities~\eqref{eq:interlacing-signs} become $v\leqslant0$ and $v\geqslant3u/2-27/16$, respectively.
Since $u$ is an integer, these bounds imply that $u\leqslant1$.
For $u\in\{-1,0,1\}$, the inequalities~\eqref{eq:interlacing-signs} at all five zeros of $\Min_{\mathsf p}(t)$ allow precisely the pairs $(u,v)=(-1,-3)$ and $(1,0)$.
The constant and linear coefficients of $\Res_{\mathsf p}(t)=\mathsf p'(t)/\Quo_{\mathsf p}(t)$ are $-90$ and $20$, respectively.
Then $\operatorname{Coeff}(\mathsf f)\,\mathbf c=3-3u+2v=0$ for both polynomials $\mathsf f$, while $\operatorname{Coeff}(\Res_{\mathsf p})\,\mathbf c=3\cdot73-3\cdot20+2\cdot(-90)=-21$.
Hence $\mathbf c$ is a certificate of infeasibility for $p_0$.

\begingroup\footnotesize
\setlength{\LTpre}{6pt}\setlength{\LTpost}{6pt}
\begin{longtable}{r|l|l}
Index & Coefficient label & Certificate of infeasibility \\ \hline
\endfirsthead
\multicolumn{3}{c}{{\bfseries \tablename\ \thetable{} -- continued from previous page}} \\ \hline
\endhead
\hline \multicolumn{3}{r}{{Continued on next page}} \\ \hline
\endfoot
\endlastfoot
$0$ & $[0,6,6\mid \varnothing]$ & $(3, 0, 0, -3, 2)$ \\
$1$ & $[0,8,2\mid -6,-24,-5,8,3]$ & $(-82, 0, 0, 8, -5, 3, -2, 1)$ \\
$2$ & $[0,8,4\mid -4]$ & $(2, 0, 0, 1, 0, 1)$ \\
$3$ & $[0,9,4\mid \varnothing]$ & $(-16, 0, 0, 2, -2, 3)$ \\
$5$ & $[0,10,0\mid 10,-80,-93,16,59,12,-4]$ & $(1, 0, 0, 0, 0, 0, 0, 0, 0, 1)$ \\
$6$ & $[0,10,0\mid 11,-76,-90,14,64,26,3]$ & $(29, 0, 0, -3, 0, 1, -1)$ \\
$7$ & $[0,10,0\mid 11,-74,-82,18,47,4,-4]$ & $(1, 0, 0, 0, 0, 0, 0, 0, 0, 1)$ \\
$8$ & $[0,10,0\mid 14,-56,-49,28,27,-4,-4]$ & $(8, 0, 0, -4, 2, -1, 0)$ \\
\end{longtable}
\endgroup

In Tables~\ref{tab:eigenspace-exclusions} and~\ref{tab:ind2}, we list the candidates of Lemma~\ref{lem:eigenspace-exclusions} and Lemma~\ref{lem:compTable}, respectively, by their coefficient labels.
These two tables have one row for each multiplicity triple.
An entry $(d_3,\ldots,d_k)_i$ in the row of $(a,b,c)$ indicates that $p_i$ has coefficient label $[a,b,c\mid d_3,\ldots,d_k]$.
The entries in each row are listed in increasing lexicographic order.
If $k\leqslant2$ then the entry is written $\varnothing_i$.
For example, the entry $(1)_{15}$ in the row $(0,10,3)$ of Table~\ref{tab:eigenspace-exclusions} gives the coefficient label $[0,10,3\mid1]$ of $p_{15}$.

\begingroup\footnotesize
\setlength{\LTpre}{5pt}\setlength{\LTpost}{5pt}\renewcommand{\arraystretch}{.96}
\begin{longtable}{@{}l|@{\quad}>{\raggedright\arraybackslash}p{\dimexpr\textwidth-66pt\relax}@{}}
$(a,b,c)$ & $(d_3,\ldots,d_k)_i$ \\\hline
\endfirsthead
\multicolumn{2}{c}{{\bfseries \tablename\ \thetable{} -- continued from previous page}} \\ \hline
\endhead
\hline \multicolumn{2}{r}{{Continued on next page}} \\ \hline
\endfoot
\endlastfoot
$(0,10,0)$ & $(7,-98,-126,14,115,68,12)_{4}$\tabularnewline
$(0,10,2)$ & $(1,-4,-1)_{14}$\tabularnewline
$(0,10,3)$ & $(1)_{15}$\tabularnewline
$(0,12,0)$ & $(13,-64,-73,-4,12)_{25}$\hspace{.65em}$(14,-58,-61,4,12)_{26}$\hspace{.65em}$(20,-30,-32,-10,-1)_{36}$\hspace{.65em}$(22,-20,-13,8,-1)_{39}$\hspace{.65em}$(23,-22,-30,-10,-1)_{40}$\tabularnewline
$(1,8,4)$ & $\varnothing_{75}$\tabularnewline
$(1,10,0)$ & $(-6,-38,-5,15,3,-1)_{77}$\tabularnewline
$(1,10,2)$ & $(-16,-20)_{79}$\hspace{.65em}$(-5,-1)_{82}$\tabularnewline
$(1,12,0)$ & $(-3,-31,-13,-1)_{95}$\hspace{.65em}$(-2,-28,-11,-1)_{98}$\hspace{.65em}$(-2,-20,9,-1)_{101}$\tabularnewline
\end{longtable}
\endgroup

\begingroup\footnotesize
\setlength{\LTpre}{5pt}\setlength{\LTpost}{5pt}\renewcommand{\arraystretch}{.96}
\begin{longtable}{@{}l|@{\quad}>{\raggedright\arraybackslash}p{\dimexpr\textwidth-66pt\relax}@{}}
$(a,b,c)$ & $(d_3,\ldots,d_k)_i$ \\\hline
\endfirsthead
\multicolumn{2}{c}{{\bfseries \tablename\ \thetable{} -- continued from previous page}} \\ \hline
\endhead
\hline \multicolumn{2}{r}{{Continued on next page}} \\ \hline
\endfoot
\endlastfoot
$(0,12,1)$ & $(1,-40,-28)_{42}$\tabularnewline
$(1,10,2)$ & $(-9,-5)_{80}$\hspace{.65em}$(-8,-4)_{81}$\tabularnewline
$(1,12,0)$ & $(-7,-47,-29,-5)_{92}$\tabularnewline
$(1,12,1)$ & $(-2,-3)_{104}$\tabularnewline
$(1,13,0)$ & $(-4,-36,-16)_{106}$\tabularnewline
$(2,7,4)$ & $\varnothing_{126}$\tabularnewline
$(2,8,0)$ & $(-29,-58,10,62,15,-12,-4)_{127}$\tabularnewline
$(2,9,2)$ & $(-16,-8)_{151}$\hspace{.65em}$(-13,-4)_{152}$\tabularnewline
\end{longtable}
\endgroup

In Table~\ref{tab:compat-farkas}, we list the $204$ subsets with properties~(a)--(f) of Section~\ref{sec:retained} for the polynomials in Table~\ref{tab:ind2} together with their certificates of infeasibility.

\begingroup\footnotesize
\setlength{\LTpre}{6pt}\setlength{\LTpost}{6pt}
\begin{longtable}{r|>{\raggedright\arraybackslash}p{\dimexpr\textwidth-5em\relax}}
Index & Subset and certificate of infeasibility \\ \hline
\endfirsthead
\multicolumn{2}{c}{{\bfseries \tablename\ \thetable{} -- continued from previous page}} \\ \hline
\endhead
\hline \multicolumn{2}{r}{{Continued on next page}} \\ \hline
\endfoot
\endlastfoot
$106$ & $2,\allowbreak 7,\allowbreak 8,\allowbreak 20,\allowbreak 24,\allowbreak 29,\allowbreak 136,\allowbreak 144,\allowbreak 151,\allowbreak 154$ \\*
 & $(-10060, 0, 0, 634, -89, -184, 503)$ \\
\hline
$248$ & $0,\allowbreak 6,\allowbreak 32,\allowbreak 49,\allowbreak 98,\allowbreak 196,\allowbreak 297,\allowbreak 423,\allowbreak 439,\allowbreak 522,\allowbreak 581$ \\*
 & $(114399, 0, 0, -4209, 1617, -579, 171, 15, -111)$ \\
\hline
$251$ & $0,\allowbreak 12,\allowbreak 17,\allowbreak 23,\allowbreak 44,\allowbreak 54,\allowbreak 249,\allowbreak 269,\allowbreak 283,\allowbreak 346,\allowbreak 408,\allowbreak 565$ \\*
 & $(408753, 0, 0, -10233, -8937, 10233, -8721, 3996, -6507)$ \\
\hline
$287$ & $1,\allowbreak 35,\allowbreak 68,\allowbreak 152,\allowbreak 155,\allowbreak 207$ \\*
 & $(1560, 0, 0, -260, 130, -65, 39)$ \\
\end{longtable}
\endgroup

In Table~\ref{tab:ind3}, we list the $19$ candidates of Lemma~\ref{lem:intTable} by their coefficient labels.
Six of them have a subset with properties~(a)--(f).
Each such subset $\mathfrak D$ is listed below its polynomial, together with either a certificate of infeasibility or the vectors $\mathbf c_-$ and $\mathbf c_+$ of Corollary~\ref{cor:integer-gap} and the resulting bounds for $\sum_{\mathfrak f\in\mathfrak D}\beta_{\mathfrak f}n_{\mathfrak f}$.

\begingroup\footnotesize
\setlength{\LTpre}{6pt}\setlength{\LTpost}{6pt}
\begin{longtable}{r|l|>{\raggedright\arraybackslash}p{\dimexpr\textwidth-18em\relax}}
Index & Coefficient label & Subsets with properties~(a)--(f) and certificates \\ \hline
\endfirsthead
\multicolumn{3}{c}{{\bfseries \tablename\ \thetable{} -- continued from previous page}} \\ \hline
\endhead
\hline \multicolumn{3}{r}{{Continued on next page}} \\ \hline
\endfoot
\endlastfoot
$392$ & $[3,10,0\mid -32,-32,16,16]$ & \\
\hline
$656$ & $[4,8,1\mid -15,8,8]$ & \\
\hline
$665$ & $[4,8,2\mid -5]$ & $1,\allowbreak 22,\allowbreak 100,\allowbreak 158,\allowbreak 174,\allowbreak 230,\allowbreak 242,\allowbreak 253,\allowbreak 336,\allowbreak 403,\allowbreak 545,\allowbreak 578,\allowbreak 602,\allowbreak 710,\allowbreak 802$ \\*
 & & $\mathbf c_-=(-215, 0, 0, -95, 60, -55, 55, -78)/60$, \quad $\mathbf c_+=(-820, 0, 0, -240, 90, -25, -30, 41)/210$ \\*
 & & $61/3\leqslant n_{174}-n_{253}\leqslant 125/6$ \\*
\cline{3-3}
 & & $2,\allowbreak 5,\allowbreak 29,\allowbreak 46,\allowbreak 53,\allowbreak 75,\allowbreak 113,\allowbreak 137,\allowbreak 199,\allowbreak 204,\allowbreak 210,\allowbreak 262,\allowbreak 413,\allowbreak 426,\allowbreak 505,\allowbreak 542,\allowbreak 581$ \\*
 & & $(1197, 0, 0, -448, 462, -553, 581, -1008)$ \\
\hline
$787$ & $[4,10,0\mid -24,0,12]$ & \\
\end{longtable}
\endgroup

In Table~\ref{tab:ind4}, we list the $61$ candidates of Proposition~\ref{prop:jacobi} by their coefficient labels, each together with its compatible subsets.

\begingroup\footnotesize
\setlength{\LTpre}{6pt}\setlength{\LTpost}{6pt}
\begin{longtable}{r|l|>{\raggedright\arraybackslash}p{\dimexpr\textwidth-20em\relax}}
Index & Coefficient label & Compatible subsets \\ \hline
\endfirsthead
\multicolumn{3}{c}{{\bfseries \tablename\ \thetable{} -- continued from previous page}} \\ \hline
\endhead
\hline \multicolumn{3}{r}{{Continued on next page}} \\ \hline
\endfoot
\endlastfoot
$170$ & $[2,10,0\mid -25,-40,24,32,-16]$ & $0,\allowbreak 3,\allowbreak 4,\allowbreak 7,\allowbreak 11,\allowbreak 13,\allowbreak 14,\allowbreak 16$ \\
\hline
$353$ & $[2,14,0\mid -9]$ & $0,\allowbreak 3,\allowbreak 4,\allowbreak 5,\allowbreak 9,\allowbreak 13$ \\
\hline
$471$ & $[3,12,0\mid -21,-9]$ & $0,\allowbreak 8,\allowbreak 10,\allowbreak 30,\allowbreak 40,\allowbreak 56,\allowbreak 78,\allowbreak 91,\allowbreak 138,\allowbreak 193,\allowbreak 253,\allowbreak 265$ \\
\hline
$473$ & $[3,12,0\mid -20,-8]$ & $0,\allowbreak 1,\allowbreak 24,\allowbreak 60,\allowbreak 97,\allowbreak 134,\allowbreak 152,\allowbreak 262,\allowbreak 368,\allowbreak 379$ \\
\hline
$487$ & $[3,13,0\mid -16]$ & $0,\allowbreak 5,\allowbreak 6,\allowbreak 55,\allowbreak 61,\allowbreak 68,\allowbreak 108,\allowbreak 169$ \\
\hline
$607$ & $[4,8,0\mid -26,6,31,-12,-4]$ & $0,\allowbreak 1,\allowbreak 2,\allowbreak 5,\allowbreak 8,\allowbreak 11,\allowbreak 12,\allowbreak 14,\allowbreak 15,\allowbreak 16,\allowbreak 20,\allowbreak 22,\allowbreak 23$ \\
\hline
$831$ & $[4,10,0\mid -18,10,3]$ & $0,\allowbreak 2,\allowbreak 3,\allowbreak 12,\allowbreak 15,\allowbreak 16,\allowbreak 30,\allowbreak 38,\allowbreak 39,\allowbreak 53,\allowbreak 61,\allowbreak 64,\allowbreak 65,\allowbreak 82,\allowbreak 85,\allowbreak 95,\allowbreak 100,\allowbreak 103,\allowbreak 107,\allowbreak 114,\allowbreak 117$ \\
\hline
$861$ & $[4,11,0\mid -21,4]$ & $0,\allowbreak 1,\allowbreak 5,\allowbreak 6,\allowbreak 10,\allowbreak 22,\allowbreak 43,\allowbreak 44,\allowbreak 58,\allowbreak 64,\allowbreak 77,\allowbreak 102$ \\
\end{longtable}
\endgroup

In Tables~\ref{tab:cofactor-exclusion-certificates} and~\ref{tab:cofactor-vectors}, we list, for each compatible subset in Table~\ref{tab:ind4} other than the one in Lemma~\ref{lem:rank-two-cofactor}, a certificate of infeasibility with respect to $C(t)$ (see Lemma~\ref{lem:row-certificate}).
Table~\ref{tab:cofactor-exclusion-certificates} contains the vector $\mathbf c$ and the deck indices $a$ for which $\mathbf y_a\ne\mathbf 0$, and Table~\ref{tab:cofactor-vectors} contains these vectors $\mathbf y_a$.
The compatible subsets for each candidate are numbered in the order in which they are listed in Table~\ref{tab:ind4}.
Each vector $\mathbf y_a$ is written as five tuples separated by semicolons, of lengths $e$, $e-1$, $2e-3$, $e-1$, and $e-1$, where $e$ is the number of entries of $\mathbf c$.
These tuples correspond to the five polynomials in the definition of $\mathbf w_b(q)$ (see Section~\ref{sec:row-certificates}), and a tuple whose entries are all zero is written as $\mathbf 0$.

To check these certificates, we generate each set $\mathcal K_{a,b}$ following the proof of Lemma~\ref{lem:K-finite}.
That is, we combine the possibilities for the values at the zeros of $\Sim_{\mathsf p}(t)$ allowed by property~(i) of Section~\ref{sec:admissible-cofactors} with each value of the coefficient of $t^{e-3}$ satisfying~\eqref{eq:cofactor-leading-bound} and with integer values at the chosen zeros satisfying property~(ii).
Then we keep the resulting polynomials that have integer coefficients and properties~(i)--(iii).
The sets $\mathcal K_{a,b}$ and the certificates can be checked using~\cite{GPZ19code}.

\begingroup\footnotesize
\setlength{\LTpre}{6pt}\setlength{\LTpost}{6pt}
\begin{longtable}{@{}r|c|l|>{\raggedright\arraybackslash}p{.24\textwidth}@{}}
Index & Subset & $\mathbf c$ & Deck indices $a$ with $\mathbf y_a\ne\mathbf 0$ \\ \hline
\endfirsthead
\multicolumn{4}{c}{{\bfseries \tablename\ \thetable{} -- continued from previous page}} \\ \hline
Index & Subset & $\mathbf c$ & Deck indices $a$ with $\mathbf y_a\ne\mathbf 0$ \\ \hline
\endhead
\hline \multicolumn{4}{r}{{Continued on next page}} \\ \hline
\endfoot
\endlastfoot
$170$ & $1$ & $(2,\allowbreak 0,\allowbreak 0,\allowbreak -3,\allowbreak 3,\allowbreak -11)$ & $0,\allowbreak 3$ \\
$353$ & $1$ & $(0,\allowbreak 0,\allowbreak 0,\allowbreak 3,\allowbreak 1)$ & $0$ \\
$471$ & $1$ & $(141,\allowbreak 0,\allowbreak 0,\allowbreak -5,\allowbreak 5,\allowbreak -2,\allowbreak 2)$ & $0$ \\
$473$ & $1$ & $(0,\allowbreak 0,\allowbreak 0,\allowbreak 2,\allowbreak -1,\allowbreak 1,\allowbreak 2)$ & $0,\allowbreak 1$ \\
$487$ & $1$ & $(-3,\allowbreak 0,\allowbreak 0,\allowbreak 6,\allowbreak 1,\allowbreak 1)$ & $0$ \\
$607$ & $1$ & $(2,\allowbreak 0,\allowbreak 0,\allowbreak 0,\allowbreak 0,\allowbreak 0,\allowbreak 2)$ & $1$ \\
$831$ & $1$ & $(-1,\allowbreak 0,\allowbreak 0,\allowbreak 2,\allowbreak 2,\allowbreak -1,\allowbreak 3)$ & $0,\allowbreak 2,\allowbreak 3$ \\
$861$ & $1$ & $(40,\allowbreak 0,\allowbreak 0,\allowbreak -26,\allowbreak 10,\allowbreak -4,\allowbreak 0)$ & $1$ \\
\end{longtable}
\endgroup

\begingroup\scriptsize
\setlength{\LTpre}{6pt}\setlength{\LTpost}{6pt}
\begin{longtable}{@{}r|c|r|>{\raggedright\arraybackslash\hangindent=1em}p{\dimexpr\textwidth-12em\relax}@{}}
Index & Subset & $a$ & $\mathbf y_a$ \\ \hline
\endfirsthead
\multicolumn{4}{c}{{\bfseries \tablename\ \thetable{} -- continued from previous page}} \\ \hline
Index & Subset & $a$ & $\mathbf y_a$ \\ \hline
\endhead
\hline \multicolumn{4}{r}{{Continued on next page}} \\ \hline
\endfoot
\endlastfoot
$170$ & $1$ & $0$ & $(0,\allowbreak 7,\allowbreak 0,\allowbreak 4,\allowbreak -8,\allowbreak 0;\allowbreak\ 0,\allowbreak 0,\allowbreak 0,\allowbreak 0,\allowbreak -24;\allowbreak\ 0,\allowbreak 0,\allowbreak 0,\allowbreak 1,\allowbreak 0,\allowbreak 0,\allowbreak 0,\allowbreak -6,\allowbreak 0;\allowbreak\ 0,\allowbreak 0,\allowbreak 0,\allowbreak 2,\allowbreak 0;\allowbreak\ \mathbf 0)$ \\
 &  & $3$ & $(0,\allowbreak 0,\allowbreak 0,\allowbreak -34,\allowbreak 32,\allowbreak -36;\allowbreak\ 0,\allowbreak 0,\allowbreak 0,\allowbreak -36,\allowbreak 0;\allowbreak\ 0,\allowbreak -31,\allowbreak 34,\allowbreak -7,\allowbreak 0,\allowbreak -6,\allowbreak 0,\allowbreak -7,\allowbreak 0;\allowbreak\ 0,\allowbreak -31,\allowbreak 0,\allowbreak 1,\allowbreak 0;\allowbreak\ 0,\allowbreak 0,\allowbreak 6,\allowbreak 0,\allowbreak -32)$ \\
\hline
$353$ & $1$ & $0$ & $(2,\allowbreak 0,\allowbreak 0,\allowbreak 0,\allowbreak 2;\allowbreak\ 3,\allowbreak -3,\allowbreak -3,\allowbreak -2;\allowbreak\ 3,\allowbreak 2,\allowbreak -1,\allowbreak 1,\allowbreak -1,\allowbreak 0,\allowbreak -2;\allowbreak\ \mathbf 0;\allowbreak\ \mathbf 0)$ \\
\hline
$471$ & $1$ & $0$ & $(0,\allowbreak 0,\allowbreak 0,\allowbreak 0,\allowbreak 51,\allowbreak 0,\allowbreak -6;\allowbreak\ 0,\allowbreak 0,\allowbreak 0,\allowbreak 0,\allowbreak -115,\allowbreak 0;\allowbreak\ 0,\allowbreak 0,\allowbreak 0,\allowbreak 0,\allowbreak -26,\allowbreak 0,\allowbreak 0,\allowbreak -23,\allowbreak 31,\allowbreak -63,\allowbreak 116;\allowbreak\ 0,\allowbreak 0,\allowbreak 7,\allowbreak 0,\allowbreak -21,\allowbreak 64;\allowbreak\ 0,\allowbreak 0,\allowbreak 0,\allowbreak 0,\allowbreak 33,\allowbreak -66)$ \\
\end{longtable}
\endgroup

In Table~\ref{tab:lattice-moved}, we list the $61$ candidates of Lemma~\ref{lem:lattice-61} by their coefficient labels, together with the numbers $\nu$, $r$, $|\det L_S|\det K$, and $\sigma(L_S)$ (see Section~\ref{sec:lattice-remaining}).

\begingroup\footnotesize
\setlength{\LTpre}{6pt}\setlength{\LTpost}{6pt}
\begin{longtable}{@{}r|l|rrrr@{}}
Index & Coefficient label & $\nu$ & $r$ & $|\det L_S|\det K$ & $\sigma(L_S)$ \\ \hline
\endfirsthead
\multicolumn{6}{c}{{\bfseries \tablename\ \thetable{} -- continued from previous page}} \\ \hline
\endhead
\hline \multicolumn{6}{r}{{Continued on next page}} \\ \hline
\endfoot
\endlastfoot
$22$ & $[0,12,0\mid 12,-72,-92,-16,16]$ & $0$ & $14$ & $2$ & $45$ \\
$27$ & $[0,12,0\mid 15,-54,-54,18,27]$ & $0$ & $14$ & $2$ & $45$ \\
$46$ & $[0,13,0\mid 8,-96,-144,-64]$ & $0$ & $14$ & $2$ & $45$ \\
$89$ & $[1,12,0\mid -9,-53,-24,12]$ & $1$ & $14$ & $8$ & $44$ \\
$91$ & $[1,12,0\mid -8,-48,-16,16]$ & $1$ & $14$ & $8$ & $44$ \\
$103$ & $[1,12,1\mid -10,-19]$ & $1$ & $14$ & $8$ & $44$ \\
$144$ & $[2,8,3\mid -3]$ & $2$ & $13$ & $6$ & $45$ \\
$181$ & $[2,10,0\mid -23,-38,13,24,-5]$ & $2$ & $13$ & $8$ & $45$ \\
\end{longtable}
\endgroup

\end{document}